\documentclass[a4paper]{amsart}
\usepackage[utf8]{inputenc}
\usepackage[T1]{fontenc}

\usepackage{times}
\usepackage{cancel}

\usepackage[pagebackref,colorlinks=true,pdfpagemode=none,urlcolor=blue,
linkcolor=blue,citecolor=blue]{hyperref}

\usepackage{amsmath,amsfonts,amssymb,amsthm}
\usepackage{amsthm, amssymb, amsmath, amsfonts, mathrsfs}

\usepackage{mathrsfs}
\usepackage{MnSymbol}
\usepackage{scalerel} 

\usepackage{color}
\usepackage{accents}

\usepackage{bbm}

\definecolor{labelkey}{gray}{.8}
\definecolor{refkey}{gray}{.8}

\definecolor{darkred}{rgb}{0.9,0.1,0.1}
\definecolor{darkgreen}{rgb}{0,0.5,0}

\newcommand{\tnorm}[1]{{\left\vert\kern-0.25ex\left\vert\kern-0.25ex\left\vert #1 
    \right\vert\kern-0.25ex\right\vert\kern-0.25ex\right\vert}}

\newtheorem{theorem}{Theorem}[section]
\newtheorem{lemma}[theorem]{Lemma}

\newtheorem{corollary}[theorem]{Corollary}
\newtheorem{proposition}[theorem]{Proposition}

\theoremstyle{remark}

\renewenvironment{proof}[1][Proof]{ {\itshape \noindent {#1.}} }{$\Box$
\medskip}

\numberwithin{equation}{section}

\newcommand{\bn}{\mathbf{n}}
\newcommand{\bm}{\mathbf{m}}
\newcommand{\bmin}{\mathbf{m}}
\newcommand{\bw}{\mathbf{w}}

\newcommand{\R}{\mathbb{R}}

\newcommand{\bZ}{\mathbb{Z}}

\newcommand{\E}{\mathbb{E}}

\newcommand{\si}{\sigma}

\newcommand{\eps}{\varepsilon}

\newcommand{\La}{\Lambda}

\newcommand{\la}{\lambda}

\newcommand{\bba}{\mathbf a}
\newcommand{\bbb}{\mathbf b}

\newcommand{\LL}{\mathcal{L}}

\newcommand{\VV}{\mathcal{V}}

\newcommand{\bbE}{\mathbb{E}}

\newcommand{\bbR}{\mathbb{R}}
\newcommand{\bbP}{\mathbb{P}}

\newcommand{\cal}{\mathcal}
\newcommand{\Om}{\Omega}
\newcommand{\om}{\omega}

\newcommand{\al}{\alpha}

\begin{document}
\title[Motions in a compressible random environment,
  Part II]{Motions in a compressible random environment\\
  Part II: Homogenization of a passive tracer motion in
  a   Gaussian, compressible velocity field. }
\author{Tomasz Komorowski}
\address{Tomasz Komorowski\\ IMPAN,  \'{S}niadeckich 8, 00-656, Warsaw, Poland
}
 \email{\tt tkomorowski@impan.pl}

\thanks{T.K acknowledges the support of
  the NCN grant 2024/53/B/ST1/00286}

\maketitle

\begin{abstract}
We consider the motion of a tracer in an $\bbR^d$-valued,
 random Gaussian field  $\big(V(t,x)\big)_{(t,x)\in\bbR^{1+d}}$.  The
field  is assumed to be time stationary, of zero mean and spatially
homogeneous. The tracer
trajectory $\big(x(t)\big)_{t\in\bbR}$ is the solution of  the equation
$\dfrac{dx(t)}{dt}=V(t,x(t))$, with $x(0)=0$. We consider the case when
the field is {\em compressible}, i.e.
  $\nabla_x\cdot V(t,x)\not\equiv 0$.  In \cite{K26a} we  have shown
  that if  
$\big(V(t,x)\big)_{(t,x)\in\bbR^{1+d}}$ is Markovian, its temporal
dynamics has spectral gap property and some further assumptions
concerning the regularity of the field are satisfied, then, the law of the
position of the tracer $x(t)$ is absolutely continuous with respect 
to the Lebesgue measure and  the law of large numbers for $x(t)/t$, as
$t\to+\infty$, holds. In the present paper  we prove that the  central limit
theorem for the tracer holds even under   conditioning with respect
to $V(0,\cdot)$, provided that the spectral gap  $a$ is larger than the
standard deviation of $ \nabla_x\cdot V(0,0)$.
\end{abstract}

\section{Introduction}

\label{sec1}

In the present paper we
continue our investigation of a tracer motion in a random Gaussian
vector that we have commenced in \cite{K26a}. Our main goal is to show
that fluctuations of a trajectory moving  in a Markovian, Gaussian,
compressible flow that is sufficiently strongly mixing in time, are
asymptotically Gaussian. More precisely,  consider random
$d$-dimensional vector fields that satisfy the following:
\begin{itemize}
\item[V 1)] $V: \R^{1+d}\times
\Omega\rightarrow \R^d$ is a zero mean, Gaussian  
field  
over the probability space $(\Om,{\cal F},\bbP)$,
\item[V 2)] the
co-variance matrix of the field is given by
\begin{equation}\label{4201}
R(t-s,x-y):=\bbE[V(t,x)\otimes V(s,y)]
\end{equation}
\[
=\int\limits_{\R^d}
\cos((x-y)\cdot k)\,e^{-\al(k)|t-s|}\hat{\Gamma}(k)\,dk,
\quad(t,x),(s,y)\in \R\times
\R^d.
\]

Here $\bbE$ is the expectation corresponding to 
$\bbP$ and 
   $\hat{\Gamma}(\cdot)$ 
is a certain continuous function taking values in
  the space ${\cal S}_+(d)$ consisting of all $d\times d$, real,
  symmetric, $d\times d$ positive matrices. We assume that it is even
  (i.e. $\hat\Gamma(-k)=\hat\Gamma(k)$, $k\in\R^d$) its support is
  compact, i.e.
   there exists $K>0$ such that
   \begin{equation}
  \label{supp-K1}
  {\rm supp}\,\hat \Gamma\subset \bar B_K.
\end{equation}
Given $K>0$ and $k_0\in\bbR^d$ we denote
$B_K(k_0):=[z\in\bbR^d:\,|z-k_0|<K]$. We write  $B_K := B_K(0)$,

\item[V 3)] function $\al:\R^d\rightarrow[0,+\infty)$ is continuous, even  and satisfies
  \begin{equation}
    \label{V3}
    a^{-1}\ge\al (k)\geq a,\quad k\in\bbR^d\mbox{ for some }a\in(0,1),
\end{equation}

\item[V 4)]
  there exists $k_0\in\bbR^d$ such
  that $\hat{\Gamma}(k_0)$ is non-singular,

\item[V 5)] we suppose  that, see \eqref{V3},
  \begin{equation}
    \label{arho}
    a> \rho_*,
    \end{equation}
where, the compressibility $\rho_*$ of the field is defined as
  \begin{equation}
    \label{rho}
    \rho_*:=\left\{\bbE\big[\nabla_x\cdot V(0,0)\big]^2\right\}^{1/2}=\left\{\bbE\big[\sum_{j=1}^d\partial_{x_j}V_j(0,0)\big]^2\right\}^{1/2}.
\end{equation} 
\end{itemize}
It is well known, thanks to (\ref{supp-K1}),  that such a random field
 possesses a modification that is $\bbP$ a.s.
jointly continuous in $(t,x)\in   \R^{1+d}$ and $C^\infty$
smooth in $x$ for any fixed $t\in \R$, see e.g.  \cite[Sections 1.4.1--1.4.2]
{AdlerTaylor}. Moreover, for any
$(t_j,x_j)\in\bbR^{1+d}$, $j=1,\ldots,N$, the laws of
$\big(V(t_1+h,x_1+y),\ldots, V(t_N+h,x_N+y)\big)$ do not depend on
$(h,y)\in\bbR^{1+d}$.  We denote by  $({\cal F}_t)$ the natural
filtration corresponding to the field, i.e. ${\cal F}_t$ is the
$\si$-algebra generated by $V(s,\cdot)$, $s\le t$.

\subsection{Formulation of the main results}

Consider the motion of  a tracer  in the random
velocity field $\big(V(t,x)\big)_{(t,x)\in\bbR^{1+d}}$ starting at the
origin. Its trajectory  $\big(x(t)\big)$   is a stochastic process
over $(\Om,{\cal F},\bbP)$  given by the solution of an ordinary differential
equation
\begin{equation}
\label{ODE1}\left\{
\begin{array}{l}
  \dfrac{d x(t)}{dt}=V\big(t,x(t)\big)\,\quad t\in\bbR,\\
  \\
  x(0)=0.
\end{array}\right.  \end{equation}
It has been shown in \cite{K26a}  that 
under the assumptions V1)-V4), for each $t>0$ the law of $x(t)$ is absolutely continuous with
  respect to the $d$-dimensional Lebesgue measure ${\rm m}_d$ on
  $\bbR^d$. Moreover its density  is strictly positive  a.e.
   and the trajectory process $(x(t))$ satisfies the law of large numbers
  \begin{equation}
    \label{LLN1}
    \lim_{t\to+\infty}\frac{x(t)}{t} =0,\quad \bbP\,\mbox{a.s.}
  \end{equation}
 
Our goal in the present paper is the following result.

 \begin{theorem}[The central limit theorem]
  \label{CLT}
  Under the assumptions  V 1) -V 5)  for any $\theta\in\bbR^d$ we
  have
  \begin{equation}
    \label{082711-26}
    \lim_{t\to+\infty}\bbE\Big|\bbE\Big[ \exp\Big\{\frac{i x(t)\cdot
      \theta}{\sqrt{t}}\Big\}\Big|{\cal F}_0\Big]-\exp\big\{-\frac12\Sigma \theta\cdot\theta\big\}\Big|=0,
   \end{equation}
   where  $\Sigma=[\sigma_{p,q}]_{p,q=1,\ldots,d}$ is a $d\times d$
   strictly positive, symmetric matrix. 
  \end{theorem}

\subsection{Context} The study of a particle motion in a random velocity
field arises naturally in statistical hydrodynamics in the context of
{\em passive tracer} and {\em passive scalar} models, used to describe transport phenomena in turbulent flows.
 The problem of turbulent diffusion of a
 passive tracer has a long history in the physics literature, dating
 back to the pioneering work of G. I. Taylor \cite{Taylor1921}, who
 related the large-time behavior of the mean square displacement of a
 fluid particle to the temporal correlations of its Lagrangian
 velocity. The topic of turbulent transport stems from the statistical
 theory of fully developed turbulence, that
goes back to the pioneering works of Kolmogorov
\cite{Kolmogorov1941a,Kolmogorov1941b}
and Obukhov \cite{Obukhov1941},
see also the monograph by Frisch \cite{Frisch}
for a comprehensive account of the subject.   We refer
to the comprehensive reviews \cite{MajdaKramer1999, Warhaft2000,
   FalkovichGawedzkiVergassola2001} for a more detailed account of the
physical background of the topic.



The investigation of the diffusive behavior of solutions of
ordinary differential equations with random right-hand sides dates
back to the pioneering works of Khasminskii
\cite{Khasminskii1966a,Khasminskii1966b}. The theory of diffusion
approximations for such equations was subsequently developed in
\cite{PapanicolaouVaradhan1973,PapanicolaouKohler1974,Borodin1977}. An
important contribution to the mathematical theory of turbulent
diffusion was made by Kesten and Papanicolaou
\cite{KestenPapanicolaou1979}, who considered particle motion in a
steady random velocity field in the so-called weak-coupling
regime. The dominance of the mean drift over the random velocity
fluctuations in this setting is consistent with Taylor's frozen
turbulence hypothesis \cite{Taylor1938}. Diffusion approximations in
regimes allowing for stronger, but still small, random fluctuations
were subsequently investigated in \cite{Komorowski1996}. The relative
motion of particles advected by the same realization of a random
velocity field was studied in
\cite{FannjiangRyzhikPapanicolaou1998,KomorowskiNovikovRyzhik2012}.
The weak-coupling regime in the
presence of slowly decaying spatial correlations of the velocity
fluctuations, leading to scaling limits given by fractional Brownian motion
or a non-Gaussian Rosenblatt-type process,  was investigated in
\cite{KomorowskiRyzhik2007,KomorowskiRyzhik2007b,FannjiangKomorowski2000,FannjiangKomorowski2003,
KomorowskiTalarczyk2022}.


  In contrast to the weak-coupling regime, in the present
paper we are concerned with the long-time asymptotics
of a tracer trajectory in a centered, time-dependent
random velocity field whose statistical properties
are kept fixed. We shall refer to this setting as
the fully coupled regime.

Most of the mathematical results concerning turbulent
diffusion in the fully coupled regime have been
obtained under the assumption of incompressibility
of the Eulerian  velocity field, i.e. $\rho_*=0$, see \eqref{rho}. Results concerning diffusive
asymptotics of tracer trajectories in this setting
can be found in
\cite{KomorowskiPapanicolaou1997,carmona-xu,fk,koralov,KomorowskiOlla2003sector,
Chojecki2019}.
The law of large numbers, the central limit theorem
and the law of the iterated logarithm for a tracer
advected by a velocity field corresponding to a
solution of the two-dimensional stochastic
Navier--Stokes equations were established in
\cite{KomorowskiPeszatSzarek2013,KomorowskiSzarek2014}.

Examples of superdiffusive behavior of tracer
trajectories in incompressible random velocity fields
were studied in
\cite{KomorowskiNieznaj2009,Nieznaj2011}.
Trapping phenomena and anomalous transport in special
classes of steady, two-dimensional incompressible
random velocity fields obtained by superposing
random shear flows were investigated in
\cite{AvellanedaElliottApelian1993,
ApelianHolmesAvellaneda1997}.

A fundamental feature of incompressible random flows
is that the probability measure describing the
Eulerian velocity statistics is invariant under
the {\em Lagrangian dynamics}.
By the Lagrangian process we mean the process
\(
\eta_t:=V(t,x(t)+\cdot),
\)
which describes the velocity field as seen from
the position of the tracer.
In the case when  the
Eulerian velocity field $\big(V(t, \cdot)\big)$ is Markovian, the
incompressibility assumption
allows to conclude the Markov property of the dynamics of \(
\big(\eta_t\big)
\), see \cite{fk}. In addition $\pi$ - the law of $\big(V(0, \cdot)\big)$ - is
invariant under this dynamics.
This property is, in general,
lost when the incompressibility assumption is dropped.
The construction of an invariant measure $\nu_*$ for the
Lagrangian process under the assumptions V1)-V4) has been carried out
in \cite{K26a}. In fact. the assumption V2) can be weaken to the
requirement that $\hat \Gamma(\cdot)$ decays sufficiently fast at
infinity.

 \subsection{Outline of the argument}
To show the central limit theorem, as stated in Theorem \ref{CLT}, we
employ a form of  the martingale method, as described in \cite{KLO}. It relies on
representing the trajectory as an additive functional of a stationary
process that, by solving a suitable Poisson equation, can be
represented  as a martingale, with stationary and ergodic increments
and a term that is negligilble under the central limit scaling. In our
case, from \eqref{ODE1} we get
$
x(t)=\int_0^tV(s,x(s))ds.
$
The first
obstacle in a direct application of the martingale method lies in the
fact that the process $\big(V(s,x(s))\big)$ need not be stationary. In
our companion paper \cite{K26a} we have shown that there exists a
measure $\nu_*$, that is defined on some space ${\cal E}$, made of
$\bbR^d$-valued functions corresponding to the
spatial realizations of the field $\big(V(t,\cdot)\big)$, that is
stationary under the Lagrangian dynamics \(
\eta_t:=V(t,x(t)+\cdot)
\).  This measure  is
equivalent with $\pi$ - the law of $\big(V(0,\cdot)\big)$ and
$\Phi_*=\frac{d\nu_*}{d\pi}>0$,  $\pi$-a.e. We can write then $
x(t)=\int_0^t{\cal V}(\eta_s)ds,
$ where ${\cal V}=({\cal V}_1,\ldots, {\cal V}_d):{\cal E}\to\bbR^d$ is a functional given by ${\cal
  V}(w)=w(0)$, $w\in {\cal E}$. To obtain the martingale decomposition
of the trajectory we need to solve the Poisson equation $-{\cal
  L}\chi_\ell={\cal V}_\ell$, $\ell=1,\ldots,d$, where ${\cal
  L}$ is the generator of  \(
(\eta_t )
\).  Then,
$$
M_\ell(t):=\chi_\ell(\eta_t)-\chi_\ell(\eta_0)-\int_0^t{\cal
  L}\chi_\ell(\eta_s)ds
$$
is a martingale. It has stationary increments under the path measure
$\bbP_{\nu_*}$ corresponding to $\nu_*$ -- the initial distribution of
$\eta_0$. Also, under the assumptions made
in \cite{K26a} we have  ${\cal V}_\ell\in
L^2(\nu_*)$. In our next step we construct  in Section \ref{sec4} the
solution of the Poisson equation $\chi_\ell$ - the so called corrector
field  - in the space
$L^2(\pi)$. This is done  by a Galerkin approximation.
The above construction allows us only to conclude that
$\chi_\ell\in L^1(\nu_*)$, which is not enough to use directly the
technique described in \cite{KLO}.
For this task we need
the assumption $a>\rho_*$, see \eqref{arho}. However, using  the
hypothesis on compactness of the spectral measure of the random field,
see \eqref{supp-K1}, we   can also prove, see Theorem \ref{thm010812-26a}, that
$\int_{\cal
  E}\Phi_*^2\log^+\Phi_*d\pi<+\infty$. With this fact in hand we
conclude, see Corollary \ref{cor032711-26}, that  $\big(
(M_1(t),\ldots,M_d(t))\big)$ is a vector valued martingale, with
square integrable components and stationary increments. From that
point on we can proceed with the proof of Theorem \ref{CLT}, knowing
that  the co-boundary terms $\frac{1}{\sqrt
  t}\big(\chi_\ell(\eta_t)-\chi_\ell(\eta_0)\big)$ are negligible, as $t\to+\infty$.

\subsection{Organization of the paper} In Section \ref{sec:MEV1} we
recall the functional setup introduced in \cite{K26a} in order to view
the process
${\cal V}_t:=V(t,\cdot)$, as Markovian, taking values in a vector
function space
${\cal E}$ that supports a Gaussian measure $\pi$ - the law of
$V(0,\cdot)$. We also recall the definition of the transition
probability   semigroup $(Q_t)$
associated with the Lagrangian process $(\eta_t)$ and state the result
concerning the existence of an invariant density satisfying $\int_{\cal
  E}\Phi_*^2\log^+\Phi_*d\pi<+\infty$. In Section \ref{sec3} we
formulate properties of the semigroup and its dual. The latter  describes the
evolution of densities, with respect to $\pi$, of the law of the
Lagrangian process. As we have already mentioned, Section \ref{sec4}
is devoted to the construction of the corrector field. In Section
\ref{sec5} we present the proof of Theorem \ref{CLT}. Finally, in
Section \ref{sec7} we present the proof of integrability of the
invariant density as stated in \eqref{041112-26}. The Appendix section
is devoted to the proof of estimate \eqref{033101}, that is a
consequence of Gaussianity of measure $\pi$.

\section{Preliminaries. Synopsis of the results of \cite{K26a}}

\label{sec:MEV1}

\subsection{Markovian evolution of the velocity field}
Let ${\cal V}_t:=V(t,\cdot)$, $t\ge0$.

\subsubsection{State space}
\label{RKHS}
Let $H$ be a (real) Hilbert space obtained as the closure of ${\cal
  S}(\bbR^d )$ in
the norm $\|\cdot\|_{H}$ induced by the scalar product
\begin{equation}
\label{l2s}
\langle\varphi_1,\varphi_2\rangle_{H}:=\int_{\bbR^d}\hat \Gamma(k)\hat\varphi_1(k)\cdot\hat\varphi_2(k)dk,\quad
\varphi_1,\varphi_2 \in {\cal S}(\bbR^d),
\end{equation}
where $\hat\varphi_j(k)$, $j=1,2$ are the Fourier transforms of the
respective spaces.
Suppose that $({\frak e}_j)$ is an orthonormal base of $H$, i.e.
\(
\langle {\frak e}_j, {\frak e}_{j'}\rangle_{H}=\delta_{j,j'}\), \( j,j'=1,2\ldots.
\)
We have
\(
 \hat{\frak e}_j^\star(k)= \hat{\frak e}_j(-k).
\)
Suppose that ${\cal H}_1$ is the $L^2$-closure of the linear space
spanned by the random variables 
\begin{equation}
\label{w-phi}
W(\varphi;\om)=\int_{\bbR^d}V(0,x)\cdot \varphi(x)dx,\quad \varphi\in{\cal S}(\bbR^d),\quad \om\in \Om,
\end{equation}
defined over the probability space $\left(\Om,
  {\cal F},\bbP\right)$.
 It can easily be seen, by an approximation
argument, that  the  {\em isonormal} stochastic process $W:H\to {\cal H}_1$,
see \cite[Section 1.1]{Nualart}, satisfying
\begin{equation}
\label{unitary}
\bbE\big[W(\varphi_1)W(\varphi_2)\big]=\langle\varphi_1,\varphi_2\rangle_H,\quad
\varphi_1,\varphi_2\in H.
\end{equation}

Suppose that $s,m\in \bbR$.
Denote by $H_{s,m}$ the completion of ${\cal S}(\bbR^d)$ under the norm
\begin{equation}
  \label{sm}
\|\psi\|_{s,m}^2:=\int_{\bbR^d} \theta_s(x)\big|{\cal F}^{-1}\big(\hat\psi\theta_m\big)(x)\big|^2dx.
\end{equation}
Here
\begin{equation}
  \label{ts}
  \theta_s(x):=(1+|x|^2)^{s/2}, \quad s\in\bbR,
\end{equation}
and
$$
{\cal F}(g)(k)=\hat g(k)=\int_{\bbR^d} e^{-ik\cdot x}g(x)dx,\quad {\cal
  F}^{-1}(\hat g)(x)=\frac{1}{(2\pi)^d}\int_{\bbR^d} e^{ik\cdot x}\hat g(k)dk
$$ is the Fourier transform and its inverse.

Given $\varphi \in H$ define $J:H\to H_{-s.m}$ by letting
\(
J\varphi=(2\pi)^d
\mathcal F^{-1}(\hat\Gamma\hat\varphi).
\)
It has been shown in \cite[see Corollary 2.2]{K26a}
that the mapping $J:H\to H_{-s,m}$ is a Hilbert-Schmidt embedding (i.e. it
is $1-1$) for an arbitrary
$m\in\bbR$ and $s>d$.  Denote by ${\cal E}$ the
closure of  $J(H)$  in  $H_{-s,m}$, where  $m> d+2$ and $s>d$. Then,
the law $\pi$ of ${\cal V}_0$ is supported over $({\cal E},{\cal
  B}({\cal E}))$, where ${\cal
  B}({\cal E})$ is the $\si$-algebra of Borel subsets of ${\cal E}$.

Let ${\cal P}_n$ be the space of the $n$-th
degree polynomials over ${\cal E}$, defined as the $L^2(\pi)$-closure
of the linear  space
spanned by the monomials on ${\cal E}$
\begin{equation}
  \label{020112-26}
{\cal E}\ni w\mapsto \prod_{j=1}^m{\cal W}({\varphi_j};w),\quad 0\le m\le n ,\quad
\varphi_1,\ldots,\varphi_n\in H.
\end{equation}
For $m=0$, by convention, the respective monomial is 
equal $1$.
Let ${\cal H}_n:={\cal P}_n\ominus{\cal P}_{n-1}$, $n\ge1$ be the space of the $n$-th degree Hermite polynomials.
By convention ${\cal H}_0={\cal P}_0={\rm span}\,(1)$.  It is well known, see
e.g. Theorem 2.6, p. 18 of \cite{janson}, that
$L^2(\pi)=\bigoplus_{n=0}^{+\infty}{\cal H}_n$. Denote by ${\frak p}_n$ the
orthogonal 
projection onto ${\cal H}_n$ and   
\begin{equation}
  \label{fPn}
  {\frak P}_n:=\sum_{k=0}^n{\frak p}_k,\quad {\cal N}:=\sum_{k=1}^{+\infty}k{\frak p}_k.
\end{equation}
The domain $D({\cal N})$  of the operator  ${\cal N}: D({\cal N})\to
L^2(\pi)$ consists of the element $F$ such that
$\sum_{k=1}^{+\infty}k^2\|{\frak p}_kF\|_{L^2(\pi)}^2<+\infty$.

Define  ${\cal P}_n^{reg}$ as the the space of the $n$-th
degree smooth polynomials over ${\cal E}$,  as the linear  space
spanned by the monomials \eqref{020112-26} with $\varphi_1,\ldots,\varphi_n\in {\cal S}(\bbR^d)$.
Let ${\cal P}:=\bigcup_{n=0}^{+\infty}{\cal P}_n$ and ${\cal P}^{reg}:=\bigcup_{n=0}^{+\infty}{\cal P}_n^{reg}$.

On $L^p(\pi)$ for $p\in[1,+\infty)$ we define a strongly continuous group $(T_x)_{x\in\bbR^d}$ 
 by letting
\begin{equation}
\label{hn}
T_xF(w) =F(\tau_{x}w),\quad x\in\bbR^d,\quad F\in L^p(\pi), 
\end{equation}
 where $\tau_{x}w(y):=w(x+y)$, $y\in\bbR^d$. Denote by  $D=(D_1,\ldots,D_d)$ the $L^p$
generators of the group. We have
$T_x({\cal P}_n)={\cal P}_n$, and since $T_x$ is unitary on
$L^2(\pi)$, we also get $T_x({\cal H}_n)={\cal H}_n$ for all
$n\ge0$. Since $(T_x)$ is a group of  isometries, we have
\begin{equation}
  \label{011112-26}
  \langle D_mF, G\rangle_{L^2(\pi)}=-\langle F,
  D_mG\rangle_{L^2(\pi)},\quad F\in {\cal H}_{n},G\in {\cal
    H}_{n'},\quad n,n'=0,1,\ldots
  \end{equation}
  for any $m=1,\ldots,d$.

 For any $b\ge0 $  we denote
 \begin{equation}
   \label{Wb2}
{\cal W}^{b,2}(\pi)
=
\left\{
F\in L^2(\pi):
\sum_{n=1}^{+\infty}
n^b\|{\frak p}_nF\|_{L^2(\pi)}^2<+\infty
\right\}.
\end{equation}
We equip ${\cal W}^{b,2}(\pi)$ with the   norm
\begin{equation}
   \label{Wb2n}
\|F\|_{{\cal W}^{b,2}(\pi)}
:=
\left(
\|F\|_{L^2(\pi)}^2+
\sum_{n=1}^{+\infty}
n^b\|{\frak p}_nF\|_{L^2(\pi)}^2
\right)^{1/2}.
\end{equation}

\subsubsection{Construction of the transition probability semigroup}

Given $t\in\bbR$ define $S_t:H\to H$ as 
\begin{equation}
\label{012801}
\widehat{S_t\varphi}(k):=e^{-\al(k)t}\widehat\varphi(k),\quad \varphi\in
H,
\end{equation}
see V3) of Section \ref{sec1}.
The family $(S_t)_{t\ge0}$ forms 
a $C_0$-semigroup of symmetric contractions on $H$. Its minus generator is given
by 
\begin{align}
  \label{A}
&\widehat{A\varphi}(k):=\al(k)\hat\varphi(k),  \quad \varphi\in {\cal D}(A),\quad\mbox{with}\\
 &  {\cal D}(A):=[\varphi\in H:\,\int_{\bbR^d}\al^2(k) |\hat\varphi(k)|^2dk<+\infty].\notag
\end{align}

We let 
\begin{equation}
\label{022801}
P_t\big({\cal W}(\varphi;\cdot)\big)(w):={\cal W}(S_t\varphi;w),\quad t\ge0,\quad \varphi \in H.
\end{equation}
Using the second quantization procesure one extend the definition  of
$(P_t)_{t\ge0}$ to  a $C_0$-semigroup of 
$L^2(\pi)$-contractions .
Let
$
F:={\frak p}_n\left(\prod_{j=1}^n {\cal W}({\varphi_j})\right).
$
 Let
\begin{align}
  &
     \label{011807-25a}
    LF:=\lim_{t\to0+}\frac{1}{t}\big(P_tF-
    F\big),\quad F\in {\cal D}(L),\\
  &
     \label{011807-25b}
    {\cal E}_L(F):=\lim_{t\to0+}\frac{1}{t}\langle
    F-P_tF,F\rangle_{L^2(\pi)},\quad F\in{\cal D}\big({\cal E}_L\big).
  \end{align}
Here ${\cal D}(L)$ is the set of functions for which the limit in  \eqref{011807-25a}
exists in the $L^2(\pi)$ sense.
The generator $L:D(L)\to L^2(\pi)$ is self-adjoint, i.e.
\begin{equation}
  \label{s-adj}
  \langle LF,G\rangle_{L^2(\pi)}=\langle F,LG\rangle_{L^2(\pi)},\quad
  F,G\in D(L).
  \end{equation}

Furthermore ${\cal D}\big({\cal
  E}_L\big)$ is the set of functions for which the limit in \eqref{011807-25b}
is finite. We extend  the definition of ${\cal E}_L(\cdot)$ to
$L^2(\pi)$ admiting
an infinite value of   outside ${\cal D}\big({\cal E}_L\big)$. The
Markov property of $({\cal V}_t)$ can be formulated as follows.
\begin{proposition}
  
  \label{thm013101}Suppose that Hypotheses V1)-V4) are in force. Then,
   for any $F\in L^2(\pi)$  and $t\ge s$ we have
   \begin{equation}
     \label{MaP}
\bbE\left[F({\cal V}_t)\left|\right.{\cal F}_s\right]=P_{t-s}F({\cal V}_s),
\end{equation}
where $\left({\cal F}_s\right)_{s\ge0}$ is the natural filtration of
$\left({\cal V}_t\right)_{t\ge0}$.
In addition, the following estimates hold:
\begin{itemize}
\item[i)]
\begin{equation}
\label{043101}
 a n\|F\|_{L^2(\pi)}^2 \le  {\cal E}_L(F)\le  \frac{n}{a}\|F\|_{L^2(\pi)}^2,\quad F\in {\cal
  H}_n,\quad n\ge0.
\end{equation}
\item[ii)]
For any $\varphi\in H$ there exists a constant $C>0$ such that
\begin{equation}
\label{042101}
\|{\cal W}(\varphi) F\|_{L^2(\pi)}\le C{\cal E}_{L}^{1/2}(F)\|\varphi\|_H,\quad
F\in {\cal H}_n,\quad n\ge 1.
\end{equation}
 
\item[iii)] If, in addition V5) holds, then, there exists a constant $C>0$ such that
\begin{equation}
\label{033101}
\sum_{j=1}^d\|D_jF\|_{L^2(\pi)}^2\le C n{\cal E}_L(F),\quad F\in {\cal
  H}_n,\quad n\ge0.
\end{equation}
\end{itemize}
\end{proposition}
 For proofs of partis i) and ii) see \cite[Corollary 2.6 and Theorem
 2.7]{K26a}.  Proof of part iii) is presented in Appendix \ref{AppA}.

 \subsection{Markovian evolution of the Lagrangian process}

\subsection{Definition}
   \label{sec3.1}
Denote by
\begin{align}
  \label{Em}
  {\rm E}_m:=\big[w\in{\cal
  E}:\,M_m(w)<+\infty\big] ,\quad\mbox{where} \quad 
 M_m(w):=   \sup_{x\in\bbR^d}\frac{\sum_{\ell=0}^m|D^\ell
    w(x)|}{|x|+1}.
    \end{align}
Suppose that $m=1,2,\ldots$ and $\beta\in(0,1/2)$. For $T>0$, define
\begin{equation}
  \label{Mm}
M^{\beta,m}_T({\cal V})
:=
\sup_{t\in[0,T]}\sup_{x\in\bbR^d}\frac{\sum_{\ell=0}^m|D^\ell V^w(t,x)   |}{1+|x|} +\sup_{t\not=
   s\in[0,T]}\sup_{x\in\bbR^d}\frac{\sum_{\ell=0}^m|D^\ell V^w(t,x)
   -D^\ell V^w(s,x)|}{|t-s|^{\beta}(1+|x|)} .
\end{equation}
From a standard regularity theory
of Gaussian random fields, see e.g.
  \cite[Theorem 5.2, p. 120]{adler} it follows that 
the realizations of the field
  $\Big(V(t,x)\Big)_{(t,x)\in[0,+\infty)\times \bbR^{d}}$ are
  $\bbP $ a.s. $\beta$-H\"older continuous in $t$ and  $C^m$ regular in
  $x$. More precisely, for any $T>0$, $m=1,2,\ldots$ and $\beta\in(0,1/2)$ we have
  \begin{equation}
    \label{060406-25}
    \begin{split}
    &M^{\beta,m}_T( {\cal V})<+\infty,\quad
    \bbP\,\mbox{a.s.}\quad\mbox{and}\\
    &\pi\big({\rm E}_m\big)=1.
    \end{split}
\end{equation}
     Denote by $\Om_{reg}\subset \Om$ such that
   \eqref{060406-25} holds for   $\big({\cal V}_t(\om)\big)$ for all
   $T>0$ and $m\ge2$. We have $\bbP(\Om_{reg})=1$. Suppose that
   $m\ge2$, $\beta\in(0,1/2)$. For a given   $\om\in \Om_{reg}$
define the tracer trajectory $\big(x(t;{\cal V})\big)$ as the solution of an ordinary differential
equation \eqref{ODE1}.  We also have
$M_m\big({\cal V}_0(\om)\big)<+\infty$ and  $M^{\beta,m}_T( {\cal
  V}(\om))<+\infty$ for any $T>0$. We let 
\begin{equation}
  \label{etat}
  \eta_t:=\tau_{x(t)}{\cal V}_t(\om)
\end{equation}
an ${\cal E}$-valued stochastic process over $(\Om,{\cal
  F},\bbP)$. This process is often referred to as a {\em Lagrangian},
or {\em environment} process.
For any $F\in
L^\infty(\pi)$ and $h\ge0$ we let
  \begin{equation}
    \label{070406-25a}
     Q_hF(w)=\bbE\Big[F\big(\eta_{h}\big)\Big|{\cal V}_0=w\Big],\quad\pi\,\mbox{a.s.},
   \end{equation}
 The following result is shown in \cite[Propositions 4.1 and 4.2 and
 Theorem 4.3]{K26a}
   \begin{proposition}
     \label{prop040411-26}
     Operator $Q_h$ is well defined, i.e. for any $A\in {\cal
       B}\big({\cal E}\big)$ such that $\pi(A)=0$ we have
     \begin{equation}
       \label{030411-26}
       \int_{\cal E}Q_h1_A(w)\pi(dw)=0,\quad h\ge0.
     \end{equation}
     The family of operators $Q_t:L^\infty(\pi)\to L^\infty(\pi)$,
         $t\ge0$ satisfies
         \begin{itemize}
         \item[i)] $Q_0=I$,
           \item[ii)] $Q_t F\ge0$, if $F\ge0$, $F\in L^\infty(\pi)$ and
             $Q_t1=1$, $t\ge0$ and
             \item[iii)] $Q_{t+s}=Q_tQ_s$, $t,s,\ge0$.
             \end{itemize}
      Moreover,       the process $(\eta_t)_{t
    \ge0}$ is Markovian, in the following sense for any $F\in L^\infty(\pi)$ we have
  \begin{equation}
    \label{070406-25}
    \bbE_w\Big[F\big(\eta_{t+s}\big)\Big|{\cal
      F}_s\Big]=Q_tF\big({\eta}_{s}\big),\quad t,s\ge0.
  \end{equation}
     \end{proposition}

Suppose that $\Phi\in L^1(\pi)$ is such that $\Phi\ge0$ and
  $\int_{\cal E}\Phi d\pi=1$. Then,    there exists a unique density  denoted by
$ Q_t^\star \Phi$ such that
$$
\int_{\cal E} F Q_t^\star \Phi  d\pi=\int_{\cal E}Q_tF\Phi d\pi,\,t\ge0.
$$
Where  $Q_t^\star  L^1(\pi)\to L^1(\pi)$ is a linear operator. The family of operators $Q_t^\star:L^1(\pi)\to L^1(\pi)$,
         $t\ge0$ 
  satisfies:
         \begin{itemize}
         \item[i)] $Q^\star_0=I$,
           \item[ii)] $Q_t^\star \Phi  \ge0$, if $\Phi  \ge0$, $\Phi  \in L^1(\pi)$ and
             $\int_{\cal E}Q_t^\star \Phi  d\pi =\int_{\cal E}\Phi  
             d\pi $, $t\ge0$, $\Phi  \in L^1(\pi)$ and
             \item[iii)] $Q_{t+s}^\star =Q_t^\star Q_s^\star $, $t,s,\ge0$.
           \end{itemize}
Condition ii) implies that each $Q_t^\star$ is a contraction on $L^1(\pi)$.
Moreover, the family $(Q_t^\star)_{t\geq 0}$ forms a strongly
  continuous contraction semigroup on $L^1(\pi)$, i.e.
  \begin{equation}
    \label{eq:strong-continuity-Q-star}
    \lim_{t\to 0^+}
    \|Q_t^\star\Phi-\Phi\|_{L^1(\pi)}=0,
    \qquad \Phi\in L^1(\pi),
  \end{equation}
  see \cite[Proposition 4.4]{K26a}.

  The following result has been shown in \cite[Theorem 6.4]{K26a}.
  \begin{theorem}
  \label{thm010812-26} Under the assumptions V1)-V4)  there exists a unique density $\Phi_*$, w.r.t. the
  measure $\pi$,  that is invariant under the semigroup
  $\big(Q_t^\star\Big)_{t\ge0}$. Moreover,  we have $\int_{\cal
    E}\Phi_*\log \Phi_*d\pi<+\infty$ and $\Phi_*>0$, $\pi$-a.e. In
  consequence,  the
  corresponding invariant measure $d\nu_*=\Phi_*d\pi$ is invariant and
  ergodic  under the Lagrangian dynamics.  
  \end{theorem}

\subsection{Integrability of the invariant density under condition V5)}

\medskip

It turns out that under the assumption V5) we can show better
integrability of the invariant density $\Phi_*$.
\begin{theorem}
\label{thm010812-26a} 
Assume that conditions V1)-V5) are satisfied. Then,
\begin{equation}
\label{041112-26}
\int_{\cal E} \Phi_*^2\log^+ \Phi_*\,d\pi<+\infty.
\end{equation}
\end{theorem}
The proof of this result is quite technical and we postpone it till
Section \ref{sec7}.

\section{The $L^p(\nu_*)$ semigroup and its properties}

\label{sec3}

\begin{proposition}
The operators $(Q_t)_{t\geq 0}$ can be extended to form
a $C_0$-semigroup of contractions on $L^p(\nu_*)$ for any
$p\in[1,+\infty)$.
\end{proposition}
\begin{proof}
The fact that $(Q_t)_{t\geq 0}$ can be extended to a semigroup
of contractions on $L^p(\nu_*)$ follows from Jensen's inequality
and the invariance of $\nu_*$ under the Lagrangian dynamics.

To prove strong continuity, suppose first that
$F\in C_b({\cal E})$. By virtue of the continuity of the
trajectories of the Lagrangian process in ${\cal E}$,
Jensen's inequality and the dominated convergence theorem,
we obtain
\begin{align*}
\|Q_tF-F\|_{L^p(\nu_*)}^p
&\leq \mathbb E_{\nu_*}
\left[|F(\eta_t)-F(\eta_0)|^p\right]
\longrightarrow 0,\qquad \mbox{as }t\to 0+.
\end{align*}
Since ${\cal E}$ is a separable Hilbert space and $\nu_*$
is a Borel probability measure on ${\cal E}$,
the space $C_b({\cal E})$ is dense in $L^p(\nu_*)$.
The conclusion follows by contractivity and a density
argument.
\end{proof}

\medskip

  Suppose that $p\in[1,+\infty)$.
Denote by ${\cal L}_p:D({\cal L}_p)\to L^p(\nu_*)$ the $L^p$-generator of
$\big(Q_t\big)$. In the special case when $p=2$ we shall write ${\cal
  L}:={\cal L}_2$.


\subsection{Graded sector condition}

Define an operator ${\cal L}^o:{\cal P}\to {\cal P}$ by letting
  \begin{equation}
    \label{012511-26}
    \begin{split}
    &{\cal L}^oF=LF+{\cal S}F+{\cal A}F,\quad \mbox{where}\\
    &
    {\cal S}F:=-\frac12 \big(\nabla \cdot  {\cal V} \big)F,\\
  &   {\cal
    A}F:= {\cal V} \cdot\nabla  F +\frac12(\nabla \cdot  {\cal V}
  )F,\quad F\in {\cal P}.
  \end{split}
  \end{equation}
  Here $L$ is given by \eqref{011807-25a}. Using \eqref{011112-26} and
  \eqref{s-adj} we conclude that  ${\cal S}:{\cal P}\to {\cal P}$ and
  ${\cal A}:{\cal P}\to {\cal P}$ are symmetric and antisymmetric
  operators in the scalar product $\langle\cdot,
  \cdot\rangle_{L^2(\pi)}$, respectively  
and
\begin{equation}
  \label{011512-26}
{\cal S}{\cal H}_n,\ {\cal A}{\cal H}_n
\subseteq
{\cal H}_{n-1}\oplus{\cal H}_{n+1},
\qquad n\geq 1.
\end{equation}

Recall that ${\frak p}_n$ is the orthogonal projection onto ${\cal H}_n$.
 
\begin{proposition}\label{prop:weighted-coercivity}
Suppose that the field satisfes assumptions V1)-V5).
Then, for any $b\geq 0$ and $\varepsilon>0$, there
exists a constant $C_{b,\varepsilon}>0$ such that
\begin{equation}\label{eq:weighted-coercivity}
\begin{split}
-\sum_{n=1}^{+\infty}n^{2b}
\langle{\frak p}_n{\cal L}^oF,{\frak p}_nF\rangle_{L^2(\pi)}
 \geq
(1-\varepsilon)
\sum_{n=1}^{+\infty}n^{2b}{\cal E}_L({\frak p}_nF)
-C_{b,\varepsilon}\|F\|_{L^2(\pi)}^2
\end{split}
\end{equation}
for any $F\in{\cal P}$ satisfying ${\frak p}_0F=0$.
\end{proposition}

\begin{proof}
For the sake of brevity, we write
\[
F_n:={\frak p}_nF,\qquad
{\cal E}_n:={\cal E}_L(F_n),\qquad
t_n:=n^b,\qquad n\geq 1.
\]
All scalar products and norms appearing below
are taken in $L^2(\pi)$.

Since ${\frak p}_0F=0$, we obtain
\begin{equation}\label{eq:weighted-coercivity-identity}
-\sum_{k=1}^{+\infty}t_n^2
\langle{\frak p}_n{\cal L}^oF,F_n\rangle
=
\sum_{k=1}^{+\infty}t_n^2 {\cal E}_n-I_S-I_A,
\end{equation}
where
\begin{equation}\label{eq:weighted-coercivity-S}
I_S:=
\sum_{n=1}^{+\infty}
(t_n^2+t_{n+1}^2)
\langle {\cal S} F_n,F_{n+1}\rangle_{L^2(\pi)}
\end{equation}
and
\begin{equation}\label{eq:weighted-coercivity-A}
I_A:=
\sum_{n=1}^{+\infty}
(t_{n+1}^2-t_n^2)
\langle {\cal A} F_n,F_{n+1}\rangle.
\end{equation}
Recall, see \eqref{043101}, that
\begin{equation}\label{eq:weighted-coercivity-OU}
an\|F_n\|_{L^2(\pi)}^2
\leq {\cal E}_n
\leq \frac{n}{a}\|F_n\|_{L^2(\pi)}^2,
\qquad k\geq 1.
\end{equation}
Furthermore, by virtue of the standard estimates
on multiplication by elements of the first chaos, see \cite[Theorem 13.7]{janson},
we have
\begin{equation}\label{eq:weighted-coercivity-S-bound}
|\langle {\cal S} F_n,F_{n+1}\rangle|
\leq
\frac{\rho_*}{2}\sqrt{n+1}
\|F_n\|_{L^2(\pi)}\|F_{n+1}\|_{L^2(\pi)}.
\end{equation}
Consequently, using
\eqref{eq:weighted-coercivity-OU}, we obtain
\[
|\langle {\cal S} F_n,F_{n+1}\rangle|
\leq
\frac{\rho_*}{2a\sqrt{n}}
\sqrt{{\cal E}_n {\cal E}_{n+1}}= 
\frac{ \rho_*u_nu_{n+1}}
{2a\sqrt{n}\,t_nt_{n+1}}
.
\]
Here
\(
u_n:=t_n\sqrt{{\cal E}_n}\),  \(n\geq 1.
\)
It follows from \eqref{eq:weighted-coercivity-S}
that
\begin{align*}
&|I_S|
\leq
\frac{\rho_*}{2a}
\sum_{n=1}^{+\infty}
\frac{t_n^2+t_{n+1}^2}
{\sqrt{n}\,t_nt_{n+1}}
u_nu_{n+1}\\
&=
\frac{\rho_*}{2a}
\sum_{n=1}^{+\infty}
\frac{1}{\sqrt{n}}
\left[
\left(1+\frac{1}{n}\right)^b
+
\left(1+\frac{1}{n}\right)^{-b}
\right]u_nu_{n+1} \leq
\frac{\rho_*}{2a}\big(2^b+1\big)\sum_{n=1}^{+\infty}
\frac{u_nu_{n+1}}{\sqrt{n}}.
\end{align*}

On the other hand, by virtue of \eqref{033101}, there exists a constant
$C>0$ such that
\[
\|{\cal A}F_n\|_{L^2(\pi)}\leq Cn^{3/2}\|F_n\|_{L^2(\pi)},
\qquad n\geq 1.
\]
Using again \eqref{eq:weighted-coercivity-OU},
we conclude that
\begin{align*}
|\langle{\cal A}F_n,F_{n+1}\rangle_{L^2(\pi)}|
\leq
Cn^{3/2}\|F_n\|_{L^2(\pi)}\|F_{n+1}\|_{L^2(\pi)} \leq
C'\sqrt{n}\sqrt{{\cal E}_n {\cal E}_{n+1}}.
\end{align*}
Since
\[
0\leq t_{n+1}^2-t_n^2
=(n+1)^{2b}-n^{2b}
\leq C_bn^{2b-1},
\qquad n\geq 1,
\]
for some constant $C_b$, depending only on $b$, 
it follows from \eqref{eq:weighted-coercivity-A}
that
\begin{align*}
|I_A|
&\leq
C_b\sum_{n=1}^{+\infty}
n^{2b-1/2}\sqrt{{\cal E}_n {\cal E}_{n+1}} =
C_b\sum_{n=1}^{+\infty}
\frac{n^{2b-1/2}}{t_nt_{n+1}}
u_nu_{n+1} \leq
C_b\sum_{n=1}^{+\infty}
\frac{u_nu_{n+1}}{\sqrt{n}}.
\end{align*}
Combining the estimates of $I_S$ and $I_A$,
we obtain
\begin{equation}\label{eq:weighted-coercivity-remainder}
|I_S|+|I_A|
\leq
C_b\sum_{n=1}^{+\infty}
\frac{u_nu_{n+1}}{\sqrt{n}}.
\end{equation}
Given $\varepsilon>0$, choose $n_0\geq 1$
sufficiently large so that
\(
\frac{C_b}{\sqrt{n}}\leq\varepsilon,\)
\( n\geq n_0.
\)
Splitting the sum on the right hand side of
\eqref{eq:weighted-coercivity-remainder}
into the contributions corresponding to
$n<n_0$ and $n\geq n_0$, and using the inequality
$2u_nu_{n+1}\leq u_n^2+u_{n+1}^2$, we obtain
\begin{align*}
|I_S|+|I_A|
&\leq
C_b\sum_{n=1}^{n_0-1}
\frac{u_nu_{n+1}}{\sqrt{n}}
+
\varepsilon\sum_{k=n_0}^{+\infty}u_n^2 \leq
C'_{b,\varepsilon}\sum_{n=1}^{n_0}{\cal E}_n
+
\varepsilon\sum_{n=1}^{+\infty}n^{2b}{\cal E}_n.
\end{align*}
Here the constant $C'_{b,\varepsilon}$ depends only on the choice of
$\varepsilon$ and $b$.
Thanks to the upper bound appearing in
\eqref{eq:weighted-coercivity-OU}, we have
\[
\sum_{n=1}^{n_0}{\cal E}_n
\leq
\frac{n_0}{a}\sum_{n=1}^{n_0}\|F_n\|_{L^2(\pi)}^2
\leq
\frac{n_0}{a}\|F\|_{L^2(\pi)}^2.
\]
Consequently,   for some constant $C_{b,\varepsilon}$ depending only
on  
$\varepsilon$ and $b$, we have
\[
|I_S|+|I_A|
\leq
\varepsilon\sum_{n=1}^{+\infty}n^{2b}{\cal E}_n
+
C_{b,\varepsilon}\|F\|_{L^2(\pi)}^2.
\]
Substituting the above estimate into
\eqref{eq:weighted-coercivity-identity},
we obtain \eqref{eq:weighted-coercivity}.
\end{proof}

  \subsection{Formula for ${\cal L}_pF$ for $F\in {\cal P}^{\rm reg}$}

Recall that   ${\cal P}_n^{reg}=\bigcup_{n=0}^{+\infty}{\cal
  P}_n^{reg}$ is the the space of smooth polynomials over ${\cal E}$,
where ${\cal
  P}_n^{reg}$ is the linear  space
spanned by the monomials  
$$
w\mapsto \prod_{j=1}^m{\cal W}({\varphi_j};w),\quad 0\le m\le n ,\quad
\varphi_1,\ldots,\varphi_n\in {\cal S}(\bbR^d).
$$
\begin{proposition}
  \label{prop012511-26}
  Suppose that $p\in[1,+\infty)$.
  We have ${\cal P}\subset D({\cal L}_p)$ and
  \begin{equation}
    \label{042511-26}
    {\cal L}_pF={\cal L}^oF,\quad F\in {\cal P}  .
\end{equation}
  \end{proposition}
  \begin{proof}
    We present the argument in the case $p=2$. The proof in the
    general case is virtually the same.
Suppose that $F\in\mathcal P^{\rm reg}$. Since both $F$ and
$\mathcal L^oF$ are finite degree Gaussian polynomials, by
hypercontractivity we have
\(
F,\mathcal L^oF\in L^p(\pi)\),  \(p\in[1,+\infty).
\)
Recall that $\Phi_*\in L^2(\pi)$. By the Cauchy--Schwarz
inequality, for any $G\in L^4(\pi)$ we have
\begin{equation}
  \label{011412-26}
\|G\|_{L^2(\nu_*)}^2
=\int_E G^2\Phi_*\,d\pi
\leq
\|\Phi_*\|_{L^2(\pi)}\|G\|_{L^4(\pi)}^2.
\end{equation}
In particular,
\(
F,\mathcal L^oF\in L^2(\nu_*).
\)

Consider the process $(\eta_t)_{t\geq 0}$ starting at
the invariant measure $\nu_*$. Applying It\^o's formula
to $F(\eta_t)$, we obtain
\[
F(\eta_t)-F(\eta_0)
=
\int_0^t\mathcal L^oF(\eta_s)\,ds+M_t^F,
\qquad t\geq 0,
\]
where $(M_t^F)_{t\geq 0}$ is a continuous local martingale
whose quadratic variation is given by
\[
\langle M^F\rangle_t
=
\int_0^t\Gamma(F)(\eta_s)\,ds,
\]
with
\(
\Gamma(F):=\mathcal L^o(F^2)-2F\mathcal L^oF.
\)
Since $\Gamma(F)$ is a non-negative finite degree
Gaussian polynomial, it belongs to $L^1(\nu_*)$, cf \eqref{011412-26}.
By the stationarity of $(\eta_t)_{t\geq 0}$, we have
\[
\mathbb E_{\nu_*}\langle M^F\rangle_t
=
t\int_E\Gamma(F)\,d\nu_*<+\infty.
\]
Consequently, $(M_t^F)_{t\geq 0}$ is a square integrable
martingale.

Taking the conditional expectation with respect to
$\sigma(\eta_0)$ and using the Markov property of
$(\eta_t)_{t\geq 0}$, we conclude that
\[
Q_tF-F=\int_0^t Q_s\mathcal L^oF\,ds.
\]
  Hence,
\begin{align*}
\left\|
\frac{Q_tF-F}{t}-\mathcal L^oF
\right\|_{L^2(\nu_*)}
 \leq
\frac{1}{t}\int_0^t
\left\|Q_s\mathcal L^oF-\mathcal L^oF
\right\|_{L^2(\nu_*)}\,ds
\longrightarrow 0,
\qquad \text{as }t\to 0+,
\end{align*}
by the strong continuity of the semigroup $(Q_t)_{t\geq 0}$
in $L^2(\nu_*)$.
This proves that $F\in D(\mathcal L)$ and
$\mathcal L F=\mathcal L^oF$ for $F\in {\cal P}^{reg}$.

Suppose now that $F\in{\cal P}_n$ and choose
$(F_j)\subset {\cal P}_n^{ reg}$ such that
\[
 F_j\longrightarrow F\quad\text{in }L^2(\pi),\quad\mbox{as}\, j\to+\infty.
\]
Since ${\cal L}^o$ is bounded  as an operator from ${\cal P}_n$ to 
 ${\cal P}_{n+1}$, we have
\[
 {\cal L}^o  F_j\longrightarrow {\cal L}^o F
 \quad\text{in }L^2(\pi).
\]
By hypercontractivity, the convergences also hold in $L^{2p}(\pi)$.
Consequently, using $\Phi_*\in L^2(\pi)$, they hold in
$L^p(\nu_*)$.
Closedness of the generator ${\cal L}_p$ then yields
\[
 {\cal P}\subseteq D({\cal L}_p)\qquad\mbox{and}\quad 
 {\cal L}_p F={\cal L}^o F,\quad F\in {\cal P}.
\]
\end{proof}

\section{Construction of the corrector}

\label{sec4}

\subsection{Definition of $\la$-corrector}
We define ${\cal V}=({\cal V}_1,\ldots, {\cal V}_d) :{\cal E}\to
\bbR^d$ by letting
$$
{\cal V}_\ell(w):=w_\ell(0),\quad w\in {\cal E},\quad \ell=1,\ldots,d.
$$
We have ${\cal V}_\ell\in L^p(\nu_*)$ for any $p\in[1,+\infty)$.
Indeed, note that by the Cauchy-Schwarz inequality
\begin{align*}
 \int_{\cal E} |{\cal V}_\ell|^pd\nu_*=\int_{\cal E} |{\cal
  V}_\ell|^p\Phi_*d\pi\le \Big(\int_{\cal E} |{\cal
  V}_\ell|^{2p}d\pi\Big)^{1/2}\Big(\int_{\cal E}\Phi_*^2d\pi\Big)^{1/2}<+\infty
  \end{align*}

Suppose that $\la>0$. Define $\chi_{\la,\ell}\in D({\cal L}_p)$ the
unique solution of the equation
\begin{equation}
  \label{lac}
 (\la-{\cal L}_p) \chi_{\la,\ell}={\cal V}_\ell,\quad \ell=1,2,\ldots,d.
\end{equation}
Note that  $\chi_{\la,\ell}$ does not depepnd on the choice of $p\in[1,+\infty)$

  \subsection{Properties   of $\chi_{\la,\ell}$}

From the definition we know that $\chi_{\la,\ell}\in L^2(\nu_*)$. What
is not clear is whether  $\chi_{\la,\ell}\in
  L^2(\pi)$ and this is the fact that  we show in the following.
 For $\lambda>0$  we construct $\phi_{\la,\ell}\in
  L^2(\pi)$ such that
  \begin{align*}
    &
      \phi_{\la,\ell}=\sum_{n=1}^{+\infty}\phi_{\la,\ell}^{(n)},\quad\mbox{where} \quad
      \phi_{\la,\ell}^{(n)}={\frak p}_n \phi_{\la,\ell}
  \end{align*}
  whose projections $\phi_{\la,\ell}^{(n)}$ satisfy 
  \begin{align}\label{022511-26}
  &\la \phi_{\la,\ell}^{(1)}- L \phi_{\la,\ell}^{(1)}-\frak p_1 {\cal
S}\phi_{\la,\ell}^{(2)} -\frak p_1 {\cal
A} \phi_{\la,\ell}^{(2)}={\cal V}_p ,\nonumber\\
&\la \phi_{\la,\ell}^{(n)}-L \phi_{\la,\ell}^{(n)}-\frak p_n {\cal S} \phi_{\la,\ell}^{(n-1)}-\frak p_n{\cal
S} \phi_{\la,\ell}^{(n+1)} 
    -\frak p_n{\cal A} \phi_{\la,\ell}^{(n-1)}-\frak p_n{\cal
A} \phi_{\la,\ell}^{(n+1)}= 0,\quad\ n= 2,3,\ldots. 
  \end{align}
Using the projection ${\frak P}_N$ onto the space of the $N$-th degree
polynomials,   we could rewrite \eqref{022511-26} in the form
\begin{align*}
&(\la-{\cal L}_1){\frak
                 P}_N\phi_{\la,\ell}={\cal V}_\ell-R_N, \quad\mbox{where}\\
  &
    R_N:=({\cal
    S}+{\cal A}) \phi_{\la,\ell}^{(N)}-{\frak p}_N({\cal S}+{\cal A}) \phi_{\la,\ell}^{(N+1)}.
\end{align*}
Suppose that we can show that $R_N$ vanishes in the $L^2(\pi)$ norm, as $N\to+\infty$. This, in turn
would imply that its  $L^1(\nu_*)$ norm vanishes and, as a result, ${\frak
                 P}_N\phi_{\la,\ell}$ tend in the graph norm of ${\cal
                 L}_1$ to $\phi_{\la,\ell}$. From the uniqueness of
               solution of \eqref{lac} for $p=1$ we would conclude
               that $\phi_{\la,\ell}=\chi_{\la,\ell}$.

To show the existence of a solution to \eqref{022511-26} fix $N\ge2$
and consider the equations
\begin{align}\label{022511-26N}
  &\la \tilde\phi_{\la,\ell}^{(1,N)}- L \tilde\phi_{\la,\ell}^{(1,N)}-\frak p_1 {\cal
S}\tilde\phi_{\la,\ell}^{(2,N)} -\frak p_1 {\cal
A} \tilde\phi_{\la,\ell}^{(2,N)}={\cal V}_p ,\nonumber\\
&\la \tilde\phi_{\la,\ell}^{(n,N)}-L \tilde\phi_{\la,\ell}^{(n,N)}-\frak p_n {\cal S} \tilde\phi_{\la,\ell}^{(n-1,N)}-\frak p_n{\cal
S} \tilde\phi_{\la,\ell}^{(n+1,N)} 
                                                     -\frak p_n{\cal A} \tilde\phi_{\la,\ell}^{(n-1,N)}\notag\\
  &-\frak p_n{\cal
    A} \tilde\phi_{\la,\ell}^{(n+1,N)}= 0,\quad\ n= 2,3,\ldots,N-1, \notag\\
  &\la \tilde\phi_{\la,\ell}^{(N,N)}-L \tilde\phi_{\la,\ell}^{(N,N)}-\frak p_N {\cal S} \tilde\phi_{\la,\ell}^{(N-1,N)}   -\frak p_N{\cal A} \tilde\phi_{\la,\ell}^{(N-1,N)}
  = 0.
\end{align}
\begin{lemma}
  \label{lm022611-26}
  Equation \eqref{022511-26N} has a unique solution
  $\big(\tilde\phi_{\la,\ell}^{(n,N)}\big)_{n=1,\ldots,N}$ in $L^2(\pi)$
  for each $\ell=1,\ldots,d$. In addition,
  \begin{equation}\label{052611-26}
\sup_{\lambda>0}\sup_{N\geq 2}
\sum_{n=1}^N n
\|\widetilde\phi_{\lambda,\ell}^{(n,N)}\|_{L^2(\pi)}^2
\leq
\frac{\|{\cal V}_\ell\|_{L^2(\pi)}^2}{(a-\rho_*)^2}.
\end{equation}
  \end{lemma}

\begin{proof}
By virtue of (\ref{043101}) equipped with the above
scalar product, is a Hilbert space.
Define the bilinear form
\[
\begin{split}
{\cal B}_{\lambda,N}(F,G)
&:=\lambda\langle F,G\rangle_{L^2(\pi)}
+{\cal E}_L(F,G) -\langle {\cal S} F,G\rangle_{L^2(\pi)}
-\langle {\cal A} F,G\rangle_{L^2(\pi)},
\end{split}
\]
for $F,G\in{\cal P}_N^o$, where \(
  {\cal P}_N^o:=\bigoplus_{n=1}^N{\cal H}_n
\).
By virtue of the compactness of the spectral
support, see \eqref{supp-K1}, and the estimates on multiplication
by elements of the first chaos, see \cite[Theorem 13.7]{janson}, we have
\begin{equation}
  \label{041512-26}
  \begin{split}
    &\|{\cal S} F\|_{L^2(\pi)}
\leq Cn^{1/2}\|F\|_{L^2(\pi)}
\quad\mbox{
and}\\
&
\|{\cal A} F\|_{L^2(\pi)}
\leq Cn^{3/2}\|F\|_{L^2(\pi)},
\qquad F\in{\cal H}_n,\quad n\geq 1.
\end{split}
\end{equation}
Consequently, for each fixed $N\geq 1$,
there exists a constant $C_N>0$ such that
\[
\|{\cal S}F\|_{L^2(\pi)}+\|{\cal A}F\|_{L^2(\pi)}
\leq C_N\|F\|_{L^2(\pi)},
\qquad F\in{\cal P}_N^o.
\]
It follows that the bilinear form
${\cal B}_{\lambda,N}$ is bounded on
${\cal P}_N^o\times{\cal P}_N^o$.

On the other hand, by virtue of the
antisymmetry of ${\cal A}$, we have
\[
{\cal B}_{\lambda,N}(F,F)
=
\lambda\|F\|_{L^2(\pi)}^2
+{\cal E}_L(F)
-\langle {\cal S}F,F\rangle_{L^2(\pi)}.
\]
Let $F_n:={\frak p}_nF$, $n=1,\ldots,N$.
Using the symmetry of $ {\cal S}$, the fact that
\(
 {\cal S}{\cal H}_n
\subseteq{\cal H}_{n-1}\oplus{\cal H}_{n+1},
\) and \eqref{eq:weighted-coercivity-S-bound}
we obtain, 
\begin{align*}
&|\langle  {\cal S} F,F\rangle_{L^2(\pi)}|
\leq
2\sum_{n=1}^{N-1}
|\langle  {\cal S} F_n,F_{n+1}\rangle_{L^2(\pi)}| \leq
\rho_*\sum_{n=1}^{N-1}
\sqrt{n+1}\|F_n\|_{L^2(\pi)}
\|F_{n+1}\|_{L^2(\pi)}\\
&\leq
\rho_*\|F\|_{L^2(\pi)}
\left(
\sum_{n=1}^N n\|F_n\|_{L^2(\pi)}^2
\right)^{1/2} \leq
\frac{\rho_*}{a}{\cal E}_L(F).
\end{align*}
Consequently,
\begin{equation}\label{eq:truncated-form-coercivity}
{\cal B}_{\lambda,N}(F,F)
\geq
\lambda\|F\|_{L^2(\pi)}^2
+
\left(1-\frac{\rho_*}{a}\right)
{\cal E}_L(F),
\qquad F\in{\cal P}_N^o.
\end{equation}
Since $\rho_*<a$, the bilinear form
${\cal B}_{\lambda,N}$ is coercive on
${\cal P}_N^o$, with a coercivity constant
independent of both $N$ and $\lambda$.
By the Lax--Milgram theorem, there exists
a unique element
$\widetilde\phi_{\lambda,\ell}^{(N)}\in{\cal P}_N^o$
such that
\begin{equation}\label{eq:truncated-variational-equation}
{\cal B}_{\lambda,N}
(\widetilde\phi_{\lambda,\ell}^{(N)},G)
=
\langle {\cal V}_\ell,G\rangle_{L^2(\pi)},
\qquad G\in{\cal P}_N^o.
\end{equation}
Since $L$ leaves each chaos invariant and
\(
{\cal E}_L(F,G)
=-\langle LF,G\rangle_{L^2(\pi)},\) for 
\(F,G\in{\cal P}_N^o,
\)
the above equation is equivalent to
\begin{equation}
  \label{012711-26}
\lambda\widetilde\phi_{\lambda,\ell}^{(N)}
-L\widetilde\phi_{\lambda,\ell}^{(N)}
-{\frak P}_N({\cal S}+{\cal A})\widetilde\phi_{\lambda,\ell}^{(N)}
={\cal V}_\ell.
\end{equation}
Applying the projections ${\frak p}_n$,
$n=1,\ldots,N$, to the above equation
we conclude that
\[
\widetilde\phi_{\lambda,\ell}^{(n,N)}
:=
{\frak p}_n\widetilde\phi_{\lambda,\ell}^{(N)},
\qquad n=1,\ldots,N,
\]
is the unique solution of (\ref{022511-26N}).

Finally, letting
$G=\widetilde\phi_{\lambda,\ell}^{(N)}$
in \eqref{eq:truncated-variational-equation}
and using \eqref{eq:truncated-form-coercivity},
we obtain
\[
\begin{split}
&\lambda
\|\widetilde\phi_{\lambda,\ell}^{(N)}\|_{L^2(\pi)}^2
+
\left(1-\frac{\rho_*}{a}\right)
{\cal E}_L(\widetilde\phi_{\lambda,\ell}^{(N)}) \leq
\frac{1}{\sqrt a}\|{\cal V}_\ell\|_{L^2(\pi)}
{\cal E}_L(\widetilde\phi_{\lambda,\ell}^{(N)})^{1/2}.
\end{split}
\]
Hence,
\begin{equation}\label{eq:truncated-uniform-energy-bound}
\sup_{\lambda>0}\sup_{N\geq 2}
{\cal E}_L(\widetilde\phi_{\lambda,\ell}^{(N)})
\leq
\frac{a}{(a-\rho_*)^2}
\|{\cal V}_\ell\|_{L^2(\pi)}^2
\end{equation}
and \eqref{052611-26} follows.
\end{proof}

\medskip

\medskip

Thanks to \eqref{052611-26} we conclude that
$(\widetilde\phi_{\lambda,\ell}^{(N)})_{N\ge1}$, defined in \eqref{eq:truncated-variational-equation}, is bounded in $L^2(\pi)$.
\begin{lemma}
  \label{lm012711-26}
  The sequence $(\widetilde\phi_{\lambda,\ell}^{(N)})_{N\ge1}$ is
  convergent in $L^2(\pi)$ as $N\to+\infty$ to an element
  $ \phi_{\lambda,\ell} \in L^2(\pi)$. In addition, for any $b\ge0$ we have
  \begin{equation}
    \label{021512-26}
\lim_{N\to+\infty}\sup_{\lambda>0}
\sum_{n=1}^{+\infty}n^{2b}
\left\|
{\frak p}_n\left(
\phi_{\lambda,\ell}^{(N)}
-\phi_{\lambda,\ell}
\right)
\right\|_{L^2(\pi)}^2=0.
\end{equation}
\end{lemma}
\begin{proof}
For brevity, we write
\(
F_N:=\widetilde\phi_{\lambda,\ell}^{(N)}
\), \( F_{N,n}:={\frak p}_nF_N.
\)


Fix an arbitrary $b\geq 0$. Taking the scalar product
of \eqref{012711-26}  with ${\cal N}^{2b}F_N$, cf \eqref{fPn},
and using the fact that
\(
\Pi_N{\cal N}^{2b}F_N={\cal N}^{2b}F_N,
\)
we obtain
\begin{align*}
&\lambda\|{\cal N}^bF_N\|_{L^2(\pi)}^2
-\langle{\cal L}^oF_N,{\cal N}^{2b}F_N\rangle_{L^2(\pi)}
 =
\langle {\cal V}_\ell,{\cal N}^{2b}F_N\rangle_{L^2(\pi)}
=\langle {\cal V}_\ell,F_N\rangle_{L^2(\pi)}.
\end{align*}
The last equality follows from the fact that
${\cal V}_\ell\in{\cal H}_1$.

Applying the weighted coercivity estimate (\ref{eq:weighted-coercivity})
with $\varepsilon=1/2$, we conclude that
\begin{align*}
\lambda\|{\cal N}^bF_N\|_{L^2(\pi)}^2
+\frac12{\cal E}_L({\cal N}^bF_N)
 \leq
C_b\|F_N\|_{L^2(\pi)}^2
+\|{\cal V}_\ell\|_{L^2(\pi)}\|F_N\|_{L^2(\pi)}.
\end{align*}
Thanks to the uniform bound (\ref{052611-26} ), the right hand side
of the above inequality is bounded independently of
$N\geq 2$ and $\lambda>0$.

Consequently, by virtue of (\ref{043101}), we obtain
\begin{equation}\label{eq:uniform-weighted-corrector}
\sup_{\lambda>0}\sup_{N\geq 2}
\sum_{n=1}^N n^{2b+1}
\|F_{N,n}\|_{L^2(\pi)}^2<+\infty.
\end{equation}


Suppose that $M>N\geq 2$. Since
$F_N\in{\cal P}_N\subset{\cal P}_M$, we can write
\[
\lambda F_N-LF_N-\Pi_M({\cal S}+{\cal A})F_N
=
{\cal V}_\ell-(\Pi_M-\Pi_N)({\cal S}+{\cal A})F_N.
\]
Subtracting the above equation from the equation
satisfied by $F_M$ and letting
\(
G_{M,N}:=F_M-F_N,
\)
we obtain
\begin{equation}\label{eq:corrector-difference}
\lambda G_{M,N}-LG_{M,N}
-\Pi_M({\cal S}+{\cal A})G_{M,N}
=(\Pi_M-\Pi_N)({\cal S}+{\cal A})F_N.
\end{equation}
Since the operator ${\cal S}+{\cal A}$ couples only
neighboring chaoses, we have
\begin{equation}\label{eq:corrector-remainder}
(\Pi_M-\Pi_N)({\cal S}+{\cal A})F_N
={\frak p}_{N+1}({\cal S}+{\cal A})F_{N,N}.
\end{equation}

Taking the scalar product of
\eqref{eq:corrector-difference} with $G_{M,N}$,
using \eqref{eq:corrector-remainder} and applying
the coercivity estimate (\ref{eq:truncated-form-coercivity}), we conclude that
\begin{align*}
&\lambda\|G_{M,N}\|_{L^2(\pi)}^2
+\left(1-\frac{\rho_*}{a}\right)
{\cal E}_L(G_{M,N})
 \leq
\|{\frak p}_{N+1}({\cal S}+{\cal A})F_{N,N}\|_{L^2(\pi)}
\|G_{M,N}\|_{L^2(\pi)}.
\end{align*}
Since $G_{M,N}$ is orthogonal to constants,
the spectral gap estimate yields
\(
{\cal E}_L(G_{M,N})
\geq a\|G_{M,N}\|_{L^2(\pi)}^2.
\)
Therefore,
\begin{equation}\label{eq:corrector-difference-bound}
(\lambda+a-\rho_*)
\|G_{M,N}\|_{L^2(\pi)}
\leq
\|{\frak p}_{N+1}({\cal S}+{\cal A})F_{N,N}\|_{L^2(\pi)}.
\end{equation}

On the other hand, by the estimates used in the proof
of Lemma \ref{lm022611-26}, we have
\begin{equation}
  \label{031512-26}
\|{\frak p}_{N+1}({\cal S}+{\cal A})F_{N,N}\|_{L^2(\pi)}
\leq CN^{3/2}\|F_{N,N}\|_{L^2(\pi)}.
\end{equation}
It follows from \eqref{eq:uniform-weighted-corrector}
that
\[
\|F_{N,N}\|_{L^2(\pi)}
\leq C_bN^{-b-1/2},
\]
where the constant $C_b$ is independent of $N$
and $\lambda>0$.

Substituting the above estimates into
\eqref{eq:corrector-difference-bound}, we arrive at
\begin{equation}\label{eq:corrector-cauchy}
\|F_M-F_N\|_{L^2(\pi)}
\leq \frac{C_b}{a-\rho_*}N^{1-b},
\qquad M>N\geq 2.
\end{equation}
Provided that the weighted coercivity estimate, see \eqref{eq:weighted-coercivity}, holds
for some $b>1$, we conclude that
\[
\lim_{N\to+\infty}
\sup_{\lambda>0}\sup_{M>N}
\|F_M-F_N\|_{L^2(\pi)}=0.
\]
Hence, $(F_N)_{N\geq 2}$ is a Cauchy sequence in
$L^2(\pi)$, uniformly with respect to $\lambda>0$.
There exists therefore
$ \phi_{\lambda,\ell}\in L^2(\pi)$ such that
\[
\lim_{N\to+\infty}
\sup_{\lambda>0}
\|\widetilde\phi_{\lambda,\ell}^{(N)}
- \phi_{\lambda,\ell}\|_{L^2(\pi)}=0.
\]

\medskip
\noindent

By the strong convergence  
and Fatou's lemma, we conclude from
\eqref{eq:uniform-weighted-corrector} that
\begin{equation}\label{eq:limit-weighted-corrector}
\sup_{\lambda>0}
\sum_{n=1}^{+\infty}n^{2b+1}
\|{\frak p}_n \phi_{\lambda,\ell}\|_{L^2(\pi)}^2
<+\infty.
\end{equation}
Suppose that $0\leq\ell<b+1/2$.
Let
\(
R_N:=\widetilde\phi_{\lambda,\ell}^{(N)}
- \phi_{\lambda,\ell}.
\)
By H\"older's inequality, we have
\begin{align*}
\sum_{n=1}^{+\infty}n^{2\ell}
\|{\frak p}_nR_N\|_{L^2(\pi)}^2
 \leq
\left(
\sum_{n=1}^{+\infty}
\|{\frak p}_nR_N\|_{L^2(\pi)}^2
\right)^{1-\theta}
\left(
\sum_{n=1}^{+\infty}n^{2b+1}
\|{\frak p}_nR_N\|_{L^2(\pi)}^2
\right)^\theta,
\end{align*}
where
\(
\theta:=\frac{2\ell}{2b+1}\in[0,1).
\)
Thanks to \eqref{eq:uniform-weighted-corrector}
and \eqref{eq:limit-weighted-corrector}, the second
factor on the right hand side is bounded uniformly
with respect to $N\geq 2$ and $\lambda>0$.
The first factor converges to zero, as
$N\to+\infty$, uniformly with respect to $\lambda>0$.
This shows \eqref{021512-26}.
\end{proof}

\medskip

We have the following.
\begin{lemma}
  \label{lm022711-26}
  Suppose that $\lambda>0$. 
  Then, $(\widetilde\phi_{\lambda,\ell}^{(N)})_{N\ge1}\subset D({\cal
    L}_1)$ is convergent in the graph norm of the generator ${\cal
    L}_1$,    as $N\to+\infty$. In conclusion we have  to an element
  $ \phi_{\lambda,\ell} \in D({\cal
    L}_1)$ and it satisfies
  \begin{equation}
  \label{lac1}
 (\la-{\cal L}_1) \phi_{\lambda,\ell} ={\cal V}_\ell,\quad \ell=1,2,\ldots,d.
\end{equation}
\end{lemma}

\begin{proof}
As before, for brevity, denote
\(
F_N:=\widetilde\phi_{\lambda,\ell}^{(N)}\) and
\(
F:=\phi_{\lambda,\ell}.
\)
By Proposition \ref{prop012511-26}  
we have
\(
F_N\in D({\cal L}_1)\) and \(
{\cal L}_1F_N={\cal L}^oF_N.
\)

Define the involution
\(
{\cal R}w(x):=-w(-x)\), $w\in{\cal E}$,
and the corresponding operator
\(
{\cal U}G(w):=G({\cal R}w).
\)
Thanks to the symmetry of the covariance of the
velocity field, ${\cal R}$ preserves measure $\pi$.
Furthermore, ${\cal U}$ preserves each Gaussian
chaos and commutes with $L$, ${\cal S}$,
${\cal A}$ and   also with ${\frak P}_N$.
Since
\(
{\cal U}{\cal V}_\ell=-{\cal V}_\ell
\) and $T_x{\cal U}={\cal U}T_{-x}$,
applying ${\cal U}$ to (\ref{012711-26}) and using the
uniqueness assertion of Lemma \ref{lm022611-26}, we conclude that
\(
{\cal U}F_N=-F_N.
\)
Consequently,
\[
{\cal U}({\cal S}+{\cal A})F_N
=-({\cal S}+{\cal A})F_N.
\]
Since ${\cal U}$ preserves measure $\pi$, the above implies
\(
{\frak p}_0({\cal S}+{\cal A})F_N=0.
\)

We can therefore rewrite (\ref{012711-26}) as
\begin{equation}
\label{eq:approximate-resolvent-L1}
(\lambda-{\cal L}_1)F_N={\cal V}_\ell-R_N,
\end{equation}
where
\[
  R_N:=(I-{\frak   P}_N)({\cal S}+{\cal A})F_N
={\frak p}_{N+1}({\cal S}+{\cal A})
{\frak p}_NF_N.
\]
Using the estimates \eqref{041512-26} on ${\cal S}$ and ${\cal A}$ 
we obtain
\[
\|R_N\|_{L^2(\pi)}
\leq CN^{3/2}
\|{\frak p}_NF_N\|_{L^2(\pi)}.
\]
On the other hand, by the weighted estimate  \eqref{eq:uniform-weighted-corrector}, for some
$b>1$, we have
\[
\sup_{\lambda>0}\sup_{N\geq 2}
\sum_{n=1}^N n^{2b+1}
\|{\frak p}_nF_N\|_{L^2(\pi)}^2
<+\infty.
\]
In particular,
\(
\|{\frak p}_NF_N\|_{L^2(\pi)}
\leq C_bN^{-b-1/2}.
\)
Hence,
\[
\|R_N\|_{L^2(\pi)}
\leq C_bN^{1-b}
\longrightarrow 0,
\qquad\mbox{as  }N\to+\infty.
\]
Using the Cauchy--Schwarz inequality and square integrability of
$\Phi_*$, as in \eqref{011412-26},
we conclude that \(
\lim_{N\to+\infty}\|R_N\|_{L^1(\nu_*)}=0\). 
According to Lemma \ref{lm012711-26},
\(
F_N\longrightarrow F\)
 in $L^2(\pi).$
Using again  the Cauchy--Schwarz inequality, we conclude that
\(
F_N\longrightarrow F\)
 in $L^1(\nu_*).$
Furthermore, by virtue of
\eqref{eq:approximate-resolvent-L1},
\[
{\cal L}_1F_N
=\lambda F_N-{\cal V}_\ell+R_N
\longrightarrow \lambda F-{\cal V}_\ell
\quad\mbox{in }L^1(\nu_*).
\]
Since ${\cal L}_1$ is a closed operator in
$L^1(\nu_*)$ (as the generator of a $C_0$-semigroup), we conclude that
\[
F\in D({\cal L}_1)
\qquad \mbox{and}\quad 
{\cal L}_1F=\lambda F-{\cal V}_\ell.
\]
Thus \eqref{lac1} follows.
\end{proof}

\medskip

\begin{corollary}
  \label{cor012711-26}
  We have $\phi_{\lambda,\ell}\in D({\cal L})$ and $\phi_{\lambda,\ell}=\chi_{\la,\ell}$.
\end{corollary}
\begin{proof}
Since $\nu_*$ is a probability measure, the embedding
$L^2(\nu_*)\hookrightarrow L^1(\nu_*)$ is continuous.
By the consistency of the semigroups acting on
$L^1(\nu_*)$ and $L^2(\nu_*)$, we have
\[
D({\cal L})\subset D({\cal L}_1),
\qquad
{\cal L}_1G={\cal L}G,
\quad G\in D({\cal L}).
\]

Consequently, by (\ref{lac}), we have
\(
(\lambda-{\cal L}_1)\chi_{\lambda,\ell}
={\cal V}_\ell.
\)
On the other hand, by Lemma \ref{lm022711-26}, we have
$\phi_{\lambda,\ell}\in D({\cal L}_1)$ and
\(
(\lambda-{\cal L}_1)
\phi_{\lambda,\ell}={\cal V}_\ell.
\)
Since ${\cal L}_1$ is the generator of a strongly
continuous contraction semigroup on $L^1(\nu_*)$,
the operator $\lambda-{\cal L}_1$ is injective
for any $\lambda>0$. Hence,
\(
\phi_{\lambda,\ell}=\chi_{\lambda,\ell}\), 
\(\nu_*\mbox{-a.s.}
\)
In particular,
$\phi_{\lambda,\ell}\in D({\cal L})$.
\end{proof}

\medskip

\subsection{Construction of the  corrector}
\begin{lemma}
  \label{lm032711-26}
  For any $\ell=1,\ldots,d$, the elements $( \chi_{\lambda,\ell} )_{\lambda>0}$ and  $({\cal L} \chi_{\lambda,\ell} )_{\lambda>0}$
  converge in $L^2(\pi)$, as $\lambda\to0+$, to  
  $ \chi_{\ell} \in L^2(\pi)$ and $-{\cal V}_\ell$, respectively.
\end{lemma}
\begin{proof}
Suppose that $\lambda,\mu>0$. Denote
\(
G_N:=\widetilde\phi_{\lambda,\ell}^{(N)}
-\widetilde\phi_{\mu,\ell}^{(N)}.
\)
Subtracting the respective Galerkin equations
(\ref{012711-26}), we obtain
\[
\lambda G_N-LG_N
-\Pi_N({\cal S}+{\cal A})G_N
=(\mu-\lambda)\widetilde\phi_{\mu,\ell}^{(N)}.
\]
Taking the scalar product with $G_N$ in $L^2(\pi)$
and using (\ref{eq:truncated-form-coercivity}), we conclude that
\[
(\lambda+a-\rho_*)\|G_N\|_{L^2(\pi)}^2
\leq
|\lambda-\mu|
\|\widetilde\phi_{\mu,\ell}^{(N)}\|_{L^2(\pi)}
\|G_N\|_{L^2(\pi)}.
\]
Consequently, by virtue of (\ref{052611-26}),
\[
\begin{split}
\|G_N\|_{L^2(\pi)}
&\leq
\frac{|\lambda-\mu|}{\lambda+a-\rho_*}
\|\widetilde\phi_{\mu,\ell}^{(N)}\|_{L^2(\pi)}
 \leq
\frac{|\lambda-\mu|}{(a-\rho_*)^2}
\|{\cal V}_\ell\|_{L^2(\pi)}.
\end{split}
\]
Letting $N\to+\infty$ and using Lemma \ref{lm012711-26}
together with Corollary \ref{cor012711-26}, we obtain
\[
\|\chi_{\lambda,\ell}-\chi_{\mu,\ell}\|_{L^2(\pi)}
\leq
\frac{\|{\cal V}_\ell\|_{L^2(\pi)}}{(a-\rho_*)^2}
|\lambda-\mu|.
\]
Thus, there exists $\chi_\ell\in L^2(\pi)$ such that
\(
\lim_{\lambda\to0^+}
\|\chi_{\lambda,\ell}-\chi_\ell\|_{L^2(\pi)}=0.
\)
Furthermore, by (\ref{lac}), we have
\(
{\cal L}\chi_{\lambda,\ell}
=\lambda\chi_{\lambda,\ell}-{\cal V}_\ell.
\)
Since, by (\ref{052611-26}),
\begin{equation}
  \label{051612-26}
\sup_{\lambda>0}
\|\chi_{\lambda,\ell}\|_{L^2(\pi)}
\leq
\frac{\|{\cal V}_\ell\|_{L^2(\pi)}}{a-\rho_*},
\end{equation}
we conclude that
\(
\lim_{\lambda\to0^+}
\|{\cal L}\chi_{\lambda,\ell}
+{\cal V}_p\|_{L^2(\pi)}=0.
\)
This completes the proof.
\end{proof}

\section{The proof of Theorem \ref{CLT}}

\label{sec5}
\subsection{Martingales associated with the correctors}

For $F\in D({\cal L})$, denote by
\begin{equation}\label{eq:dynkin-martingale}
M^F(t):=
F(\eta_t)-F(\eta_0)
-\int_0^t{\cal L}F(\eta_s)\,ds,
\qquad t\geq 0,
\end{equation}
the corresponding square integrable Dynkin martingale. It is adapted to the filtration $({\cal F}_t)$ of the Ornstein-Uhlenbeck
process $({\cal V}_t)$ - the same as the lagrangian one $(\eta_t)$.  Throughout this section we assume that the Lagrangian
process $(\eta_t)_{t\geq 0}$ starts at stationarity $\nu_*$. 
By stationarity, we have
\begin{equation}\label{eq:dynkin-energy}
\mathbb E_{\nu_*}\langle M^F\rangle_t
=
-2t\langle{\cal L}F,F\rangle_{L^2(\nu_*)},
\qquad t\geq 0.
\end{equation} To simplify the notation, 
for each $\lambda>0$ we denote
\begin{align}
  \label{Mlap}
  M_{\la,\ell}(t):=\chi_{\la,\ell}(\eta_t)-\chi_{\la,\ell}(\eta_0)-\int_0^t
  {\cal L}\chi_{\la,\ell}(\eta_s)ds,\quad t\ge0,\,\ell=1,\ldots,d,
\end{align}
The mean of the martingale is null and
\begin{align*}
 &\bbE_{\nu_*}\langle M_{\la,\ell}\rangle_t =-2t
 \langle {\cal L}\chi_{\la,\ell},\chi_{\la,\ell} \rangle_{L^2(\nu_*)}
  \\
  &
    =2t\Big(
 \langle{\cal V}_\ell,\chi_{\la,\ell} \rangle_{L^2(\nu_*)} -\la\|\chi_{\la,\ell} \|^2_{L^2(\nu_*)}\Big),\quad t\ge0.
\end{align*}

\subsection{Quadratic variation of the corrector martingales}

\subsubsection{Malliavin derivative} We recall basic facts about the
Malliavin calculus, see \cite[Chapter 1]{Nualart}
Recall that the Wick product of the monomials $W(\varphi_1),\ldots,W(\varphi_n)$, cf Section \ref{RKHS}
\[
F \stackrel{{\rm df}}{=}:W(\varphi_1)\cdots W(\varphi_n):
\stackrel{{\rm df}}{=}
{\frak p}_n\left(
\prod_{j=1}^n W(\varphi_j)
\right).
\]
The Malliavin
derivative   \(
\mathscr D{\cal H}_n
\subseteq {\cal H}_{n-1}\otimes H\)
 and is given by
\begin{equation}\label{eq:malliavin-wick}
\mathscr DF
=
\sum_{j=1}^n
:\prod_{\substack{i=1\\i\ne j}}^n
W(\varphi_i):
\,\varphi_j.
\end{equation}



The operator $\mathscr D$ extends to   ${\cal W}^{1,2}(\pi)$, see \eqref{Wb2}.
Moreover, for any $F\in{\cal W}^{1,2}(\pi)$,
we have
\begin{equation}\label{eq:malliavin-chaos-norm}
\|\mathscr DF\|_{L^2(\pi;H)}^2
=
\sum_{n=1}^{+\infty}
n\|{\frak p}_nF\|_{L^2(\pi)}^2 
\end{equation}
and, as a result,
\[
 a\|\mathscr DF\|_{L^2(\pi;H)}^2
 \le {\cal E}_L(F)
 \le a^{-1}\|\mathscr DF\|_{L^2(\pi;H)}^2 .
\]
In addition, cf \eqref{Wb2n},
\[
\|F\|_{{\cal W}^{1,2}(\pi)}
:=
\left(
\|F\|_{L^2(\pi)}^2+
\|\mathscr DF\|_{L^2(\pi;H)}^2
\right)^{1/2}.
\]
The Malliavin derivative is a bounded linear operator
\(
\mathscr D:{\cal W}^{1,2}(\pi)\longrightarrow L^1(\nu_*;H).
\)
and 
\begin{equation}\label{eq:malliavin-L1-estimate}
\|\mathscr DF\|_{L^1(\nu_*;H)}
\leq
\|\Phi_*\|_{L^2(\pi)}
\left(
\sum_{n=1}^{+\infty}
n\|{\frak p}_nF\|_{L^2(\pi)}^2
\right)^{1/2}.
\end{equation}


\subsubsection{Quadratic variation of $M^F$}

Let $A:H\to H$ be the bounded, symmetric operator given by  \eqref{A}.
Recall that $A\geq aI$.



\begin{lemma}\label{lem:finite-chaos-bracket}
Suppose that $F\in {\cal P}$. Then   $\Big(M^F(t)\Big)$ admits a continuous
modification and
\begin{equation}\label{eq:finite-chaos-bracket}
\langle M^F\rangle_t
=
2\int_0^t
\|A^{1/2}\mathscr DF(\eta_s)\|_H^2\,ds,
\qquad t\geq 0.
\end{equation}
\end{lemma}

\begin{proof}
Suppose first that $F\in{\cal P}^{\rm reg}$, see Section \ref{RKHS}.
Recall that
\(
{\cal L}^o=L+{\cal S}+{\cal A},
\) see \eqref{012511-26}.
Since ${\cal S}+{\cal A}$ is a first order differential
operator, it does not contribute to the carr\'e du champ that can be
written as 
\begin{align*}
\Gamma(F)
&:={\cal L}^o(F^2)-2F{\cal L}^oF
 =L(F^2)-2FLF
 =2\langle A\mathscr DF,\mathscr DF\rangle_H.
\end{align*}
Formula \eqref{eq:finite-chaos-bracket}  follows from It\^o's formula.


Suppose now that
\(
F\in\bigoplus_{n=0}^m{\cal H}_n
\)
for some $m\geq 1$.
Choose a sequence $(F_j)_{j\geq 1}$ of regular
polynomials of degree at most $m$ such that
\(
F_j\longrightarrow F\)
 in \(L^2(\pi),
\) as $j\to+\infty$.
By the boundedness of ${\cal L}^o$ on a fixed finite
sum of Gaussian chaoses, we have
\(
{\cal L}^oF_j\longrightarrow{\cal L}^oF
\) in \(L^2(\pi).
\)
In addition,
\(
\mathscr DF_j\longrightarrow\mathscr DF\)
 in $L^2(\pi;H).
$
Since all the above sequences belong to fixed finite
sums of Gaussian chaoses, Gaussian hypercontractivity
implies that the respective convergences also hold
in $L^4(\pi)$ and $L^4(\pi;H)$.
Using the fact that $\Phi_*\in L^2(\pi)$, we conclude that each of the
three convergences stated in the foregoing hold also in $L^2(\nu_*)$.

By Proposition \ref{prop012511-26}   we have
\(
{\cal L}F_j={\cal L}^oF_j\) and 
\(
{\cal L}F={\cal L}^oF.
\)
Thus, by stationarity, 
\begin{align*}
\|M^{F_j}(T)-M^F(T)\|_{L^2(\mathbb P_{\nu_*})}
\leq
2\|F_j-F\|_{L^2(\nu_*)}
 +
T\|{\cal L}(F_j-F)\|_{L^2(\nu_*)}
\longrightarrow 0,
\end{align*}
for any $T>0$, as $j\to+\infty$.
By Doob's maximal inequality, the martingales
$M^{F_j}$ converge uniformly on $[0,T]$ in
$L^2(\mathbb P_{\nu_*})$ to a continuous
modification of $M^F$.

On the other hand, by stationarity,
\begin{align*}
\mathbb E_{\nu_*}\Big[\int_0^T
\|A^{1/2}(\mathscr DF_j-\mathscr DF)(\eta_s)\|_H^2
\,ds\Big]
 \leq
T\|A\|
\|\mathscr DF_j-\mathscr DF\|_{L^2(\nu_*;H)}^2
\longrightarrow 0.
\end{align*}
Consequently, passing to the limit in the already proved quadratic
variation formula \eqref{eq:finite-chaos-bracket}  for $M^{F_j}$, we obtain
the formula for $M^{F}$.
\end{proof}

\begin{proposition}\label{prop:bracket-extension}
Suppose that $F\in D({\cal L})\cap{\cal W}^{1,2}(\pi)$ and
that there exists a sequence $(F_N)_{N\geq 1}\subset{\cal P}$ is such that
\begin{equation}\label{eq:bracket-sobolev-convergence}
F_N\longrightarrow F
\quad\mbox{in }{\cal W}^{1,2}(\pi),\quad\mbox{as}\quad N\to+\infty,
\end{equation}
and
\begin{equation}\label{eq:bracket-graph-convergence}
F_N\longrightarrow F
\quad\mbox{in the graph norm of }{\cal L}_1.
\end{equation}
Then the Dynkin martingale $\big(M^F(t)\big)$ admits a continuous
modification and
\begin{equation}\label{eq:general-bracket}
\langle M^F\rangle_t
=
2\int_0^t
\|A^{1/2}\mathscr DF(\eta_s)\|_H^2\,ds,
\qquad t\geq 0.
\end{equation}
In particular, $\mathscr DF\in L^2(\nu_*;H)$ and
\begin{equation}\label{eq:general-energy-identity}
\int_{\cal E}\|A^{1/2}\mathscr DF\|_H^2\,d\nu_*
=
-\langle{\cal L}F,F\rangle_{L^2(\nu_*)}.
\end{equation}
\end{proposition}

\begin{proof}
Let $M_N(t):=M^{F_N}(t)$ and fix $T>0$.
By stationarity and the consistency of the generators
${\cal L}$ and ${\cal L}_1$, we have
\begin{align*}
\mathbb E_{\nu_*}|M_N(T)-M^F(T)|
 \leq
2\|F_N-F\|_{L^1(\nu_*)}
+
T\|{\cal L}_1(F_N-F)\|_{L^1(\nu_*)}.
\end{align*}
Hence, by \eqref{eq:bracket-graph-convergence},
\begin{equation}\label{eq:martingale-L1-convergence}
\lim_{N\to+\infty}
\mathbb E_{\nu_*}|M_N(T)-M^F(T)|=0.
\end{equation}

In particular, $(M_N(T))_{N\geq 1}$ is a Cauchy
sequence in $L^1(\mathbb P_{\nu_*})$.
By Doob's weak $L^1$ maximal inequality, for any
$\delta>0$,
\begin{align}
  \label{011612-26}
\mathbb P_{\nu_*}\left[
\sup_{0\leq t\leq T}|M_N(t)-M_K(t)|>\delta
\right]
 \leq
\frac{1}{\delta}
\mathbb E_{\nu_*}|M_N(T)-M_K(T)|
\longrightarrow 0,
\end{align}
as $N,K\to+\infty$.

Since each $M_N$ admits a continuous modification,
the sequence $(M_N)_{N\geq 1}$ is Cauchy in probability
with values in $C([0,T])$.
Its limit is a continuous modification of $M^F$,
as follows from \eqref{eq:martingale-L1-convergence}
applied at each fixed time $t\in[0,T]$.
Consequently,
\begin{equation}\label{eq:martingale-ucp}
\sup_{0\leq t\leq T}|M_N(t)-M^F(t)|
\longrightarrow 0
\quad\mbox{in probability}.
\end{equation}
We claim that
\begin{equation}\label{eq:bracket-difference}
\langle M_N-M_K\rangle_T
\longrightarrow 0
\quad\mbox{in probability},
\qquad N,K\to+\infty.
\end{equation}

To see this, for any $\delta>0$, $N,K\ge1$, define
the stopping time
\begin{equation}
  \label{021612-26}
\tau_\delta:=\inf\{t\geq 0:|M_N(t)-M_K(t)|\geq\delta\}.
\end{equation}
By continuity of $M_N(t)-M_K(t)$ and the definition of the quadratic variation,
\[
\mathbb E_{\nu_*}
\langle M_N-M_K\rangle_{T\wedge\tau_\delta}
=
\mathbb E_{\nu_*}|M_N(T\wedge\tau_\delta)-M_K(T\wedge\tau_\delta)|^2
\leq\delta^2.
\]
Therefore, for any $\varepsilon>0$,
\begin{align}
  \label{031612-26}
&\mathbb P_{\nu_*}
\left[\langle M_N-M_K\rangle_T>\varepsilon\right]
\leq
\mathbb P_{\nu_*}[\tau_\delta\leq T]
 +
\mathbb P_{\nu_*}\left[
\langle X\rangle_{T\wedge\tau_\delta}>
\varepsilon
\right]
\\
&\leq
\mathbb P_{\nu_*}\left[
\sup_{0\leq t\leq T}| M_N(t)-M_K(t)|\geq\delta
\right]
+\frac{\delta^2}{\varepsilon}.\nonumber
\end{align}

Letting $N,K\to+\infty$ and using \eqref{011612-26},
we obtain
\[
\limsup_{N,K\to+\infty}
\mathbb P_{\nu_*}\left[
\langle M_N-M_K\rangle_T>\varepsilon
\right]
\leq\frac{\delta^2}{\varepsilon}.
\]
Since $\delta>0$ is arbitrary, this proves
\eqref{eq:bracket-difference}.

Since $F_N-F_K\in {\cal P}$, Lemma \ref{lem:finite-chaos-bracket} yields
\begin{align*}
\langle M_N-M_K\rangle_T
=
2\int_0^T
\|A^{1/2}\mathscr D(F_N-F_K)(\eta_s)\|_H^2\,ds.
\end{align*}

Let
\(
G_N(s):=A^{1/2}\mathscr DF_N(\eta_s),\) 
 \( s\in[0,T].
\)
It follows from \eqref{eq:bracket-difference} that
$(G_N)_{N\geq 1}$ is a Cauchy sequence in probability
with values in $L^2([0,T];H)$.
By the completeness of $L^2([0,T];H)$,   we conclude that there exists
an $L^2([0,T];H)$-valued random variable $G$ such that
\begin{equation}\label{eq:G-L2-probability}
\int_0^T\|G_N(s)-G(s)\|_H^2\,ds
\longrightarrow 0
\quad\mbox{in probability}.
\end{equation}

On the other hand, by
\eqref{eq:bracket-sobolev-convergence} and
\eqref{eq:malliavin-L1-estimate}, we have
\(
\mathscr DF_N\longrightarrow\mathscr DF\)
 in \(L^1(\nu_*;H).
\)
By stationarity, this implies that
\begin{align*}
\mathbb E_{\nu_*}\int_0^T
\|G_N(s)-A^{1/2}\mathscr DF(\eta_s)\|_H\,ds
 \leq
T\|A^{1/2}\|
\|\mathscr DF_N-\mathscr DF\|_{L^1(\nu_*;H)}
\longrightarrow 0.
\end{align*}

Since the embedding
\(
L^2([0,T];H)\hookrightarrow L^1([0,T];H)
\)
is continuous, uniqueness of the limit in probability
in $L^1([0,T];H)$ implies that
\(
G(s)=A^{1/2}\mathscr DF(\eta_s)
\)
for Lebesgue almost every $s\in[0,T]$,
$\mathbb P_{\nu_*}$ a.s.

In particular, we have proved that
\begin{equation}\label{eq:malliavin-path-integrability}
\int_0^T
\|A^{1/2}\mathscr DF(\eta_s)\|_H^2\,ds
<+\infty,
\qquad \mathbb P_{\nu_*}\mbox{ a.s.}
\end{equation}
Moreover, by \eqref{eq:G-L2-probability},
\begin{align}
&\int_0^T
\|A^{1/2}(\mathscr DF_N-\mathscr DF)(\eta_s)\|_H^2
\,ds
  \longrightarrow 0
\quad\mbox{in probability}.
\label{eq:malliavin-path-convergence}
\end{align}

By Lemma \ref{lem:finite-chaos-bracket} and
\eqref{eq:malliavin-path-convergence}, we obtain
\begin{align}
\langle M_N\rangle_T
=
2\int_0^T
\|A^{1/2}\mathscr DF_N(\eta_s)\|_H^2\,ds
 \longrightarrow
2\int_0^T
\|A^{1/2}\mathscr DF(\eta_s)\|_H^2\,ds
\quad\mbox{in probability}.
\label{eq:bracket-limit-first}
\end{align}

On the other hand, applying the stopping time argument
from \eqref{021612-26}--\eqref{031612-26} to the continuous square integrable
martingale $M_N-M^F$ and using
\eqref{eq:martingale-ucp}, we conclude that
\begin{equation}
  \label{041612-26}
\langle M_N-M^F\rangle_T
\longrightarrow 0
\quad\mbox{in probability}.
\end{equation}

Recall that, by the Kunita--Watanabe inequality
(see Revuz and Yor, \cite[Chapter IV,
Section 1)]{revuz-yor}, for any two continuous local
martingales $M$ and $N$, we have
\begin{equation}
  \label{K-W}
|\langle M,N\rangle_t|
\leq
\langle M\rangle_t^{1/2}
\langle N\rangle_t^{1/2}.
\end{equation}
By the above inequality,
\begin{align}
  \label{081612-26}
|\langle M_N\rangle_T-\langle M^F\rangle_T|
 \leq
\langle M_N-M^F\rangle_T
 +
2\langle M_N-M^F\rangle_T^{1/2}
\langle M^F\rangle_T^{1/2}.
\end{align}
Consequently, from \eqref{041612-26},
\begin{equation}\label{eq:bracket-limit-second}
\langle M_N\rangle_T
\longrightarrow\langle M^F\rangle_T
\quad\mbox{in probability}.
\end{equation}

Comparing \eqref{eq:bracket-limit-first} with
\eqref{eq:bracket-limit-second}, we obtain
\[
\langle M^F\rangle_T
=
2\int_0^T
\|A^{1/2}\mathscr DF(\eta_s)\|_H^2\,ds,
\qquad \mathbb P_{\nu_*}\mbox{ a.s.}
\]
Since $T>0$ is arbitrary and both sides of the above
identity are continuous in $T$, the identity holds
simultaneously for all $T\geq 0$ on a set of full
$\mathbb P_{\nu_*}$ measure.
Finally, taking expectations, using  
stationarity and \eqref{eq:dynkin-energy}, we obtain
\begin{align*}
2T\int_{\cal E}\|A^{1/2}\mathscr DF\|_H^2\,d\nu_*
=
\mathbb E_{\nu_*}\langle M^F\rangle_T
=
-2T\langle{\cal L}F,F\rangle_{L^2(\nu_*)}.
\end{align*}
This proves \eqref{eq:general-energy-identity}.
Since $A\geq aI$, we conclude that
$\mathscr DF\in L^2(\nu_*;H)$.
\end{proof}

\begin{corollary}\label{cor:corrector-bracket}
For any $\lambda>0$ and $\ell=1,\ldots,d$ we have
$\chi_{\lambda,\ell}\in D({\cal L})\cap{\cal W}^{1,2}(\pi)$.  The Dynkin
martingale
\(
\big(M_{\lambda,\ell}(t)\big)\), see \eqref{Mlap},
admits a continuous modification and
\begin{equation}\label{eq:corrector-bracket}
\langle M_{\lambda,\ell}\rangle_t
=
2\int_0^t
\|A^{1/2}\mathscr D\chi_{\lambda,\ell}(\eta_s)\|_H^2\,ds,
\qquad t\geq 0.
\end{equation}
Furthermore,
\begin{equation}\label{eq:uniform-corrector-gradient}
\sup_{\lambda>0}
\int_{\cal E}\|\mathscr D\chi_{\lambda,\ell}\|_H^2\,d\nu_*
<+\infty.
\end{equation}
\end{corollary}

\begin{proof}
According to Lemmas \ref{lm012711-26}, \ref{lm022711-26}  and Corollary \ref{cor012711-26}
we have 
\(
\phi_{\lambda,\ell}=\chi_{\lambda,\ell}\),
\(\nu_*\mbox{ a.s.}
\)
and 
\(
\widetilde\phi_{\lambda,\ell}^{(N)}
\longrightarrow\phi_{\lambda,\ell}\)
 in ${\cal W}^{1,2}(\pi)
$,
as well as in the graph norm of ${\cal L}_1$.
Thus, $\chi_{\lambda,\ell}\in D({\cal L})\cap{\cal W}^{1,2}(\pi)$ and
it satisfes
the hypotheses of
Proposition \ref{prop:bracket-extension}  
with
\(
F=\phi_{\lambda,\ell}=\chi_{\lambda,\ell}\)
and \(
F_N=\widetilde\phi_{\lambda,\ell}^{(N)}.
\)
Consequently, \eqref{eq:corrector-bracket} holds and
\begin{equation}\label{eq:corrector-energy-identity}
\int_{\cal E}
\|A^{1/2}\mathscr D\chi_{\lambda,\ell}\|_H^2\,d\nu_*
=
-\langle{\cal L}\chi_{\lambda,\ell},
\chi_{\lambda,\ell}\rangle_{L^2(\nu_*)}.
\end{equation}
On the other hand, the resolvent equation yields
\begin{align*}
\lambda\|\chi_{\lambda,\ell}\|_{L^2(\nu_*)}^2
-\langle{\cal L}\chi_{\lambda,\ell},
\chi_{\lambda,\ell}\rangle_{L^2(\nu_*)}
=
\langle{\cal V}_p\Phi_*,
\phi_{\lambda,\ell}\rangle_{L^2(\pi)}.
\end{align*}
Thanks to \eqref{041112-26} we have
\[
\int_{\cal E}\Phi_*^2\log(e+\Phi_*)\,d\pi<+\infty.
\]
Since ${\cal V}_\ell\in {\cal H}_1$,
there exists $c>0$ such that
\(
\int_{\cal E}\exp\{c{\cal V}_\ell^2\}\,d\pi<+\infty.
\)
By Young's inequality, we conclude that
\(
{\cal V}_\ell\Phi_*\in L^2(\pi).
\)
Consequently,
\begin{align*}
-\langle{\cal L}\chi_{\lambda,\ell},
\chi_{\lambda,\ell}\rangle_{L^2(\nu_*)}
 \leq
\|{\cal V}_\ell\Phi_*\|_{L^2(\pi)}
\|\chi_{\lambda,\ell}\|_{L^2(\pi)}.
\end{align*}
Using \eqref{051612-26}
we obtain
\begin{equation}\label{eq:uniform-corrector-energy}
\sup_{\lambda>0}
\left\{
-\langle{\cal L}\chi_{\lambda,\ell},
\chi_{\lambda,\ell}\rangle_{L^2(\nu_*)}
\right\}<+\infty.
\end{equation}

Combining \eqref{eq:corrector-energy-identity}
with \eqref{eq:uniform-corrector-energy} and using
$A\geq aI$, we obtain
\begin{align*}
\sup_{\lambda>0}
\int_{\cal E}\|\mathscr D\chi_{\lambda,\ell}\|_H^2\,d\nu_*
\leq
\frac{1}{a}\sup_{\lambda>0}
\left\{
-\langle{\cal L}\chi_{\lambda,\ell},
\chi_{\lambda,\ell}\rangle_{L^2(\nu_*)}
\right\}<+\infty.
\end{align*}
This proves \eqref{eq:uniform-corrector-gradient}.
\end{proof}

\begin{corollary}\label{cor:limiting-corrector-gradient}
We have
\(
\mathscr D\chi_\ell\in L^2(\nu_*;H)
\)
and
\(
\mathscr D\chi_{\lambda,\ell}
\rightharpoonup\mathscr D\chi_\ell\) weakly
 in $L^2(\nu_*;H)$,
as \(\lambda\to 0^+.
\)
\end{corollary}

\begin{proof}
Using \eqref{eq:limit-weighted-corrector} and   Lemma
\ref{lm032711-26} we conclude that
\(
\chi_{\lambda,\ell}\longrightarrow\chi_\ell\)
in ${\cal W}^{1,2}(\pi)$,
 as $\lambda\to 0^+$. Estimate
\eqref{eq:malliavin-L1-estimate}
implies that
\begin{equation}\label{eq:limiting-gradient-L1}
\mathscr D\chi_{\lambda,\ell}
\longrightarrow\mathscr D\chi_\ell
\quad\mbox{in }L^1(\nu_*;H).
\end{equation}
Choosing a subsequence $\lambda_j\to 0^+$ along which
the convergence holds $\nu_*$ a.s., and using
Fatou's lemma together with
\eqref{eq:uniform-corrector-gradient}, we obtain
\begin{align*}
\int_{\cal E}\|\mathscr D\phi_p\|_H^2\,d\nu_*
\leq
\liminf_{j\to+\infty}
\int_{\cal E}\|\mathscr D\phi_{\lambda_j,\ell}\|_H^2\,d\nu_*
<+\infty.
\end{align*}
Thus, $\mathscr D\phi_\ell\in L^2(\nu_*;H)$.
Furthermore, by \eqref{eq:uniform-corrector-gradient},
the family
\(
\{\mathscr D\phi_{\lambda,\ell}:\lambda>0\}
\)
is relatively weakly compact in $L^2(\nu_*;H)$.
The   convergence in
\eqref{eq:limiting-gradient-L1} implies that any
weak accumulation point in $L^2(\nu_*;H)$ must
coincide with $\mathscr D\phi_p$.
This proves the asserted weak convergence.
\end{proof}



\subsection{Dynkin martingale corresponding to $\chi_\ell$}
  
According to Lemma \ref{lm032711-26}, we have
\[
\chi_{\lambda,\ell}\longrightarrow\chi_\ell,
\qquad
{\cal L}\chi_{\lambda,\ell}\longrightarrow-{\cal V}_\ell
\quad\text{in }L^2(\pi),
\qquad \lambda\to0^+.
\]
Since $\Phi_*\in L^2(\pi)$, by the
Cauchy--Schwarz inequality, we have
\[
\|F\|_{L^1(\nu_*)}
\leq
\|\Phi_*\|_{L^2(\pi)}
\|F\|_{L^2(\pi)},
\qquad F\in L^2(\pi).
\]
Consequently,
\(
\chi_{\lambda,\ell}\longrightarrow\chi_\ell\)
 in \(L^1(\nu_*)
\)
and
\[
{\cal L}_1\chi_{\lambda,\ell}
={\cal L}\chi_{\lambda,\ell}
\longrightarrow-{\cal V}_\ell
\quad\text{in }L^1(\nu_*),
\]
as $\lambda\to0^+$.
By the closedness of the operator ${\cal L}_1$,
we conclude that
\begin{equation}
  \label{011912-26}
\chi_\ell\in D({\cal L}_1) \quad\mbox{and}\quad  
{\cal L}_1\chi_\ell=-{\cal V}_\ell.
\end{equation}
In particular, the process
\begin{equation}
  \label{Mlt}
M_\ell(t):=
\chi_\ell (\eta_t)-\chi_\ell (\eta_0)
-\int_0^t{\cal L}_1\chi_\ell (\eta_s)\,ds,
\qquad t\geq0,
\end{equation}
is an integrable $({\cal F}_t)$-martingale.

\begin{lemma}
    \label{lm052711-26}
    For any $t\ge0$ we have
    \begin{equation}
      \label{062711-26}
      \lim_{\la\to0+}\bbE_{\nu_*}|  M_{\la,\ell}(t)- M_{\ell}(t)|=0.
      \end{equation}
    \end{lemma}
    \begin{proof}
Using the stationarity of the process $(\eta_t)$,
we obtain
\begin{align*}
&\mathbb E_{\nu_*}
|M_{\lambda,\ell}(t)-M_p(t)|
\leq
\mathbb E_{\nu_*}
|\chi_{\lambda,\ell}(\eta_t)-\chi_p(\eta_t)|
+
\mathbb E_{\nu_*}
|\chi_{\lambda,\ell}(\eta_0)-\chi_p(\eta_0)|
\\
& +
\int_0^t
\mathbb E_{\nu_*}
|{\cal L}_1\chi_{\lambda,\ell}(\eta_s)
-{\cal L}_1\chi_p(\eta_s)|\,ds
=
2\|\chi_{\lambda,\ell}-\chi_p\|_{L^1(\nu_*)}
 +
t\|{\cal L}_1\chi_{\lambda,\ell}
-{\cal L}_1\chi_p\|_{L^1(\nu_*)}
\longrightarrow0,
\end{align*}
as $\lambda\to0^+$.
This completes the proof.
\end{proof}

\begin{corollary}
  \label{cor032711-26}
  $\big( M_{p}(t)\big)$ is a square integrable martingale, with
  continuous trajectories, whose quadratic variation equals
  \begin{equation}\label{072711-26}
\langle M_{ p}\rangle_t
=
2\int_0^t
\|A^{1/2}\mathscr D\phi_{ p}(\eta_s)\|_H^2\,ds,
\qquad t\geq 0.
\end{equation}
\end{corollary}
\begin{proof}
According to Lemma \ref{lm052711-26} and Doob's maximal inequality,
for any $T,\varepsilon>0$, we have
\begin{align*}
\mathbb P_{\nu_*}\left[
\sup_{0\leq t\leq T}
|M_{\lambda,\ell}(t)-M_\ell(t)|>\varepsilon
\right]
 \leq
\frac{1}{\varepsilon}
\mathbb E_{\nu_*}
|M_{\lambda,\ell}(T)-M_\ell(T)|
\longrightarrow0,
\end{align*}
as $\lambda\to0^+$.
Here we consider the usual c\`adl\`ag modifications
of the respective martingales.
Since each $M_{\lambda,\ell}$ admits a continuous
modification, so does $M_\ell$.
Furthermore, by the uniform second moment estimate
for $M_{\lambda,\ell}$, following from Corollary \ref{cor:corrector-bracket}, and Fatou's lemma, we have
\[
\mathbb E_{\nu_*}|M_\ell(t)|^2
\leq
\liminf_{\lambda\to0^+}
\mathbb E_{\nu_*}|M_{\lambda,\ell}(t)|^2
<+\infty,
\qquad t\geq0.
\]
Thus, $M_\ell$ is a continuous, square integrable
$({\cal F}_t)$-martingale.

Using the same stopping time argument as in the
proof of Proposition \ref{prop:bracket-extension}, we conclude that
\begin{equation}
  \label{061612-26}
\langle M_{\lambda,\ell}-M_\ell\rangle_T
\longrightarrow0
\quad\text{in probability},
\qquad \lambda\to0^+.
\end{equation}
As in \eqref{081612-26} we conclude that
\begin{equation}\label{eq:limiting-bracket-convergence}
\langle M_{\lambda,\ell}\rangle_T
\longrightarrow
\langle M_\ell\rangle_T
\quad\text{in probability},
\qquad \lambda\to0^+.
\end{equation}
Applying Proposition \ref{prop:bracket-extension} to the difference
$\chi_{\lambda,\ell}-\chi_{\mu,\ell}$, we obtain
\begin{align*}
\langle M_{\lambda,\ell}-M_{\mu,\ell}\rangle_T
 =
2\int_0^T
\left\|
A^{1/2}\mathscr D
(\chi_{\lambda,\ell}-\chi_{\mu,\ell})(\eta_s)
\right\|_H^2\,ds,
\qquad \lambda,\mu>0.
\end{align*}
Since
\(
\langle M_{\lambda,\ell}-M_{\mu,\ell}\rangle_T
\longrightarrow0\)
 in probability, as 
\(\lambda,\mu\to0^+,
\)
we conclude that the family of random elements
\(
A^{1/2}\mathscr D\chi_{\lambda,\ell}(\eta_\cdot),\)
\( \lambda>0,
\)
is Cauchy in probability in the Hilbert space
$L^2([0,T];H)$, as $\lambda\to0^+$.
On the other hand, by the stationarity of the
process $(\eta_t)$, we have
\begin{align}
  \label{091612-26}
&\mathbb E_{\nu_*}\int_0^T
\left\|
A^{1/2}\mathscr D
(\chi_{\lambda,\ell}-\chi_\ell)(\eta_s)
\right\|_H\,ds
\\
&\quad\leq
T\|A^{1/2}\|_{{\cal L}(H)}
\|\mathscr D\chi_{\lambda,\ell}
-\mathscr D\chi_\ell\|_{L^1(\nu_*;H)}
\longrightarrow0,\notag
\end{align}
as $\lambda\to0^+$, where the convergence follows
from the $L^1(\nu_*;H)$ convergence of the
respective Malliavin derivatives. Here $\|A^{1/2}\|_{{\cal L}(H)}$ is
the norm of the bounded operator $A^{1/2}:H\to H$.
By completeness of the space of random elements
with values in $L^2([0,T];H)$, equipped with the
topology of convergence in probability, there
exists an $L^2([0,T];H)$-valued random element $Z$
such that
\(
A^{1/2}\mathscr D\chi_{\lambda,\ell}(\eta_\cdot)
\longrightarrow Z\)
 in probability in $L^2([0,T];H)$.
Hence, we conclude that
\(
Z=A^{1/2}\mathscr D\chi_\ell(\eta_\cdot),\)
\(\mathbb P_{\nu_*}\)   a.s.
In particular, from \eqref{091612-26}
\begin{equation}\label{eq:limiting-derivative-convergence}
\int_0^T
\left\|
A^{1/2}\mathscr D
(\chi_{\lambda,\ell}-\chi_\ell)(\eta_s)
\right\|_H^2\,ds
\longrightarrow0
\end{equation}
in probability, as $\lambda\to0^+$.

Consequently, by the quadratic variation formula
for $M_{\lambda,\ell}$ and
\eqref{eq:limiting-derivative-convergence}, we have
\begin{align*}
\langle M_{\lambda,\ell}\rangle_T
=
2\int_0^T
\|A^{1/2}\mathscr D\chi_{\lambda,\ell}(\eta_s)\|_H^2
\,ds
 \longrightarrow
2\int_0^T
\|A^{1/2}\mathscr D\chi_\ell(\eta_s)\|_H^2\,ds
\end{align*}
in probability.
Comparing the above with
\eqref{eq:limiting-bracket-convergence}, we obtain
\[
\langle M_\ell\rangle_T
=
2\int_0^T
\|A^{1/2}\mathscr D\chi_\ell(\eta_s)\|_H^2\,ds,
\qquad \mathbb P_{\nu_*}\text{ a.s.}
\]
Since $T>0$ is arbitrary and both sides of the
above equality are continuous functions of $T$,
the equality holds almost surely simultaneously
for all $T\geq0$.
This completes the proof.
\end{proof}

\subsection{Central limit theorem. The end of the proof of Theorem \ref{CLT}}

We first consider the process $(\eta_t)_{t\geq0}$
under the stationary law $\mathbb P_{\nu_*}$.
Recall that
\[
x_\ell(t)=\int_0^t{\cal V}_\ell (\eta_s)\,ds,
\qquad \ell=1,\ldots,d.
\]
Since $\chi_\ell\in D({\cal L}_1)$ and satisfies
\(
-{\cal L}_1\chi_\ell={\cal V}_\ell,
\)
we can write
\begin{equation}\label{eq:martingale-decomposition}
x_\ell (t)=M_\ell (t)+\chi_\ell (\eta_0)-\chi_\ell (\eta_t),
\qquad \ell=1,\ldots,d,
\end{equation}
where $\big(M_\ell (t)\big)$ the square integrable $({\cal F}_t)$
martingale is defined in  \eqref{Mlt}.
By stationarity of the process $(\eta_t)$ and
the fact that $\chi_\ell\in L^1(\nu_*)$, we have
\begin{align*}
\mathbb E_{\nu_*}
\left|
\frac{\chi_\ell (\eta_0)-\chi_\ell (\eta_t)}{\sqrt{t}}
\right|
 \leq
\frac{2}{\sqrt{t}}\|\chi_\ell\|_{L^1(\nu_*)}
\longrightarrow0,
\qquad t\to+\infty.
\end{align*}
Consequently,
\begin{equation}\label{eq:corrector-negligibility}
\frac{x_\ell (t)-M_\ell (t)}{\sqrt{t}}
\longrightarrow0
\quad\text{in }L^1(\mathbb P_{\nu_*}),
\qquad t\to+\infty.
\end{equation}
According to Corollary \ref{cor032711-26}, the process
\[
{\bf M}(t):=(M_1(t),\ldots,M_d(t)),
\qquad t\geq0,
\]
is a continuous, square integrable $\bbR^d$-valued martingale.
Moreover, its quadratic covariation is given by 
\begin{equation}\label{eq:CLT-cross-variation}
\langle M_\ell,M_m\rangle_t
=
2\int_0^t
\left\langle
A^{1/2}\mathscr D\chi_\ell(\eta_s),
A^{1/2}\mathscr D\chi_m(\eta_s)
\right\rangle_H\,ds,
\end{equation}
for any $\ell,m=1,\ldots,d$.
Since
\(
\mathscr D\phi_\ell\in L^2(\nu_*;H),\)
 \(\ell=1,\ldots,d
\)
and $A$ is a bounded operator on $H$, we conclude
from the Cauchy--Schwarz inequality that
\[
\left\langle
A^{1/2}\mathscr D\chi_\ell,
A^{1/2}\mathscr D\chi_m
\right\rangle_H
\in L^1(\nu_*).
\]
By the ergodicity of the stationary process
$(\eta_t)$ and the individual ergodic theorem, we obtain
\begin{align*}
\frac{1}{t}\langle M_\ell,M_m\rangle_t
&=
\frac{2}{t}\int_0^t
\left\langle
A^{1/2}\mathscr D\chi_\ell (\eta_s),
A^{1/2}\mathscr D\chi_m(\eta_s)
\right\rangle_H\,ds
\\
&\longrightarrow
2\int_{\cal E}
\left\langle
A^{1/2}\mathscr D\chi_\ell,
A^{1/2}\mathscr D\chi_m
\right\rangle_H\,d\nu_*
=\sigma_{\ell,m},
\end{align*}
$\mathbb P_{\nu_*}$ a.s., as $t\to+\infty$.
The martingale ${\bf M}(t)$
has stationary and ergodic increments under
$\mathbb P_{\nu_*}$.
It can be seen that
$\Sigma$ is strictly positive definite. Indeed, for any nonzero $\theta\in\R^d$,
let
\[
  \chi_\theta=\sum_{\ell=1}^d\theta_\ell\chi_\ell,\qquad
  \VV_\theta=\sum_{\ell=1}^d\theta_\ell\VV_\ell .
\]
By the construction of the corrector,
\[
 -\LL_1\chi_\theta=\VV_\theta,
 \qquad\mbox{and}\quad 
 \theta^\top\Sigma\theta
 =2\int_{\E}\|A^{1/2}D\chi_\theta\|_H^2\,d\nu_* .
\]
If $\theta^\top\Sigma\theta=0$, then, by $A\ge aI$ and equivalence
of $\nu_*$ and $\pi$,
\(
 D\chi_\theta=0\), \(\pi\text{-a.s.}
\)
Consequently, $\chi_\theta$ is constant and hence $\VV_\theta=0$.
However, assumption V4) implies that
\[
 \|\VV_\theta\|_{L^2(\pi)}^2
 =\int_{\R^d}\hat\Gamma(k)\theta\cdot \theta\,dk>0,
\]
which is a contradiction. 

By the central limit theorem for martingales
(see e.g. \cite[Section~2.1]{KLO}), we conclude that
\begin{equation}\label{eq:martingale-CLT}
\lim_{t\to+\infty}\bbE_{\nu_*}\Big|\bbE\Big[ \exp\Big\{\frac{i {\bf M}(t)\cdot
      \theta}{\sqrt{t}}\Big\}\Big|{\cal F}_0\Big]-\exp\big\{-\frac12\Sigma \theta\cdot\theta\big\}\Big|=0,
\end{equation}
where $\bbE_{\nu_*}$ is the expectation with respect to $\mathbb
P_{\nu_*}$ and $\Sigma=[\sigma_{\ell,m}]_{\ell,m=1}^d$ is given by
\[
\sigma_{\ell,m}
=
2\int_{\cal E}
\left\langle
A^{1/2}\mathscr D\chi_\ell,
A^{1/2}\mathscr D\chi_m
\right\rangle_H\,d\nu_*.
\]
Combining \eqref{eq:corrector-negligibility}
and \eqref{eq:martingale-CLT}, 
we conclude that
\begin{equation}
  \label{011712-26}
\lim_{t\to+\infty}\bbE_{\nu_*}\Big|\bbE\Big[ \exp\Big\{\frac{i x(t)\cdot
      \theta}{\sqrt{t}}\Big\}\Big|{\cal F}_0\Big]-\exp\big\{-\frac12\Sigma \theta\cdot\theta\big\}\Big|=0.
\end{equation}
To complete the proof  of  Theorem \ref{CLT}  we need to replace the
expectation  $\bbE_{\nu_*}$ by  $\bbE_{\pi}$ that corresponds to
taking, as the initial distribution, $\pi$ - the law of $V(0,\cdot)$.
Denote by ${\cal Z}_t$ the expression under the expectation
$\bbE_{\nu_*}$ in \eqref{011712-26}.
Fix $\eps>0$. Then,
\begin{align*}
  &\bbE_{\pi}{\cal Z}_t\le  \bbE_{\pi}\big[{\cal Z}_t, \Phi_*({\cal
  V}_0)\ge \eps\big]+2\bbP_{\pi}\big[ \Phi_*({\cal
    V}_0)< \eps\big]\\
  &
    \le \frac1\eps \bbE_{\nu_*}{\cal Z}_t +2\bbP_{\pi}\big[ \Phi_*({\cal
  V}_0)< \eps\big].
  \end{align*}
Taking the limit on the rightmost side, first in $t\to+\infty$ and
then with $\eps\to0+$, from \eqref{011712-26} and the fact
that $\Phi_*>0$, $\pi$ a.e. we conclude \eqref{082711-26}. 
  \qed

\section{Proof of Theorem \ref{thm010812-26a}}
\label{sec7}

Recalling \eqref{arho}  and \eqref{rho} we consider in   the fields
satisfying
\begin{equation}
  \label{rho-a}
  a> \rho_*.
\end{equation}

\subsection{Finite Dimensional Approximation  of the velocity field}
\label{sec10.1}

The material in this section is covered in details in \cite[Section
5]{K26a}.  The main results are presented here for the convenience of
a reader.

\subsubsection{Finite dimensional approximation of   measure $\pi$.}
\label{sec5.1.1}
For an arbitrary integer
$N\geq1$ let $\Lambda_N:=\{j\in \bZ^d:0<| j|\leq N2^N\}$.
Let \[
\Delta_0^{(N)}:=\{k=(k_1,\cdots,k_d)\in \R^d: -2^{-N-1}\leq
k_\ell<2^{-N-1},\,\ell=1,\ldots,d\}
\]
and $\Delta_{ j}^{(N)}:= j 2^{-N}+\Delta_0^{(N)}$, $ j\in \Lambda_N$.
In   \cite[Section 3.2.1]{K26a} we have shown  the existence of a
 Gaussian white noise spectral measure
$\hat W_0(dk)$ such that 
 \begin{equation}
  \label{hWt1}
  \begin{split}
    &
   \int_{\bbR^d}   V(0,x)\cdot\varphi(x)dx= (2\pi)^{-d/2}\int_{\bbR^d} \hat\varphi(k)\cdot
    \hat\Gamma^{1/2}(k)\hat W_0  (dk;w),\quad \varphi \in H .
  \end{split}
\end{equation}
Let  
\begin{align*}
& X_{ j}^{(N)} = (X_{ j,1}^{(N)} ,\ldots, X_{ j,d}^{(N)} ),\quad  Y_{
                 j}^{(N)} = (Y_{ j,1}^{(N)} ,\ldots, Y_{ j,d}^{(N)} )
\end{align*}
be the random vectors given by 
 \[
   \begin{split}
 &X_{ j}^{(N)} :=\frac{1}{(2\pi)^{d/2}}
\operatorname{Re}\int_{\Delta_j^{(N)}}
\hat\Gamma^{1/2}(k)\widehat W_0(dk),\\
&
Y_{ j}^{(N)}  :=-\frac{1}{(2\pi)^{d/2}}
\operatorname{Im}\int_{\Delta_j^{(N)}}
\hat\Gamma^{1/2}(k)\widehat W_0(dk). 
\end{split}\]
Since  $\hat W_0 (-A)=
\hat W_0^\star (A)$ and the structure measure $\hat \Gamma$ is absolutely
continuous w.r.t. the Lebesgue measure, we have
$$X_{-{ j}}^{(N)} =X_{ j}^{(N)} ,\quad
Y_{-{ j}}^{(N)} =-Y_{ j}^{(N)} ,\quad \pi-\mbox{a.s.}
$$
In addition  $X_{ j}^{(N)} $,
$Y_{ j}^{(N)} $, ${ j}\in \Lambda_N^+$ are zero mean, independent
real Gaussian random vectors 
over probability space ${\cal T}:=\big({\cal E},{\cal B}({\cal E}),\pi\big)$. Here
$\La_N^+$ is the subset of $\La_N$ consisting of those
${ j}=(j_1,\cdots,j_d)$ whose last non-vanishing component is
positive.  
The covariance  of each pair  $\big(X_{ j}^{(N)} , X_{ j'}^{(N)} \big)$, or
 $\big(Y_{ j}^{(N)} , Y_{ j'}^{(N)} \big)$ equals $\frac12 S_{
   j,j'}^{(N)}$, where  
\begin{equation}
\label{2105}
S_{ j,j'}^{(N)} :=\, \delta_{j,j' }\int\limits_{\Delta^{(N)}_{ j}}
\hat{\Gamma}( k) \,d k, \quad{ j,j'}\in \Lambda_N^+.
\end{equation}
Let $\Upsilon_N$ denote the cardinality of $\La_N^+$. Set ${\cal
  E}^{(N)}:=\mathop{(\bbR^d)}^{2\Upsilon_N}$ and 
${\frak q}_N:{\cal E}\rightarrow {\cal
  E}^{(N)}$
 by
 \begin{equation}
   \label{qN}
{\frak q}_N :=\left(X_{ j}^{(N)} , \,Y_{ j}^{(N)} \right)_{
{ j}\in \Lambda_N^+}.
\end{equation}
Let
${\frak j}_N:{\cal E}^{(N)}\rightarrow {\cal E}$ be defined by
\begin{equation}
  \label{jN}
{\frak j}_N(\bba,\bbb)( x):=\sum\limits_{{ j}\in\La_N}\,(
a_{ j}\cos( k_{ j}\cdot x)+b_{ j}\sin( k_{ j}\cdot x)), \quad x\in
\bbR^d,
\end{equation}
 with the convention $a_{-{ j}}=a_{ j}$, $b_{-{ j}}=-b_{ j}$. Here
 $k_{ j}\in \Delta_j^{(N)}$ is assumed to satisfy  $k_{ j}=-k_{ -j}$
 and 
\(
\hat\Gamma(k_j)>0.
\)
 To simplify the presentation, throughout this section
we shall assume that the finite dimensional
approximations are constructed in such a way that
\begin{equation}
  \label{eq:embedding-approx}
 {\frak j}_N({\cal E}^{(N)})\subseteq{\cal E},
  \qquad N\geq 1.
\end{equation}
This assumption is made solely for notational
convenience and can be dispensed with, as explained
in \cite[Section 5.2.1]{K26a}.
Let $\mu^{(N)}:=\pi\,{\frak q}_N^{-1}$. It is a Gaussian measure on
${\cal E}^{(N)}$, which is the joint law of
$\left(X_{ j}^{(N)} ,\, Y_{ j}^{(N)} \right)_{ { j}\in \La_N^+}$.  For notational convenience, we shall assume that \(\mu^{(N)}\) is non-degenerate. Otherwise, the same argument applies upon restricting the dynamics to the linear support of \(\mu^{(N)}\).
For any  $(\bba,\bbb):=(a_{ j},b_{ j})_{{ j}\in\La_N^+}$
and $ x\in \mathbb R^d$ we define
\begin{equation}
  \label{txN}
\tau_{ x}^{(N)}(\bba,\bbb):=\left(a_{ j}\,\cos( k_{ j}\cdot x)+
b_{ j}\,\sin( k_{ j}\cdot x),-a_{ j}\,\sin( k_{ j}\cdot x)+
b_{ j}\,\cos( k_{ j}\cdot x)\right)_{{ j}\in\La_N^+}.
\end{equation}
Obviously $\mu^{(N)}\tau^{(N)}_ x=\mu^{(N)}$ and
${\frak j}_N\circ\tau^{(N)}_ x=\tau_ x\circ {\frak j}_N$, $ x\in\bbR^d$. We
can introduce the gradient operator
 $\nabla^{(N)}=(D_{1,N},\cdots,D_{d,N})$
 as the $L^2(\mu^{(N)})$--generator of the
 group of motions $U^ x_N F:=F\circ\tau^{(N)}_ {x}$, $ x\in\bbR^d$. 
 The abstract laplacian is given by
\[
\Delta^{(N)}F:=D_{1,N}^2F+\cdots+D_{d,N}^2F,\mbox{ for any }F\in
L^2(\mu^{(N)})\cap C^\infty({\cal E}^{(N)}).
\]
Let $n\geq0$ be an integer. We denote by ${\cal P}_n^{(N)}$ the
space of all polynomials in variables $(\bba,\bbb)$ of degree at most $n$,
${\cal P}^{(N)}$ the space of all polynomials and
 ${\cal H}_n^{(N)}:={\cal P}_n^{(N)}\ominus{\cal P}_{n-1}^{(N)}$ the space of
 all Hermite polynomials of degree $n\geq0$
corresponding to the measure $\mu^{(N)}$. Here ${\cal
P}_{-1}^{(N)}:=\{0\}$. By $\frak p_n^{(N)}$ we denote the
$L^2(\mu^{(N)})$--orthogonal projection onto ${\cal H}_n^{(N)}$.
Let $F\in {\cal P}^{(N)}$, a direct calculation shows that
\begin{equation}\label{51802}
  \nabla^{(N)}\,F(\bba,\bbb)
=\sum\limits_{{ j}\in\La_N^+}\, k_{ j}\,(b_{ j}\cdot\nabla_{a_{ j}}-
a_{ j}\cdot\nabla_{b_{ j}})F(\bba,\bbb),
\end{equation}
and
\begin{equation}\label{51802b}
  \Delta^{(N)}\,F 
=\sum\limits_{{ j},{ j}'\in\La_N^+}\, k_{ j}\cdot k_{{ j}'}\,(b_{ j}\cdot\nabla_{a_{ j}}-
a_{ j}\cdot\nabla_{b_{ j}})\,(b_{{ j}'}\cdot\nabla_{a_{{ j}'}}-
a_{{ j}'}\cdot\nabla_{b_{{ j}'}})F .
\end{equation}
Here $\nabla_{a_{ j}}$, $\nabla_{b_{ j}}$ correspond to the
"standard"
gradient operators in  $\R^d$ space with respect to the indicated
variables.

Let $\pi^{(N)}$ be a Gaussian measure
on $({\cal E},{\cal B}({\cal E}))$ defined by
\begin{equation}
  \label{2315}
\pi^{(N)}:=\pi\,({\frak j}_Nq_N)^{-1}.
\end{equation}
The measures  $\pi^{(N)}$
converge weakly, as $N\rightarrow+\infty$, to  $\pi$, see
\cite[Proposition 5.1]{K26a}.

Let
$\Pi_N:L^2(\mu^{(N)})\rightarrow L^2(\pi )$,  $J_N:{\cal P}^{reg}\rightarrow
{\cal P}^{(N)}$ be the linear maps given by (cf \eqref{qN})
\begin{equation}
  \label{010812-26}
  \begin{split}
   & \Pi_N F(w)=F({\frak q}_N(w)), \quad w\in {\cal E}\quad\mbox{and}\\
 & J_N F(\bba,\bbb)=F({\frak j}
 _N(\bba,\bbb)), \quad (\bba,\bbb)\in  {\cal E}^{(N)}.
\end{split}
\end{equation}

\subsubsection{Approximation of the Markovian dynamics.}  Let $\bw_{ j}^{(N)}(\cdot)$, $\tilde{\bw}_{ j}^{(N)}(\cdot)$, ${ j}\in\La_N^+$ be
independent standard $d$ dimensional Brownian motions over ${\cal T}_W:=(\Om,{\cal F},\bbP)$ and
\begin{equation}
\label{2401}
\epsilon_{ j}^{(N)}:=\sqrt{\al(k_{ j})\,S_{ j}^{(N)}},\quad\forall\,{ j}\in \Lambda_N^+.
\end{equation}
 Let also   $(\bba,\bbb):=(a_{ j},b_{ j})_{ { j}\in
\Lambda_N^+}$ be given. We  define
\begin{equation}
  \label{OmN}
\Om^{(N)}(t;\bba,\bbb,\om)\linebreak:=\left(a_{ j}(t;\bba,\bbb,\om),b_{ j}(t;\bba,\bbb,\om)\right)_{
  { j}\in \Lambda_N^+},\quad t\geq0
\end{equation}by
\begin{equation} \label{0311} \left\{ \begin{array}{l} d
a_{ j}(t;\bba,\bbb,\om)=-\al(k_{ j}) a_{ j}(t;\bba,\bbb,\om)d t+\epsilon_{ j}^{(N)} d\bw_{ j}^{(N)}(t;\om),\\
 d b_{ j}(t;\bba,\bbb,\om)=-\al(k_{ j}) b_{ j}(t;\bba,\bbb,\om)d t+\epsilon_{ j}^{(N)} d\tilde{\bw}_{ j}^{(N)}(t;\om),
\end{array}
\right.
\end{equation}
with $a_{ j}(0;\bba,\bbb,\om)=a_{ j}$,  $b_{ j}(0;\bba,\bbb,\om)=b_{ j}$, ${ j}\in
\Lambda_N^+$.
Equations
(\ref{0311}) can be explicitly solved and we can write that
\begin{equation}
  \label{011911-26}
\Om^{(N)}(t;\bba,\bbb,\om)=\Theta(t;\bba,\bbb)+\Xi(t;\om),
\end{equation}
with
\[
\Theta(t;\bba,\bbb):=( e^{-\al(k_{ j})t} a_{ j}, e^{-\al(k_{ j})t} b_{ j})_{{ j}\in\La_N^+},
\]
\begin{equation}
  \label{012012-26}
\Xi(t;\om):=\left(\int\limits_0^t e^{-\al(k_{ j})(t-s)}\epsilon_{ j}^{(N)} d\bw_{ j}^{(N)}(s;\om),
\int\limits_0^t e^{-\al(k_{ j})(t-s)}\epsilon_{ j}^{(N)} d\tilde{\bw}_{ j}^{(N)}(s;\om)\right).
\end{equation}

Let
\(
{\cal V}^{(N)}(t;w,\om):={\frak j}_N\circ\Om^{(N)}(t;{\frak q}_N(w),\om)\), \( t\geq0
\)
be an Ornstein-Uhlenbeck process over ${\cal T}_W\otimes{\cal T}$ with values  in ${\cal E}$ and
$V^{(N)}(t,x)$  the corresponding random fields given by
\begin{equation}
  \label{VNx0}
  \begin{split}
    &v^{(N)}(t,x; \bba,\bbb,\om) := {\frak j}_N\circ\Om^{(N)}(t; \bba,\bbb,\om)(x)
    \\
    &
    =\sum\limits_{{ j}\in\La_N}\,(
a_{ j}(t)\cos( k_{ j}\cdot x)+b_{ j}(t)\sin( k_{ j}\cdot x)),\quad
t\geq0,\,x\in\bbR^d
\end{split}
\end{equation}
and
\begin{equation}
  \label{VNx}
V^{(N)}(t,x;w,\om) :={\frak j}_N\circ\Om^{(N)}(t;{\frak q}_N(w),\om)(x) =v^{(N)}(t,x; {\frak q}_N(w),\om) ,\quad t\geq0.
\end{equation}

Let $(P^t_N)$, ${\cal M}_N$, ${\cal E}_{{\cal
M}_N}(\cdot,\cdot)$ be  the respective $L^2(\mu^{(N)})$ semigroup
and generator and   Dirichlet form
corresponding to the process
$\Om^{(N)}(\cdot)$ given by (\ref{0311}).
The following two results have been shown in \cite[Propositions 5.2
and  5.3]{K26a}
\begin{proposition}
\label{083101} ${\cal P}^{(N)}$ forms a core of the generator of
${\cal M}_N$ and
\begin{equation}\label{083101b}
  {\cal M}_NF=\sum\limits_{{ j}\in \La_N^+}\al(k_{ j})({\cal M}_{a_{ j}}+{\cal
  M}_{b_{ j}})F,
\end{equation}
with
\begin{eqnarray}
\label{102401}
{\cal
M}_{a_{ j}}F(\bba,\bbb):=\frac12(S_{ j}^{(N)}\nabla_{a_{ j}},
\nabla_{a_{ j}})F(\bba,\bbb)-a_{ j}\cdot\nabla_{a_{
  j}}F(\bba,\bbb),&\nonumber\\
  \\
 {\cal
M}_{b_{ j}}F(\bba,\bbb):=\frac12 (S_{ j}^{(N)}\nabla_{b_{ j}},\nabla_{b_{ j}})F(\bba,\bbb)
-b_{ j}\cdot\nabla_{b_{ j}}F(\bba,\bbb),&\quad
\forall\, F\in {\cal P}^{(N)} . \nonumber
\end{eqnarray}
Here, as before, $(\bba,\bbb)=(a_{ j},b_{ j})_{{ j}\in\La_N^+}$.
\end{proposition}

\begin{proposition}
\label{prop2171}
~~~~~~~~~~~\\
\indent$i)$ For any $F\in {\cal P}^{reg}$ we have
\begin{equation}\label{312}
 \lim\limits_{N\uparrow+\infty}\Pi_NP^t_NJ_N F=P^t
F\,\,\mbox{ in any }L^p(\pi), \,p\in[1,+\infty).
\end{equation}

$ii)$ For any  $F\in {\cal P}^{reg}$ we have $F\in D({\cal E}_L)$
and
\begin{equation}\label{326}
\lim\limits_{N\rightarrow+\infty} {\cal E}_{{\cal M}_N}( J_NF,J_NF)={\cal E}_L( F, F).
\end{equation}

$iii)$ {\em The  Logarithmic Sobolev Inequality.} For
any $N\geq1$ and $F\in D({\cal E}_{{\cal M}_N})$
 \begin{equation}
\label{20112} a\int\limits_{}|F|^2\log |F|\,d\mu^{(N)}\leq {\cal
E}_{{\cal M}_N}(F,F)+a\|F\|_{L^2(\mu^{(N)})}^2\log\|F\|_{L^2(\mu^{(N)})} .
\end{equation}

$iv)$
Similarly, for any $F\in D({\cal E}_L)$
\begin{equation}
\label{2011} a\int|F|^2\log |F|d\pi\leq
{\cal E}_L(F,F)+a\|F\|_{L^2}^2\log\|F\|_{L^2} .
\end{equation}

$v)$  {\em Spectral gap estimate.} 
  For any $F\in {\cal H}_{n}^{(N)}$ we have
\begin{equation}
\label{2011b} na\|F\|_{L^2(\mu^{(N)})}^2\leq
{\cal E}_{{\cal M}_N}(F,F)\le \frac{n}{a}\|F\|_{L^2(\mu^{(N)})}^2 .
\end{equation}

\end{proposition}

\subsubsection{Finite dimensional approximation of the Lagrangian process.}
\label{sec5.2}

For $(\bba,\bbb)\in {\cal E}^{(N)}$ we define, cf \eqref{VNx0},
\begin{equation}
\label{kiib1} \left\{
\begin{array}{l}
\dfrac{d x^{(N)}(t; \bba,\bbb,\om)}{dt}=v^{(N)}\big(t, x^{(N)} 
  (t;\bba,\bbb,\om);\bba,\bbb,\om\big) ,\quad t\ge0,
  \\
\\  x^{(N)} (0; \bba,\bbb,\om)=0.
\end{array}
\right. \end{equation}
Then    $ x^{(N)} (t;w,\om):=x^{(N)}(t; {\frak q}_N(w),\om)$ is the solution of the ODE
\begin{equation}
\label{kiib} \left\{
\begin{array}{l}
\dfrac{d x^{(N)}(t;w,\om)}{dt}=V^{(N)}(t, x^{(N)} 
  (t;w,\om);w,\om) ,\quad t\ge0,
  \\
\\  x^{(N)} (0;w,\om)=0.
\end{array}
\right. \end{equation}

 Set
\begin{equation}\label{112701}
   \eta^{(N)} (t;  \bba,\bbb,\om):=
 \tau^{(N)}_{ x^{(N)} 
 (t; \bba,\bbb,\om} \Om^{(N)}(t;\bba,\bbb,\om),\quad
\,(\bba,\bbb,\om )\in {\cal E}^{(N)}\times \Sigma,\quad t\geq0
\end{equation}
 for any $(\bba,\bbb)=(a_j ,b_j )_{j \in
 \La_N^+}\in{\cal E}^{(N)}$.
It is an ${\cal E}^{(N)}$--valued process defined over
${\cal T}_W $.

A standard application of It\^o stochastic calculus leads to the following.
\begin{proposition}
\label{prop083102}
{\em i}$)$ For any $(\bba,\bbb)\in {\cal E}^{(N)}$ the process
$\eta^{(N)} (\cdot)=(\tilde{a}_j (\cdot;\bba,\bbb),$$
\tilde{b}_j (\cdot;\bba,\bbb))_{j \in\La_N^+}$
is an ${\cal E}^{(N)}$--valued diffusion   described by the
stochastic differential equation
\begin{align}\label{083103}
d\tilde{a}_j (t;\bba,\bbb)&=\left[-\al(k_j)\tilde{a}_j (t;\bba,\bbb)+
2\left(\sum\limits_{j '\in\La_N^+}\tilde{a}_{j '}(t;\bba,\bbb)\right)
\cdot
 k_j \,\tilde{b}_j (t;\bba,\bbb) \right]dt\nonumber\\
&+\epsilon_j ^{(N)}\,d\tilde{\bw}_j (t) \nonumber\\
d\tilde{b}_j (t;\bba,\bbb)&=\left[-\al(k_j)\tilde{b}_j (t;\bba,\bbb)-
2\left(\sum\limits_{j '\in\La_N^+}\tilde{a}_{j '}(t;\bba,\bbb)\right)\cdot
 k_j \,\tilde{a}_j (t;\bba,\bbb) \right]\,dt\nonumber\\
&+\epsilon_j ^{(N)}\,d\tilde{\bw}_j '(t) \nonumber\\
\tilde{a}_j (0;\bba,\bbb)&=a_j ,\quad\tilde{b}_j (0;\bba,\bbb)=b_j ,
\quad\forall\,j \in\La_N^+.\qquad\qquad\qquad\qquad\qquad
\qquad\qquad\end{align} Here
$\left(\tilde{\bw}_j (\cdot),\tilde{\bw}_j '(\cdot)\right)_{j \in\La_N^+}$,
$\tilde{\bw}(\cdot)$ are mutually independent standard
$d$-dimensional Brownian motions $($recall also that
$\epsilon_j ^{(N)}$ is given by $(\ref{2401})$$)$.

{\em ii}$)$  The generator of the diffusion described by $(\ref{083103})$ is
given by
\begin{equation}\label{112807}
  {\cal L}_{N}F=\big(\ {\cal M}_N+{\cal S}_N+{\cal A}_N\big)F,\quad F\in
C_0^\infty({\cal E}^{(N)}),
\end{equation}
where
\begin{eqnarray}
{\cal S}_NF:= -\frac12 \big(\nabla^{(N)}\cdot \mathbb{V}^{(N)}\big)F,&\nonumber\\ {\cal
A}_NF:=\mathbb{V}^{(N)}\cdot\nabla^{(N)} F +\frac12(\nabla^{(N)}\cdot \mathbb{V}^{(N)})F,&\quad F\in
C^\infty_0({\cal E}^{(N)}).\label{112807b}
\end{eqnarray}
 Here $\nabla^{(N)}$ is defined in \eqref{51802} and 
\begin{equation}
\label{2321}
\mathbb{V}^{(N)}(\bba,\bbb):=(\mathbb{V}^{(N)}_1(\bba,\bbb),\cdots,
\mathbb{V}^{(N)}_d(\bba,\bbb)):=2\sum\limits_{j \in \La_N^+}a_j .
\end{equation}

{\em iii}$)$ Operator ${\cal S}_N$, resp. ${\cal A}_N$, is symmetric,
resp. antisymmetric, in the scalar product $\langle \cdot,\cdot\rangle_{L^2(\mu^{(N)})}$.

{\em iv}$)$  Let
$
  Q^t_{N}F(\bba,\bbb):=\bbE 
 F(\eta^{(N)} (t;\bba,\bbb)),
$ $t\ge0$. 
It is the transition of probability semigroup for $(\eta^{(N)}_t)$, 
i.e.
\begin{equation}
\label{9022b}
 \bbE_W\big[F\big(\eta^{(N)} (t+h;\bba,\bbb)\big)\big|{\cal F}_t^{(N)} 
\big]=Q^h_{N}
F\big(\eta^{(N)} (t;\bba,\bbb)\big),\quad \,t,h\geq0,\end{equation}
for $   F\in
C_b({\cal E}^{(N)})$, $(\bba,\bbb)\in {\cal E}^{(N)}$.
 Here $\left({\cal
F}_t^{(N)}\right)_{t\geq0}$ is the natural filtrations corresponding to
$\left(\bw_j (\cdot),\bw_j '(\cdot)\right)_{j \in \La_N^+}$.
\end{proposition}

\medskip

Semigroups
$\left(Q^t_N\right)_{t\geq0}$ approximate
$\left(Q^t\right)_{t\geq0}$, as $N\uparrow+\infty$   in the
following, see \cite[Proposition 5.5]{K26a}.
\begin{proposition}
  \label{prop2185}
  For any $F\in C_b({\cal E})$, $T>0$ and
  $p\in[1,+\infty)$ we have
  \begin{equation}
    \label{371}
    \lim_{N\to+\infty}
    \sup_{t\in[0,T]}
    \|\Pi_N Q_t^N J_N F-Q_t F\|_{L^p(\pi)}=0.
  \end{equation}
\end{proposition}

 \subsection{Construction of an invariant density}

 Let
\begin{equation}
  \label{rho-N}
  \rho_*^{(N)}:=\left\{\int_{{\cal E}^{(N)}}\Big(\nabla^{(N)}\cdot
    \mathbb{V}^{(N)}\Big)^2d\mu^{(N)}\right\}^{1/2}=2\|{\cal S}_N1\|_{L^2(\mu^{(N)})}.
\end{equation}
Thanks to \eqref{rho-a} we may assume that $N\ge N_0$ is such that
there exists $\delta>0$ for which
\begin{equation}
  \label{rho-a}
  a- \rho_*^{(N)}\ge \delta>0,\quad N\ge N_0.
\end{equation}

\subsubsection{Ansatz for the Fokker-Planck equation}

\label{sec12.1}

We are seeking  $\Phi ^{(N)}\in
 L^2(\mu^{(N)})$ the density, with respect to $\mu^{(N)}$, of
 the invariant measure under the dynamics described in \eqref{083103}. It
 is nonegative,
satisfies   $\int\Phi ^{(N)}d\mu^{(N)}=1$ and formally, cf \eqref{012511-26},
\begin{equation}\label{90501b}
\left({\cal M}_{N}+{\cal S}_N-{\cal
A}_N\right)\Phi^{(N)}=0.
\end{equation}
Suppose that $F_{0}^{(N)}=1$ and $F_n^{(N)}={\frak p}_n^{(N)}\Phi
^{(N)}$, where ${\frak p}_n^{(N)}$ is the orthogonal projection onto
the space of $n$-th degree Hermite polynomials ${\cal H}_n^{(N)}$.
Note that
\begin{equation}
  \label{020911-26}
\frak p_m^{(N)}\left({\cal S}_N-{\cal
A}_N\right)F=0,\quad\mbox{ if }F\in {\cal H}_n^{(N)}\,\mbox{ and }\,|m-n|\ge2.
\end{equation}
Recall that $V_j^{(N)}$ belongs to
the first Wiener chaos $\mathcal H_1^{(N)}$.
By the multiplication formula for Hermite polynomials,
for any $F\in\mathcal {\cal H}_n^{(N)}$ we have, see e.g. \cite[Chapter 3, §
3.1]{janson} we have
\(
\mathbb{V}_j^{(N)}F
\in
\mathcal H_{n-1}^{(N)}
\oplus
\mathcal H_{n+1}^{(N)}.
\) Therefore
\begin{equation}
  \label{020911-26}
  \begin{split}
    & \frak p_n^{(N)} \Big(\mathbb{V}^{(N)}_jF \Big)=0\quad\mbox{and}\\
    &
    \frak p_n^{(N)} \Big(\nabla^{(N)}_{j}\mathbb{V}^{(N)}_jF \Big)=0
    \quad \mbox{ if }F\in
    {\cal H}_n^{(N)}\mbox{ and }\,j=1,2,\ldots,d.
    \end{split}
\end{equation}
In particular we have, see \eqref{112807b},
\begin{equation}
  \label{031011-26}
  \langle{\cal S}_N F,F\rangle_{L^2(\mu^{(N)})}=0,\quad\mbox{ if }F\in {\cal H}_n^{(N)}.
  \end{equation}

We can rewrite
(\ref{90501b}),
using orthogonal projections onto the Hermite polynomial spaces,  as follows
\begin{align}\label{90505d}
  &{\cal M}_{N}F_1^{(N)} +\frak p_1^{(N)}{\cal
S}_N F_{2}^{(N)} -\frak p_1^{(N)}{\cal
A}_N F_{2}^{(N)} =\sum_{j=1}^d\nabla^{(N)}_j\mathbb{V}^{(N)}_j ,\nonumber\\
&{\cal M}_{N}F_n^{(N)}+\frak p_n^{(N)}{\cal S}_N F_{n-1}^{(N)}+\frak p_n^{(N)}{\cal
S}_N F_{n+1}^{(N)}\\
  &
    -\frak p_n^{(N)}{\cal A}_N F_{n-1}^{(N)}-\frak p_n^{(N)}{\cal
A}_N F_{n+1}^{(N)}=0,\quad\ n= 2,3,\ldots.\nonumber
\end{align}
Then, if  there exists  a solution of \eqref{90505d} such that
\begin{equation}
  \label{040911-26}
  \sum_{n=0}^{+\infty}\|F_{n}^{(N)}\|_{L^2(\mu^{(N)})}^2<+\infty,
\end{equation}
then we can define
\begin{equation}
  \label{050911-26}
 \Phi^{(N)}:= \sum_{n=0}^{+\infty} F_{n}^{(N)} ,
\end{equation}
where the series converges in $L^2(\mu^{(N)})$.
In addition, $\Phi^{(N)}$ satisfies the formal Fokker-Planck equation for the
invariant density for the dynamics of the discrete approximation
defined \eqref{083103}. It turns out that
$d\nu^{(N)}:=\Phi^{(N)}d\mu^{(N)}$ is the unique invariant measure for
the diffusion described by the dynamics \eqref{083103}. If we can prove a bound on   $\|\Phi^{(N)}
\|_{L^2(\mu_N)}$ that does not depend on $N$, then taking the limit as
$N\to+\infty$,  repeating the argument
used in \cite[Section 6.4]{K26a},
we   construct $\Phi_*\in L^2(\pi)$  that is invariant under the
semigroup  $(Q_t^\star)_{t\geq 0}$. In fact using the log Sobolev
estimate we can show that \eqref{041112-26} holds.

\subsubsection{Galerkin approximation}

Fix $n\in\mathbb N$ and $n\ge2$. Let $\tilde F_{0,n}^{(N)} =1$. We
shall consider the following  finite dimensional system of linear equations
\begin{align}\label{90505da}
  &{\cal M}_{N}\tilde F_{1,n}^{(N)} +\frak p_1^{(N)}{\cal
S}_N \tilde F_{2,n}^{(N)} -\frak p_1^{(N)}{\cal
A}_N \tilde F_{2,n}^{(N)}  
    = -2 {\cal
S}_N \tilde F_{0,n}^{(N)}  ,\nonumber\\
&{\cal M}_{N}\tilde F_{k,n}^{(N)}+\frak p_k^{(N)}{\cal S}_N \tilde F_{k-1,n}^{(N)}+\frak p_k^{(N)}{\cal
S}_N \tilde F_{k+1,n}^{(N)}\\
  &
    -\frak p_k^{(N)}{\cal A}_N \tilde F_{k-1,n}^{(N)}-\frak p_k^{(N)}{\cal
    A}_N \tilde F_{k+1,n}^{(N)}  =0,\quad\ k= 2,3,\ldots,n-1,\nonumber\\
  &{\cal M}_{N}\tilde F_{n,n}^{(N)}+\frak p_n^{(N)}{\cal S}_N \tilde
    F_{n-1,n}^{(N)}  
    -\frak p_n^{(N)}{\cal A}_N \tilde F_{n-1,n}^{(N)}   =0.\nonumber
\end{align}
The operator associated with the left hand side is coercive, see the
calculation below, therefore we have the following.
\begin{lemma}
  \label{lm010911-26}
  Equation \eqref{90505da} has a unique solution
  $\big(\tilde F_{k,n}^{(N)}\big)_{k=1,\ldots,n}$.
  \end{lemma}

Suppose now that   $\tilde
F_{k,n}^{(N)} $, $k=1,\ldots,n$ is the solution of \eqref{90505da}.
Let
\begin{equation}
  \label{021911-26}
\tilde F_{n}^{(N)}:=1+\sum_{k=1}^n \tilde F_{k,n}^{(N)} .
\end{equation}

Let
\begin{equation}
  \label{LF}
  \begin{split}
  {\frak L}^{(N)}_nF&:=\sum_{k=0}^n \frak p_k^{(N)} {\frak L}^{(N)}_nF,\quad F\in {\cal
    P}^{(N)}_n,\quad \mbox{where}\\
\frak p_1^{(N)} {\frak L}^{(N)}_nF &:={\cal M}_{N}  F_{1}  +\frak p_1^{(N)}{\cal
S}_N  F_{2}  -\frak p_1^{(N)}{\cal
A}_N   F_{2} ,\\
\frak p_k^{(N)} {\frak L}^{(N)}_nF &:={\cal M}_{N}  F_{k} +\frak p_k^{(N)}{\cal
  S}_N  F_{k-1} +\frak p_k^{(N)}{\cal
S}_N  F_{k+1} \\
  &    -\frak p_k^{(N)}{\cal A}_N  F_{k-1} -\frak p_k^{(N)}{\cal
      A}_N  F_{k+1}  ,\quad\ k= 2,3,\ldots,n-1,\\
      \frak p_n^{(N)}  {\frak L}^{(N)}_nF &:=  {\cal M}_{N} F_{n} +\frak
  P_n^{(N)}{\cal S}_N 
    F_{n-1}   
    -\frak p_n^{(N)}{\cal A}_N  F_{n-1} .
\end{split}
\end{equation}
With this notation we can rewrite \eqref{90505da} in the form
\begin{equation}
  \label{90505da1}
   - {\frak L}^{(N)}_n \tilde F_{n}^{(N)}=2{\cal
  S}_N 1.
\end{equation}

Multiply  both sides of equation \eqref{90505da1}  
scalarly by $\tilde F_{n}^{(N)}$ in $L^2(\mu^{(M)})$. We get
\begin{equation}
  \label{011011-26}
  \begin{split}
   & - \langle \tilde
   F_{n}^{(N)},{\frak L}^{(N)}_n \tilde F_{n}^{(N)} \rangle
   _{L^2(\mu^{(N)})}
   =\langle {\cal
  S}_N 1,  \tilde F_{n}^{(N)} \rangle _{L^2(\mu^{(N)})} ,
   \end{split}
\end{equation}
Using antisymmetry of   ${\cal
A}_N$ and symmetry of ${\cal
S}_N$   we have
\begin{align*}
 & - \langle \tilde
   F_{n}^{(N)},{\frak L}^{(N)}_n\tilde F_{n}^{(N)} \rangle
   _{L^2(\mu^{(N)})}
    =  
    -\sum_{k=1}^{n}  \langle \tilde
   F_{k,n}^{(N)}, {\cal M}_{N}  \tilde
   F_{k,n}^{(N)}\rangle
    _{L^2(\mu^{(N)})}
  \\
  &
    -2\sum_{k=1}^{n-1}  \langle \tilde
   F_{k,n}^{(N)},  {\cal
S}_N  \tilde
   F_{k+1,n}^{(N)}\rangle
   _{L^2(\mu^{(N)})}
     \end{align*}

 We have the
following.
\begin{proposition}
  \label{prop011011-26}
There exists a constant $C_0>0$ independent of $N,n$ such that
\begin{equation}
  \label{1291}
      \left|\langle{\cal
S}_NF,G\rangle_{L^2(\mu^{(N)})}\right|\leq 
\sqrt{n+1}\, \| {\cal
S}_N1\|_{L^2(\mu^{(N)})}\| F\|_{L^2(\mu^{(N)})}\|G\|_{L^2(\mu^{(N)})},
\end{equation}
for $ F\in
{\cal H}^{(N)}_n$, $G\in {\cal H}^{(N)}_{n+1}$,  $n=1,2,\ldots$.
\end{proposition}
\begin{proof}
Let $X:={\cal S}_N1\in\mathcal H_1^{(N)}$ and
$F\in\mathcal {\cal H}_n^{(N)}$, $n\geq 1$.
Recall that ${\cal S}_NF=XF$.

By the Gaussian creation--annihilation formula,
\[
XF={\frak p}_{n+1}^{(N)}(XF)+{\frak p}_{n-1}^{(N)}(XF),
\]
where the two terms are orthogonal. Moreover,
\[
\begin{aligned}
&\big|\langle{\cal
S}_NF,G\rangle_{L^2(\mu^{(N)})}\big|=\big|\langle {\frak p}_{n+1}^{(N)}(XF),G\rangle_{L^2(\mu^{(N)})}\big|\\
&=\big|\langle F, XG\rangle_{L^2(\mu^{(N)})}\big|=\big|\langle {\frak p}_{n}^{(N)}(XG),F\rangle_{L^2(\mu^{(N)})}\big|\leq  \sqrt{n+1}\|X\|_{L^2(\mu^{(N)})}
\|F\|_{L^2(\mu^{(N)})}
\|G\|_{L^2(\mu^{(N)})}.
\end{aligned}
\]
Here we use the estimate, see \cite[Theorem 13.7]{janson}
\begin{equation}
  \label{042012-26}
\begin{aligned}
\|  {\frak p}_{n}^{(N)}(XG)\|_{L^2(\mu^{(N)})}
&\le  (n+1)^{1/2} \|X\|_{L^2(\mu^{(N)})}\|G\|_{L^2(\mu^{(N)})} .
\end{aligned}
\end{equation}
This proves (\ref{1291}).
\end{proof}

Using \eqref{1291} and \eqref{2011b} we get
\begin{corollary}
  \label{prop011011-26}
We have
\begin{equation}
  \label{1291c}
  \begin{split}
    \left|\langle{\cal
        S}_NF,G\rangle_{L^2(\mu^{(N)})}\right|&\leq \frac{\|{\cal S}_N1\|_{L^2(\mu^{(N)})}}{
a\sqrt{n}}\, \left|\langle{\cal
M}_NF,F\rangle_{L^2(\mu^{(N)})}\right|^{1/2}\\
    &
   \times \left|\langle{\cal
M}_NG,G\rangle_{L^2(\mu^{(N)})}\right|^{1/2},\quad F\in
{\cal H}^{(N)}_n ,\, G\in
{\cal H}^{(N)}_{n+1} ,\quad n=1,2,\ldots.
\end{split}
\end{equation}
\end{corollary}
From the above corollary we have
\begin{equation}
  \label{041011-26}
  \begin{split}
    \left|\langle \tilde
   F_{k,n}^{(N)},  {\cal
  S}_N  \tilde
   F_{k-1,n}^{(N)} \right|&\leq \frac{\|{\cal S}_N1\|_{L^2(\mu^{(N)})}}{
a\sqrt{k-1}}\, \left|\langle \tilde
   F_{k,n}^{(N)},  {\cal
  M}_N  \tilde
   F_{k,n}^{(N)}\rangle_{L^2(\mu^{(N)})}\right|^{1/2}\\
    &
   \times \left|\langle \tilde
   F_{k-1,n}^{(N)},  {\cal
  M}_N  \tilde
   F_{k-1,n}^{(N)}\right|^{1/2},\quad  k=2,3,\ldots,n.
\end{split}
\end{equation}
We have
\begin{align*}
  &
  2 \Big|  \sum_{k=2}^{n}  \langle \tilde
   F_{k-1,n}^{(N)},  {\cal
  S}_N  \tilde
   F_{k,n}^{(N)} \rangle
    _{L^2(\mu^{(N)})}\Big| \le \frac{2\|{\cal S}_N1\|_{L^2(\mu^{(N)})}}{
a}\\
    &
   \times \sum_{k=2}^{n} \frac{1}{
\sqrt{k-1}}\, \left|\langle \tilde
   F_{k,n}^{(N)},  {\cal
  M}_N  \tilde
   F_{k,n}^{(N)}\rangle_{L^2(\mu^{(N)})}\right|^{1/2}\left|\langle \tilde
   F_{k-1,n}^{(N)},  {\cal
  M}_N  \tilde
   F_{k-1,n}^{(N)}\right|^{1/2},
\end{align*}
Hence,
\begin{align}
  \label{051911-26a}
 & - \langle \tilde
   F_{n}^{(N)},{\frak L}^{(N)}_n\tilde F_{n}^{(N)} \rangle
   _{L^2(\mu^{(N)})}\ge - \sum_{k=1}^{n}  \langle \tilde
   F_{k,n}^{(N)},  {\cal
M}_N  \tilde
   F_{k,n}^{(N)}\rangle
   _{L^2(\mu^{(N)})} \\
  &
    -\frac{2\|{\cal S}_N1\|_{L^2(\mu^{(N)})}}{
a}\sum_{k=2}^{n} \frac{1}{
\sqrt{k-1}}\, \left|\langle \tilde
   F_{k,n}^{(N)},  {\cal
  M}_N  \tilde
   F_{k,n}^{(N)}\rangle_{L^2(\mu^{(N)})}\right|^{1/2}  \left|\langle \tilde
   F_{k-1,n}^{(N)},  {\cal
  M}_N  \tilde
    F_{k-1,n}^{(N)}\right|^{1/2}\notag\\
  &
    \ge  \sum_{k=1}^{n}   \big|\langle \tilde
   F_{k,n}^{(N)},  {\cal
M}_N  \tilde
   F_{k,n}^{(N)}\rangle
   _{L^2(\mu^{(N)})} \big|-\frac{\|{\cal S}_N1\|_{L^2(\mu^{(N)})}}{
a}\sum_{k=2}^{n} \frac{1}{
\sqrt{k-1}}\, \left|\langle \tilde
   F_{k,n}^{(N)},  {\cal
  M}_N  \tilde
    F_{k,n}^{(N)}\rangle_{L^2(\mu^{(N)})}\right|\notag\\
  &
    -\frac{\|{\cal S}_N1\|_{L^2(\mu^{(N)})}}{
a}\sum_{k=2}^{n} \frac{1}{
\sqrt{k-1}}\, \left|\langle \tilde
   F_{k-1,n}^{(N)},  {\cal
  M}_N  \tilde
   F_{k-1,n}^{(N)}\rangle_{L^2(\mu^{(N)})}\right|\ge \frac{\delta}{a}
    \sum_{k=1}^{n}    \big|\langle \tilde
   F_{k,n}^{(N)},  {\cal
M}_N  \tilde
   F_{k,n}^{(N)}\rangle
   _{L^2(\mu^{(N)})} \big|, \notag
\end{align}
where
\begin{equation}
  \label{031911-26}
0<\delta\le  a- \rho^{(N)}_* .
\end{equation}
In conclusion we get the following result.
\begin{proposition}
  \label{prop011911-26}
 For any $\delta$ satisfying \eqref{031911-26} we have
 \begin{equation}
   \label{041911-26}
    \sum_{k=1}^{n}    \big|\langle \tilde
   F_{k,n}^{(N)},  {\cal
M}_N  \tilde
   F_{k,n}^{(N)}\rangle
   _{L^2(\mu^{(N)})} \big|\le
   \frac{a}{\delta^2} \big(\rho^{(N)}_*\big)^2
   \end{equation}
   for all $n\ge1$ and $N\ge N_0$. In particular, there exists $N_0$
   such that 
   \begin{equation}
   \label{051911-26}
    \sum_{k=1}^{n}    \big\| \tilde
   F_{n}^{(N)} \|_{L^2(\mu^{(N)})} \big|\le
   \Big(\frac{1}{\delta}\Big)^2\big(\rho _*+1\big)^2
 \end{equation}
 or all $n\ge1$ and $N\ge N_0$.
\end{proposition}
\proof The estimate \eqref{041911-26} follows from 
 \eqref{90505da1} and \eqref{051911-26a}.
 \qed


\subsubsection{Invariant density}
 
Fix $N\ge1$ and let
$\Phi^{(N)}\in L^2(\mu^{(N)})$
be the weak limit obtained from the finite-chaos
approximation  $\big(\widetilde F^{(N)}_n\big)$ described   in
Section~\ref{sec12.1}, as $n\to+\infty$.
Our goal in this section is to show that
$d\nu^{(N)}:=\Phi^{(N)}d\mu^{(N)}$ defines a probability measure, invariant under the dynamics described in \eqref{083103}.

The limiting
chaos equations imply
\begin{equation}
\label{eq:stationary-polynomial}
\big\langle \Phi^{(N)},{\cal L}_NH
\big\rangle_{L^2(\mu^{(N)})}=0,
\qquad H\in\mathcal P^{(N)},
\end{equation}
where ${\cal L}_N$ is the generator \eqref{112807}.
We conclude from it the following.
\begin{lemma}
For every $P\in\mathcal P^{(N)}$ and $t>0$,
\begin{equation}
\label{eq:stationary-semigroup}
\big\langle \Phi^{(N)},
{\cal L}_NQ_t^{(N)}P
\big\rangle_{L^2(\mu^{(N)})}=0.
\end{equation}
\end{lemma}

\begin{proof}
Fix $N$ and suppress the superscript, or subscript $N$ whenever
no confusion can arise. Write
\(
{\cal L}={\cal M}+{\cal B},
\)
where ${\cal M}$ is the Ornstein--Uhlenbeck generator
and ${\cal B}$ denotes the remaining first-order part
of the generator, see \eqref{112807}.
Let $\mathcal H_k$ be the $k$-th homogeneous
Wiener chaos, and let ${\frak P}_n$ denote the
orthogonal projection onto
\(
\mathcal P_n=\bigoplus_{k=0}^n\mathcal H_k.
\)
Fix $P\in\mathcal P$ and $t>0$, and let
\(
G:=Q_tP.
\)
We first show that, cf \eqref{112807},
\begin{equation}
\label{eq:OU-regularity}
G\in\bigcap_{\ell\ge1}\mathcal D(\mathcal M^\ell).
\end{equation}
To this end,  rewrite \eqref{083103}, as  the finite-dimensional
diffusion
\[
d\eta_s^z=b(\eta_s^z)\,ds+\Sigma\,dW_s,
\qquad \eta_0^z=z,
\]
where $z=(\bba,\bbb)\in {\cal E}_N$, $b$ is a polynomial vector field in $z$ of
degree at most two and $\Sigma$ is a constant matrix.

For each $k\ge1$, let
\(
J_s^{(k)}(z):=D_z^k\eta_s^z.
\)
The first derivative satisfies
\[
\frac{d}{ds}J_s^{(1)}
=Db(\eta_s^z)J_s^{(1)},
\qquad J_0^{(1)}=I.
\]
Here $Db$ is the Frechet derivative of $b$.
For $k\ge2$, differentiation of the stochastic
flow gives
\begin{align*}
\frac{d}{ds}J_s^{(k)}
={}Db(\eta_s^z)J_s^{(k)} +\sum_{j=1}^{k-1}
\binom{k-1}{j-1}
D^2b\big[
J_s^{(j)},J_s^{(k-j)}
\big],
\end{align*}
where the identity is understood as an equality
of symmetric multilinear maps, with the
appropriate symmetrization of the arguments. Note that $D^kb\equiv 0$,
so the higher derivatives of $b$ are suppressed in the respective Leibnitz
formula.
Moreover, $J_0^{(k)}=0$ for $k\ge2$.

Since $b$ is quadratic,
\[
\|Db(z)\|\le C_N(1+|z|),
\qquad
\|D^2b\|\le C_N.
\]
Consequently, the variation-of-constants
formula and induction yield, for each
$k\ge1$ and $T>0$,
\begin{equation}
\label{eq:flow-derivative-bound}
\sup_{0\le s\le T}\|J_s^{(k)}(z)\|
\le
C_{N,k,T}
\exp\left\{
C_{N,k,T}
\int_0^T(1+|\eta_s^z|)\,ds
\right\}.
\end{equation}

Recall the representation, cf \eqref{112701},
\(
\eta_s^z=\tau_{x_s^z}\Omega_s^z\), \(z=(\bba,\bbb),
\)
where $\Omega_s^z$ is the corresponding
finite-dimensional Ornstein--Uhlenbeck process, given by \eqref{OmN}, and $x_s^z$ is the
solution of the equation in \eqref{kiib1} satisfying $x_0^z=0$.
Since the translations $\tau_x$ act
orthogonally,
\(
|\eta_s^z|=|\Omega_s^z|.
\)
Furthermore, cf \eqref{011911-26},
\begin{equation}
  \label{Om}
\Omega_s^z=e^{-sA_N}z+\Xi_s,
\end{equation}
where $(\Xi_s)_{s\ge0}$ is a centered
finite-dimensional Gaussian process, see \eqref{012012-26}.

The Gaussian exponential integrability of
$\sup_{0\le s\le T}|\xi_s|$, together with
\eqref{eq:flow-derivative-bound}, imply
that, for every $k\ge1$ and $p\ge1$,
\begin{equation}
\label{eq:derivative-moments}
\mathbb E\left[
\sup_{0\le s\le T}
\|J_s^{(k)}(z)\|^p
\right]
\le
C_{N,k,p,T}
\exp\{C_{N,k,p,T}|z|\}.
\end{equation}
To show \eqref{eq:OU-regularity}
it suffices to consider monomials
$$
P(z)=z^{(\bn,\bm)}:=\prod_{i=1}^da_{j_i}^{n_i}\prod_{i=1}^db_{j_i'}^{m_i},\quad
\mbox{where}\quad  |\bn|+|\bm|=\ell,\, j,j'\in\Lambda_N,
$$
$j=(j_1,\ldots,j_d)$, $j'=(j_1',\ldots,j_d')$, $\bn=(n_{j_1},\ldots,n_{j_d})$, $\bm=(m_{j_1},\ldots,m_{j_d})$.
Differentiating
\(
Q_tP(z)=\mathbb E[P(\eta_t^z)]
\)
with respect to $z$ and using the
higher-order chain rule, we obtain finite
sums of expectations involving derivatives
of $P$ evaluated at $\eta_t^z$ and products
of the tensors $J_t^{(j)}(z)$.

The moment estimates for $\eta_t^z$ and
\eqref{eq:derivative-moments}, together with
H\"older's inequality, justify differentiation
under the expectation and give, for every
multi-index $\beta$,
\begin{equation}
\label{eq:semigroup-derivative-growth}
|D^\beta Q_tP(z)|
\le
C_{N,P,\beta,t}
\exp\{C_{N,P,\beta,t}|z|\}.
\end{equation}
Since $\mu$ is a nondegenerate Gaussian
measure, all derivatives of $G=Q_tP$,
even after multiplication by arbitrary
polynomials, belong to $L^2(\mu)$.

   The operator $\mathcal M^\ell$ is a differential
operator of order $2\ell$ with polynomial
coefficients. Therefore the preceding
estimates imply \eqref{eq:OU-regularity}.
Here membership in the operator domain
follows by approximating $G$ with smooth
compactly supported functions in the
corresponding Gaussian Sobolev norms.
We now prove convergence in the graph
norm of ${\cal L}$, i.e. that for any $G$ satsifying
\eqref{eq:OU-regularity} we can find $(G_n)\subset D({\cal L})$ such
that
\begin{equation}
  \label{022012-26}
  \lim_{n\to+\infty}G_n=G\quad \mbox{and }\quad
  \lim_{n\to+\infty}{\cal L} G_n=H
\end{equation}
for some $H\in L^2(\mu)$. Both convergences take place in
$L^2(\mu)$. Write
\(
G=\sum_{k=0}^\infty G_k,\) where
\(G_k\in\mathcal H_k\),
and set
\[
G_n:={\frak P}_nG=\sum_{k=0}^nG_k.
\]
Clearly,
\begin{equation}
\label{eq:projection-L2}
G_n\longrightarrow G
\quad\text{in }L^2(\mu).
\end{equation}

Since $\mathcal M$ preserves every homogeneous chaos,
\(
\mathcal MG_n={\frak P}_n\mathcal MG,
\)
and hence
\begin{equation}
\label{eq:projection-OU}
\lim_{n\to+\infty}\|\mathcal MG_n-\mathcal MG\|_{L^2(\mu)}=0.
\end{equation}
Recall that, see \eqref{112807}, $\mathcal LG_n=\mathcal MG_n +\mathcal BG_n$,
$n=1,2,\ldots$, where $\mathcal B= 
    \mathbb{V}^{(N)}\cdot \nabla^{(N)}$.
For the first-order differentiation operator $\mathcal B$, satisfying
\(
\mathcal B\mathcal H_k
\subset
\mathcal H_{k-1}\oplus\mathcal H_{k+1}
\) recall the
graded estimates, see \eqref{042012-26}.
By Proposition \ref{prop12271},
\[
\|\mathcal BH_k\|_{L^2(\mu)}
\le C(k+1)^{3/2}
\| H_k\|_{L^2(\mu)},
\qquad H_k\in\mathcal H_k.
\] Both here and below $C,C'>0$ denote some generic constants that do not
depend on $N$, $k$ and $H_K$. 
The orthogonality of the Wiener chaoses
therefore gives
\begin{equation}
\label{eq:projection-B}
\|\mathcal B(G-G_n)\|_{L^2(\mu)}^2
\le
C\sum_{k>n}(k+1)^3
\|G_k\|_{L^2(\mu)}^2.
\end{equation}
The spectrum
of $-\mathcal M$ on $\mathcal H_k$ is bounded
below by $ak$, see \eqref{2011b}.
Consequently,
\[
\sum_{k=0}^\infty
(k+1)^4\|G_k\|_{L^2(\mu)}^2
\le
C\|(I-\mathcal M)^2G\|_{L^2(\mu)}^2.
\]
Using \eqref{eq:OU-regularity} in
\eqref{eq:projection-B}, we obtain
\[
\begin{aligned}
\|\mathcal B(G-G_n)\|_{L^2(\mu)}^2
\le
\frac{C}{n+1}
\sum_{k>n}(k+1)^4
\|G_k\|_{L^2(\mu)}^2\le
\frac{C'}{n+1}
\|(I-\mathcal M)^2G\|_{L^2(\mu)}^2.
\end{aligned}
\]
It follows that
\begin{equation}
\label{eq:projection-B-limit}
\mathcal BG_n\longrightarrow \mathcal BG
\quad\text{in }L^2(\mu).
\end{equation}
Combining \eqref{eq:projection-L2},
\eqref{eq:projection-OU}, and
\eqref{eq:projection-B-limit}, we conclude
that $(\mathcal LG_n)$ converges in $L^2(\mu)$, thus $G$ belongs to the domain in
$\mathcal L$ and 
\begin{equation}
\label{eq:graph-convergence}
\lim_{n\to+\infty}\big(\|G_n-G\|_{L^2(\mu)}
+
\|\mathcal LG_n-\mathcal LG\|_{L^2(\mu)}\big)=0
 .
\end{equation}
Finally, each $G_n$ is a polynomial.
Therefore, by \eqref{eq:stationary-polynomial},
\[
\langle \Phi^{(N)},\mathcal LG_n\rangle_{L^2(\mu)}
=0,
\qquad n\ge0.
\]
Since $\Phi^{(N)}\in L^2(\mu)$,
the graph-norm convergence
\eqref{eq:graph-convergence} implies
\[
\begin{aligned}
\big|
\langle \Phi^{(N)},\mathcal LG\rangle_{L^2(\mu)}
\big|
=
\big|
\langle \Phi^{(N)},\mathcal L(G-G_n)\rangle_{L^2(\mu)}
\big|\le
\|\Phi^{(N)}\|_{L^2(\mu)}
\|\mathcal L(G-G_n)\|_{L^2(\mu)}
\longrightarrow0,
\end{aligned}
\]
as $n\to+\infty$.
Recalling that $G=Q_tP$, we obtain \eqref{eq:stationary-semigroup}.
\end{proof}

\subsubsection{The proof of invariance}

\begin{lemma}
  \label{lm012112-26}
  We have  $\Phi^{(N)}\ge 0$ and 
 the measure
\(
d\nu^{(N)}:=\Phi^{(N)}d\mu^{(N)}
\)
is invariant under the semigroup $(Q_t^{(N)})_{t\ge0}$.
\end{lemma}
\proof
Fix $N$ and $t\ge0$. We mantain the convention of suppressing
the superscript $N$, where there is no danger of confusion. Let
\(
\nu_t:=\nu Q_t.
\)
By \eqref{eq:stationary-semigroup},
\begin{equation}
\label{eq:equal-polynomial-moments}
\int G\,d\nu_t=\int G\,d\nu,
\qquad G\in\mathcal P.
\end{equation}
We shall prove that both signed measures $\nu_t$ and $\nu$ have finite
exponential moments. Recall that the finite-dimensional
Lagrangian diffusion admits the representation
\(
\eta_t=\tau_{x_t}\Omega_t,
\)
where $(\Omega_t)_{t\ge0}$ is the Ornstein--Uhlenbeck
process defined in \eqref{OmN} and $(\tau_x)_{x\in\mathbb R^d}$ is the group
of spatial translations, see \eqref{txN}. Since the translations act
orthogonally on the finite-dimensional Gaussian state
space ${\cal E}^{(N)}$, we have, pathwise,
\(
|\eta_t|=|\Omega_t|.
\) Here $|\cdot|$ is the standard Euclidean norm.
Consequently, for any $\delta>0$,
\[
Q_t e^{\delta|\cdot|^2}(z)
=
\mathbb E_z e^{\delta|\Omega_t|^2},\quad z=(\bba,\bbb).
\]
Representation \eqref{011911-26} of $\Omega_t$ implies that, for sufficiently small $\delta>0$,
\begin{equation}
\label{eq:OU-exponential-bound}
Q_t e^{\delta|\cdot|^2}(z)
\le C_{N,t,\delta}e^{c_{N,t,\delta}|z|^2},
\end{equation}
where  $C_{N,t,\delta},c_{N,t,\delta}$ are some constants, depending
only on  the indicating
variables, and    $c_{N,t,\delta} \to0$, as $\delta\to0$.

Since $\Phi^{(N)}\in L^2(\mu^{(N)})$ and $\mu^{(N)}$ is a
  Gaussian measure, we may choose
$\delta>0$ sufficiently small so that
\[
\begin{aligned}
&\int_{{\cal E}^{(N)}} e^{\delta|z|^2}\,|\nu_t|(dz)
\le
\int_{{\cal E}^{(N)}}  Q_t e^{\delta|\cdot|^2}(z)
|\Phi^{(N)} (z)|\,\mu^{(N)}(dz)\\
&\le
C_{N,t,\delta}
\|\Phi^{(N)}\|_{L^2(\mu^{(N)})}
\left(
\int_{{\cal E}^{(N)}}   e^{2c_{N,t,\delta}|z|^2}\,\mu^{(N)}(dz)
\right)^{1/2}
<+\infty.
\end{aligned}
\]
Similarly, possibly decreasing $\delta$, we have
\(
\int e^{\delta|z|^2}\,|\nu|(dz)<+\infty.
\)
Thus both $\nu_t$ and $\nu$ possess exponential
moments of quadratic order. In particular, their
Fourier transforms are real analytic. By
\eqref{eq:equal-polynomial-moments}, all derivatives
of these Fourier transforms at the origin coincide.
The identity theorem for real analytic functions
therefore implies
\(
\widehat{\nu_t}(\xi)=\widehat{\nu}(\xi),\)
for \( \xi\in\mathbb R^{2d\Upsilon_N},
\)
where $\Upsilon_N$ denotes the cardinality of $\La_N^+$, see Section \ref{sec5.1.1}.
By uniqueness of Fourier transforms of finite signed
measures, $\nu_t=\nu$. Hence
\begin{equation}
\label{eq:full-invariance}
\int Q_t^{(N)}G\,\Phi^{(N)}\,d\mu^{(N)}
=
\int G\,\Phi^{(N)}\,d\mu^{(N)}
\end{equation}
for every bounded Borel function $G$ and $t\ge0$.

Finally, suppose that
\[
\int\Phi^{(N)}\,d\mu^{(N)}=1.
\]
Since the diffusion is nonexplosive and uniformly
elliptic, with smooth coefficients, its transition
semigroup is strong Feller and irreducible. Ellipticity here should be understood
on the support of the finite-dimensional Gaussian measure, since
individual covariance matrices may be singular.
Consequently, it admits at most one invariant
probability measure.

On the other hand, invariance of the finite signed
measure $\nu^{(N)}$ implies
\[
|\nu^{(N)}|
=
|\nu^{(N)}Q_t^{(N)}|
\le
|\nu^{(N)}|Q_t^{(N)}.
\]
Both $|\nu^{(N)}|$ and  $|\nu^{(N)}|Q_t^{(N)}|$ have the same total mass, and hence
$|\nu^{(N)}|$ is invariant. Therefore its normalization
is an invariant probability measure.

The positive and negative parts of $\nu^{(N)}$ are
also invariant. By uniqueness of the invariant
probability measure, they must be proportional to
the same probability measure. Since
$\nu^{(N)}(E^{(N)})=1$, we conclude that
$\nu^{(N)}$ itself is this invariant probability
measure. In particular,
\(
\Phi^{(N)}\ge0,\)
\( \mu^{(N)}\)-a.e.
\qed


\subsection{The end of the proof of Theorem \ref{thm010812-26a}} 

\subsubsection{The construction of the invariant measure on ${\cal E}$.}

 Recall that 
 \(
 \Phi^{(N)}=\frac{d\nu^{(N)}}{d\mu^{(N)}}.
 \)
 Let also $\tilde{\nu}^{(N)}:=\nu^{(N)}\,{\frak j}_N^{-1}$ and $\pi^{(N)}:=\mu^{(N)}\,{\frak j}_N^{-1}$, cf \eqref{jN}, and
\begin{equation}\label{1271}
 \Psi^{(N)}:=\frac{d\tilde{\nu}^{(N)}}{d\pi^{(N)}},
\end{equation}
where $\pi^{(N)}$ is given by (\ref{2315}).
 Obviously, in light of (\ref{051911-26}),
 \begin{equation}\label{112106}
 \sup\limits_{N\geq1} \|\Psi^{(N)}\|_{L^2(\pi^{(N)})}\leq C.
\end{equation}
The sequence $\left(\tilde{\nu}^{(N)}\right)_{N\geq1}$ is tight.  From
tightness of \((\pi^{(N)})\), see Section \ref{sec5.1.1}
for any $\eps>0$ we can find  $K\subseteq {\cal E}$, a
compact set,  such that $\pi^{(N)}[K^c]\leq \eps$,
$\forall\,N\geq1$. Using Cauchy-Schwartz inequality  we conclude that
\[
\tilde{\nu}^{(N)}[K^c]\leq
\|\Psi^{(N)}\|_{L^2(\pi^{(N)})}\,\sqrt{\pi^{(N)}[K^c]}\leq
C\,\sqrt{\eps},\quad\forall\,N\geq1
\]
and tightness  follows from an application of Prokhorov's theorem.

 Suppose that $\nu_*$ is a weak limiting point of
$\left(\tilde{\nu}^{(N)}\right)_{N\geq1}$.  We have the following.
\begin{proposition}
\label{prop1261}
\begin{itemize}
\item[1)]$\nu_*\ll\pi$.
\item[2)] Let
$  \Phi_*:=\frac{d\nu_*}{d\pi}$. We have  $\Phi_*\in L^2\log^+ L$, i.e. the Orlicz space consisting
of all functions $F$ that satisfy $\int_{\cal E} F^2\log^+ F\,d\pi<+\infty$.
\item[3)] $\nu_*$ is invariant for $\eta(\cdot)$.
\end{itemize}
\end{proposition}
\proof
{\em Part 1)} Suppose that $\eps>0$ and $A\in{\cal
B}({\cal E})$ is such that $\pi[A]<\delta:=\eps^2/(8C)$. Let
 $F\in C_b({\cal E})$ be such that $0\leq F\leq 1$ and 
\begin{equation}\label{1261}
 \int|F-1_A|\,d(\nu_*+\pi)<\eps/4.
\end{equation}
  We have
\begin{equation}\label{90406}
 \nu_*[A]\leq \int_{\cal E}
 Fd\nu_*+\eps/4=\lim\limits_{N\uparrow+\infty}\int_{{\cal E} } F \,d\tilde{\nu}^{(N)}+\eps/4
\end{equation}
 \[
 \leq
\limsup\limits_{N\uparrow+\infty} \left(\int_{{\cal E} } 
F 
\,\left(\Psi^{(N)}\right)^2\,d\pi^{(N)}\right)^{1/2}\,\left(\int_{\cal
    E}   F 
d\pi^{(N)}\right)^{1/2}+\eps/4.
\]
In light of (\ref{051911-26}) and (\ref{1261})  the expression on the utmost right hand side of (\ref{90406}) can
be estimated by
\[
C\,\left(\int_{\cal E} F d\pi\right)^{1/2}+\eps/4<\eps
\]
for a given choice of $F$ and   absolute continuity of $\nu_*$ w.r.t.
$\pi$ follows.

{\em Part 2)} First, we prove that $\Phi_*\in L^2$.
 Suppose that $F\in C_b({\cal E})$ and $\eps>0$. Then for
sufficiently large $N$ we have
\begin{equation}\label{112105b}
 \Big|\int\,F\,\Phi_*d\pi \Big|\leq
 \Big|\int\,F\,\Psi^{(N)}\,d\pi^{(N)}\Big|+\eps.
 \end{equation}
The right hand side of (\ref{112105b}) is, by virtue of (\ref{112106}) less than or equal to
\[
C \left(\int\,F^2\,d\pi^{(N)}\right)^{1/2}+\eps,\quad \forall\, N\geq1.
\]
Letting first $N\uparrow+\infty$ and then subsequently $\eps\to0+$ we
conclude that
\[
 \Big|\int\,F\,\Phi_*d\pi \Big|\leq C \|F\|_{L^2},\quad \forall\, F\in
 C_b({\cal E}),
 \]
 hence $\Phi_*\in L^2$.

Note also that in light of (\ref{051911-26}) sequence
$\left(\Pi_N\Phi^{(N)}\right)_{N\geq1}$, cf \eqref{010812-26},
is weakly compact in $L^2(\pi)$.
Let us choose a  subsequence $\left(\Pi_{N'}\Phi^{(N')}\right)$ that corresponds to a
subsequence $\left(\tilde{\nu}^{(N')}\right)$ that weakly converges to $d\nu_*=\Phi_*d\pi$.
We show that $w-\lim_{N'\rightarrow+\infty}\Pi_{N'}\Phi^{(N')}=\Phi_*$. With some abuse of the notation we shall
omit writing the prime by the subsequence.

In fact, thanks to  
Proposition  \ref{prop2185}   applied at $t=0$,  we have
\[
\lim\limits_{N\uparrow+\infty}\int F\Pi_N \Phi^{(N)}d\pi=
\lim\limits_{N\uparrow+\infty}\int \Pi_NJ_NF\Pi_N \Phi^{(N)}d\pi
\]
\[
=\lim\limits_{N\uparrow+\infty}\int F \,d\tilde{\nu}^{(N)}= \int F
d\nu_*=\int F
\Phi_*d\pi,\quad\forall\, F\in
C_b({\cal E}).
\]
Hence $\left(\Pi_N\Phi^{(N)}\right)_{N\geq1}$ converges
$L^2$--weakly to $\Phi_*$. There exists therefore a sequence $(Y_N)_{N\ge1}$
of convex combinations of $\left(\Pi_N\Phi^{(N)}\right)_{N\geq1}$ that converges $L^2$--strongly
to $\Phi_*$. We can assume, with no loss of generality, that it is also pointwise convergent.

On the other hand, we can conclude from  \eqref{041911-26} that
$\Phi^{(N)}\in D({\cal E}_{{\cal M}_N})$ and
\[
S=\sup\limits_{N\geq 1}{\cal E}_{{\cal M}_N}( \Phi^{(N)},
\Phi^{(N)})<+\infty.
\]
Hence, by virtue of part  iii)  of Proposition \ref{prop2171},  we
conclude that there exists a constant $C>0$ such that
\begin{equation}
\label{111201}
\int\,[\Pi_N\Phi^{(N)}]^2[\log^+(\Pi_N\Phi^{(N)})+1]\,d\pi\leq C<+\infty.
\end{equation}
The set ${\cal C}$ of elements of $L^2$ satisfying (\ref{111201}) is convex.
Thus $(Y_N)_{N\ge1}\subset {\cal C}$ and from (\ref{111201}) we obtain by virtue of the Fatou lemma
that
\begin{equation}
  \int_{\cal E} \Phi_*^2\log^+ \Phi_*\,d\pi<+\infty.
  \end{equation}

{\em Part 3)} Let $F\in C_b({\cal E})$. Using  Proposition \ref{prop2185}
 and the weak convergence of $\left(\Pi_N\Phi^{(N)}\right)_{N\geq1}$ we conclude that
\begin{equation}
\label{1272}
\int\,Q^tF\,d\nu_*=\int\,Q^tF\,\Phi_*\,d\pi=
 \lim\limits_{N\uparrow+\infty}\int\,\Pi_NQ^t_NJ_NF\,\Pi_N\Phi^{(N)}\,d\pi.
\end{equation}
Using the definition of $\mu^{(N)}$ we
can rewrite the utmost right hand side of (\ref{1272}) as being
equal to
\begin{equation}
\label{2322}
 \lim\limits_{N\uparrow+\infty}\int\,Q^t_NJ_NF\,\Phi^{(N)}\,d\mu^{(N)}=
  \lim\limits_{N\uparrow+\infty}\int\,J_NF\,\Phi^{(N)}\,d\mu^{(N)}.
\end{equation}
The last equality follows from the invariance of $\Phi^{(N)}$
under $\left(Q^t_N\right)_{t\geq0}$.
The right hand side of (\ref{2322}) can be further rewritten as
being equal to
 \[
  \lim\limits_{N\uparrow+\infty}\int\,F\,\,d\tilde{\nu}^{(N)}=\int\,F\,d\nu_*
\]
and the conclusion of part 3) follows.
\qed

\subsubsection{Positivity of $\Phi_*$}
The argument is vritually the same as that in \cite[Section 6.5]{K26a}
and we present it  here for the convenience of a reader. Denote by  ${\cal
      L}({\cal V}_0,{\cal V}_T)$ the law of $x(T)$, conditioned on the
    realization $({\cal V}_0, {\cal V}_T)$. We invoke
here the following  result proved in \cite[Proposition
3.3 and Section 3.3]{K26a}. 
\begin{proposition}
    \label{AC} For any $T>0$ and
    $\bbP_\pi$ a.e. realization of   $({\cal V}_0,{\cal V}_T)$  the law of ${\cal
      L}({\cal V}_0,{\cal V}_T)$
    is absolutely continuous w.r.t. the $d$-dimensional, Lebesgue measure ${\rm
      m}_d$. In addition its  conditional density
    \begin{equation}
  \label{Lw1}
p_{{\cal V}_0,{\cal V}_T}(T,y):=\frac{d {\cal
      L}({\cal V}_0,{\cal V}_T)}{d {\rm
    m}_d}(y)>0,\quad {\rm m}_d-\mbox{a.e.}
\end{equation}
\end{proposition}
Using the above result we let
\(
A_*:=\{w\in\mathcal E:\Phi_*(w)>0\}.
\) We have $\pi(A_*)>0$ and
$\int_{\cal E}Q^t1_{A_*^c}\Phi_*d\pi=0$ for all $t\geq0$.
Thanks to Proposition \ref{AC} we can write
\[
\bbE\Big[\int\limits_{\R^d}1_{A^c_*}(\tau_y(v_1))p_{v_0,v_1}(t,y)1_{A_*}(v_0)\,d
y\Big| {\cal V}_0=v_0,\, {\cal V}_t=v_1\Big]=0
\]
which in turn,   implies
\begin{equation}\label{112402}
 \bbE\Big[ 1_{A^c_*}(\tau_y({\cal V}_t) 1_{A_*}({\cal V}_0) \Big]=0 
\end{equation}
for a.e. $y\in\R^d$ w.r.t. the Lebesgue measure.   $C_0$-continuity of
the group of translation in space
  implies  that (\ref{112402}) holds for all $y\in\R^d$
and in particular also for $y=0$. Therefore,
$P^t1_{A^c_*}\leq1_{A^c_*}$, where $P^t$ is the transition semigroup
for the O-U process $({\cal V}_t)$. Self-adjointness of $P^t$
implies that also $P^t1_{A_*}\leq 1_{A_*}$. Thus,
$1_{A_*}$ is invariant under $P^t$, and thanks to ergodicity of
that semigroup $A_*$ must be of full $\pi$ measure.
This ends the proof of Theorem   \ref{thm010812-26a}.\qed

\appendix


\section{Proof of part iii) of Theorem \ref{thm013101}}
\label{AppA}

The result follows from the approximation  argument described in Section \ref{sec10.1} and the following.
\begin{proposition}
\label{prop12271}
Suppose that there is $K>0$ such that
\begin{equation}
  \label{supp-K}
  {\rm supp}\,\hat \Gamma\subset \bar B_K,
\end{equation}
where $B_K$ is the ball in $\bbR^d$ of radius $K$, centered at $0$ . Then,
 \begin{equation}
\label{51801} \|\nabla^{(N)} F\|_{L^2(\pi^{(N)})}\leq 4K
\,n \,\|F\|_{L^2(\pi^{(N)})}, \quad\forall\,n\geq1,\,F\in{\cal  H}^{(N)}_n.
\end{equation}
\end{proposition}
\proof
With no loss of generality we shall assume for the sake of transparency of the
ensuing calculation that the matrices $S_j^{(N)}$ given by (\ref{2105}) are non-singular for
$j\in \La_N^+$.
Let
 $e_{1,j},\cdots,e_{d,j}$ be
the eigenvectors of $S_j^{(N)}$ and
$\la_{1,j}\geq\cdots\geq\la_{d,j}>0$ be the corresponding
to them eigenvalues.
For  $j\in \La_N^+$ introduce also the normalized Gaussian coordinates
\begin{equation}
  \label{xy}
x_{p,j}:=\Big(\frac{2}{\lambda_{p,j}}\Big)^{1/2}a_{p,j},
\qquad
y_{p,j}:=\Big(\frac{2}{\lambda_{p,j}}\Big)^{1/2}b_{p,j}.
\end{equation}
Under $\pi^{(N)}$ these coordinates are independent
standard Gaussian random variables.

For any $j\in \La_N^+$,
$n=(n_1,\cdots,n_{d})\in \mathbb Z^{d}_{+}$,
$a=\sum\limits_{p=1}^d\,a_p\,e_{p,j}$ define
\begin{equation} \label{31311}
h_{j,n}(a):=\bigotimes\limits_{p=1}^{d}
h_{n_p}(x_{p,j}),
\end{equation}
where $x_{p,j}$ is given in \eqref{xy} and
 $h_{n}(\cdot)$,
$n\geq0$
is  the standard orthonormal system of Hermite polynomials on
$L^2(\mathbb R,\nu)$, with $\nu$ is the standard $d$-dimensional
Gaussian measure. For any $\bn=(n_j\in \mathbb
Z^{d}_{+};\,j\in \La_N^+)$, $\bba=(a_j;\,j\in\La_N^+)$ we
set
\begin{equation}
\label{31312}
h_\bn(\bba):=\bigotimes\limits_{j\in\La_N^+}h_{j,n_j}(x_j).
\end{equation}
 The set of all $h_\bn(\bba)\otimes h_\bmin(\bbb)$, with
$|\bn|+|\bmin|=n$ forms an orthonormal basis of $H^{(N)}_n$,
$n\geq0$. In addition,
$h_{\bn}(\cdot)\otimes h_{\bmin}(\cdot)$
are the eigenvectors of the generator of the Ornstein-Uhlenbeck
process given by  (\ref{083101b}) corresponding to the
eigenvalue $-\sum\limits_{j\in\La_N^+}\al( k_j)(|n_j|+|m_j|)$

Let $\mathfrak h_N$ denote the first Gaussian chaos
of $L^2(\pi^{(N)})$. It is spanned by the orthonormal
family
\(
\{x_{p,j},y_{p,j}:
       p=1,\ldots,d,\ j\in\Lambda_N^+\},
       \)
       where $x_j,y_j$ are defined in \eqref{xy}.
The $n$-th Gaussian chaos $\mathcal H_n^{(N)}$
can be identified with the symmetric tensor power
$\mathfrak h_N^{\odot n}$, with the usual
normalization of the multiple Wiener integrals.

For $q=1,\ldots,d$, define an operator
$B_q:\mathfrak h_N\to\mathfrak h_N$ by
\[
B_q x_{p,j}:=k_{j,q}y_{p,j},
\qquad
B_q y_{p,j}:=-k_{j,q}x_{p,j},
\]
where $k_{j,q}$ denotes the $q$-th component of $k_j$.

The operator $B_q$ is skew-adjoint. Moreover,
for any $u\in\mathfrak h_N$,
\[
\sum_{q=1}^d\|B_q u\|_{\mathfrak h_N}^2
=
\sum_{j\in\Lambda_N^+}
\sum_{p=1}^d
|k_j|^2
\bigl(|u_{p,j}^{(1)}|^2+
      |u_{p,j}^{(2)}|^2\bigr)
\le K^2\|u\|_{\mathfrak h_N}^2.
\]
Here we have used assumption (\ref{supp-K}).

Let $\Gamma(B_q)$ denote the operator induced
by $B_q$ on the $n$-th symmetric tensor power.
For an elementary tensor it is given by
\[
\Gamma(B_q)
(u_1\odot\cdots\odot u_n)
=
\sum_{\ell=1}^n
u_1\odot\cdots\odot B_q u_\ell
\odot\cdots\odot u_n.
\]

We claim that, on $\mathcal H_n^{(N)}$, we have
\(
\nabla_q^{(N)}=\Gamma(B_q).
\)
 By (\ref{51802}), in the normalized coordinates this becomes
\[
\nabla_q^{(N)}
=
\sum_{j\in\Lambda_N^+}
k_{j,q}\sum_{p=1}^d
\left(
y_{p,j}\frac{\partial}{\partial x_{p,j}}
-
x_{p,j}\frac{\partial}{\partial y_{p,j}}
\right).
\]
Thus its action on the first chaos coincides
with $B_q$. Since it is a derivation preserving
the Gaussian measure and the homogeneous chaoses,
its action on the $n$-th chaos is precisely
$\Gamma(B_q)$.


Now introduce the vector-valued operator
\(
B=(B_1,\ldots,B_d):
\mathfrak h_N\longrightarrow\mathfrak h_N^d.
\)
The preceding estimate shows that
\(
\|B\|_{\mathrm{op}}\le K.
\)
On the full tensor product
$\mathfrak h_N^{\otimes n}$, define
\[
B^{(\ell)}
=
I^{\otimes(\ell-1)}
\otimes B\otimes I^{\otimes(n-\ell)},
\qquad \ell=1,\ldots,n,
\]
with values in the corresponding
vector-valued tensor product.
Since
\(
\|B^{(\ell)}\|_{\mathrm{op}}\le K,
\)
the triangle inequality gives
\[
\left\|
\sum_{\ell=1}^n B^{(\ell)}U
\right\|_{L^2(\pi^{(N)})}
\le nK\|U\|_{L^2(\pi^{(N)})},
\qquad U\in\mathfrak h_N^{\otimes n}.
\]
The same estimate holds on the symmetric
tensor product.

Consequently, for any
$F\in\mathcal H_n^{(N)}$,
\begin{align*}
\|\nabla^{(N)}F\|_{L^2_d(\pi^{(N)})}
&=
\left(
\sum_{q=1}^d
\|\Gamma(B_q)F\|_{L^2(\pi^{(N)})}^2
\right)^{1/2} \le nK\|F\|_{L^2(\pi^{(N)})}.
\end{align*}
This proves the assertion.
\qed

\bibliographystyle{amsalpha}

\end{document}